\documentclass[11pt]{amsart}

\usepackage[T1]{fontenc}
\usepackage[utf8]{inputenc}
\usepackage{lmodern}
\usepackage{microtype}
\usepackage[a4paper,margin=30mm]{geometry}
\usepackage{amsmath,amssymb,amsthm,mathtools}
\usepackage{enumitem}
\usepackage{xcolor}
\usepackage[colorlinks=true,linkcolor=blue!55!black,citecolor=blue!55!black,
            urlcolor=blue!55!black]{hyperref}

\newcommand{\T}{\mathbb T}
\newcommand{\R}{\mathbb R}
\newcommand{\C}{\mathbb C}
\newcommand{\Z}{\mathbb Z}
\newcommand{\Q}{\mathbb Q}
\newcommand{\N}{\mathbb N}
\newcommand{\e}{\mathrm e}
\newcommand{\ii}{\mathrm i}
\newcommand{\one}{\mathbf 1}
\newcommand{\Var}{\operatorname{Var}}

\newcommand{\dist}{\operatorname{dist}}
\newcommand{\rank}{\operatorname{rank}}
\newcommand{\eps}{\varepsilon}
\newcommand{\normT}[1]{\left\|#1\right\|_{\T}}
\newcommand{\normTh}[1]{\left\|#1\right\|_{\T^h,\infty}}

\newtheorem{theorem}{Theorem}[section]
\newtheorem*{maintheorem}{Main Theorem}
\newtheorem{proposition}[theorem]{Proposition}
\newtheorem{lemma}[theorem]{Lemma}
\newtheorem{corollary}[theorem]{Corollary}
\theoremstyle{definition}
\newtheorem{definition}[theorem]{Definition}
\theoremstyle{remark}
\newtheorem{remark}[theorem]{Remark}
\numberwithin{equation}{section}

\newcommand{\Ball}{\operatorname{Ball}}
\newcommand{\defeq}{\coloneqq}

\title[Bi-Lipschitz rectifiability of cut-and-project sets]{Bi-Lipschitz Rectifiability of Codimension-One\\
Cut-and-Project Sets with Interval Windows}
\author{Daniel Coronel}
\address{Facultad de Matem\'aticas, Pontificia Universidad Cat\'olica de Chile,
Campus San Joaqu\'in, Avenida Vicu\~{n}a Mackenna 4860,
Santiago, Chile.}
\email{acoronel@uc.cl}
\date{}

\begin{document}
\begin{abstract}
We prove that, in every physical dimension, every codimension-one
cut-and-project set with a nondegenerate compact interval window is
bi-Lipschitz equivalent to a lattice, without imposing a quantitative
Diophantine condition on the cut. The one-dimensional case is
elementary and Haynes recently established the planar case, so the new range
is $d\ge3$. We separate persistent resonant
fluctuations from a residual whose discrepancy is summable on dyadic scales.
Instead of requiring summable discrepancy for the original point counts, we
incorporate a tail of the resonant fluctuations into the Jacobian of a single global
bi-Lipschitz change of coordinates. The construction reproduces their
contributions exactly in the volume of each unit cell. A dyadic pullback
argument transfers the residual discrepancy to the transformed set, where a
rectifiability criterion applies. Thus arithmetic resonances are absorbed into the geometry of the
coordinate change rather than excluded by Diophantine hypotheses.
\end{abstract}
\maketitle

\section{Introduction and main theorem}\label{sec:introduction}

A subset of $\R^d$ is a \emph{Delone set} if it is uniformly discrete and
relatively dense. Two Delone sets are \emph{bi-Lipschitz equivalent} if there
is a bijection between them that is Lipschitz with a Lipschitz inverse. A
Delone set is called \emph{rectifiable} when it is bi-Lipschitz equivalent to
a lattice. The classification of such discretizations up to bi-Lipschitz
equivalence has motivations in geometric group theory and ergodic theory.
Throughout, distances and bi-Lipschitz constants are understood with
respect to the Euclidean metric.

Gromov raised the bi-Lipschitz classification of separated nets in
large-scale geometry; Toledo's review highlights the question whether
every separated net in $\R^2$ is bi-Lipschitz equivalent to $\Z^2$
\cite{Gromov,Toledo}. Furstenberg's related question concerns uniform
cross-sections for higher-rank $\R^d$-actions: their return parameters
form Delone sets; bi-Lipschitz identifications of these sets with
$\Z^d$, compatible with the measurable structure, are relevant
to describing returns by a $\Z^d$-action
\cite{BuragoKleinerRectifying,Dong,HKW}.

Burago--Kleiner and McMullen independently showed that the general
rectifiability question has a negative answer for every $d\ge2$
\cite{BuragoKleiner,McMullen}. Laczkovich obtained a discrepancy criterion for the stronger
bounded-displacement relation \cite{Laczkovich}, while
Burago--Kleiner established a criterion for bi-Lipschitz
rectifiability \cite{BuragoKleinerRectifying}. The latter criterion was
extended to arbitrary dimensions by Aliste-Prieto--Coronel--Gambaudo,
who also applied it to linearly repetitive Delone sets \cite{APCG}.
Further positive results concern substitution tilings
\cite{SolomonSubstitution}. Repetitivity alone is insufficient
\cite{CortezNavas}; see also \cite{NavasAmbient} for an
ambient-map strengthening and \cite{SmilanskySolomonSurvey}
for a survey.

Cut-and-project sets form a natural class in this problem. In
codimension one, they arise by selecting the points of a lattice in
$\R^{d+1}$ whose internal coordinate lies in a fixed interval and
projecting them onto a $d$-dimensional physical space. We recall the
precise definition in Section~\ref{sec:normal-form}. We ask whether the
rectifiability of such a set can depend on the arithmetic properties
of the cut, even when its window is an interval.

For cut-and-project sets, Burago--Kleiner studied rectifiability
questions motivated in particular by Penrose tilings, and proved a positive
result for a Diophantine class of planar codimension-one sets
\cite{BuragoKleinerRectifying}. Haynes--Kelly--Weiss proved bi-Lipschitz
rectifiability, in all physical dimensions, for almost every cut with a
window whose boundary has upper Minkowski dimension smaller than the
internal dimension \cite[Theorem~1.1]{HKW}. In particular, interval
windows were already covered for almost every cut, in every dimension.
In a stronger metric category, Haynes proved that every totally irrational
codimension-one cut admits families of interval windows yielding sets
bounded-displacement equivalent to a lattice \cite{Haynes}.
Related constructions of bounded-remainder windows and bounded-distance
lattice equivalences were developed in \cite{HaynesKellyKoivusalo,HaynesKoivusalo}.
More recently, Koivusalo--Lagac\'e obtained sharp discrepancy estimates
and an explicit full-measure Diophantine class for which
summable-discrepancy criteria give rectifiability \cite{KoivusaloLagace}.
Their matching lower bounds indicate that the scope of applying these
criteria directly to the original point-count discrepancy is essentially
sharp. This is one motivation for applying the criterion in our proof
only after a geometric change of coordinates. Further work on bounded-distance equivalence and window geometry appears
in \cite{EtkindGrepstadKolountzakisLev}. None of these results establishes
unconditional bi-Lipschitz rectifiability for every interval window and
every cut in arbitrary physical dimension.

While the present work was already under development, two preprints of
Haynes appeared, in October and November 2026, clarifying the role of the
window in the planar problem. In \cite{HaynesNonrectifiable2026}, he constructs a
planar codimension-one cut-and-project set with a compact regular window
of countable boundary that is not bi-Lipschitz equivalent to a lattice.
In \cite{HaynesIntervals2026}, he proves the complementary positive result:
every planar codimension-one cut-and-project set with an interval window
is rectifiable, with no Diophantine condition or restriction on the
interval length; his argument also covers finite unions of intervals.
Thus the unconditional planar interval case is already settled. Haynes
notes that much of his argument extends to physical dimensions $d\ge3$,
but identifies two obstacles to completing that extension within his
method \cite[\S8, paragraph ``Higher dimensions'']{HaynesIntervals2026}.
He observes that new ideas would be needed to overcome them. The geometric
method presented here was developed independently of Haynes's planar
construction.

Our main theorem gives the corresponding conclusion in every physical
dimension, using a different mechanism.

\begin{maintheorem}\hypertarget{main-theorem}{}
For every $d\ge1$, every codimension-one cut-and-project set in $\R^d$
(in the sense of Section~\ref{sec:normal-form}) with a nondegenerate
compact interval window is bi-Lipschitz equivalent to a lattice.
\end{maintheorem}

\begin{remark}[The one-dimensional case]\label{rem:d-one}
The case $d=1$ is elementary and does not require the discrepancy
criterion used below. Indeed, every Delone
set in $\R$ is bi-Lipschitz equivalent to $\Z$: enumerate its points
increasingly and use uniform separation and relative denseness to bound
the successive gaps above and below.
\end{remark}

\subsection{About the proof of the Main Theorem}

The proof has three stages. First, we separate the interval-counting
fluctuations into resonant Fourier packets and a residual with summable
discrepancy on dyadic scales. Second, a single global bi-Lipschitz map
absorbs a tail of the packets into its Jacobian, reproducing their contributions
exactly in the volumes of unit cells. Third, a dyadic pullback argument
transfers the residual discrepancy to the transformed set, to which a
rectifiability criterion applies. Jacobian corrections of density have
precedents \cite{APCG,BuragoKleinerRectifying,DacorognaMoser}; the distinctive
feature here is their exact coupling with the resonance decomposition.

\paragraph{\textbf{Active arithmetic dimension.}}
The arithmetic part of the proof is governed by the \emph{active rank}
\begin{equation}
 h=\rank_{\Q}\pi_{\rm int}(\Gamma)-1,
 \text{ with }1\le h\le d.
 \label{eq:active-rank}
\end{equation}
The active cellular normal form, established in
Proposition~\ref{prop:normal-form}, reduces the counting problem to a
totally irrational rotation of the circle indexed by $\Z^h$, together
with $d-h$ periodic physical directions. The case $h=1$ is handled
directly in Proposition~\ref{prop:h-one}. Thus cuts with rational
dependencies are included; total irrationality is not required.
For $h\ge2$, the key task is
to separate the part of the interval-counting function that produces
persistent resonant fluctuations from a residual function whose box
averages decay at a summable rate.

\paragraph{\textbf{Resonance extraction and residual discrepancy.}}
The first ingredient is an arithmetic decomposition of the centered
interval function using ``primitive strong resonances'' (defined in
Section~\ref{sec:packets}) and their associated ``Fourier packets''. Each
packet consists of selected multiples of a primitive frequency, and
distinct primitive packets have disjoint Fourier supports.
Their amplitudes have summable square roots. Removing these packets defines
the ``unaliased residual'' $r_{\rm ua}$
(Definition~\ref{def:unaliased-residual}). Theorem~\ref{thm:residual} shows
that its box averages are uniformly summable over dyadic scales. The
proof combines Vaaler-type positive trigonometric approximation
\cite{Vaaler} at nonresonant scales with aggregate rational-character
cancellation and control of complete interval-packet tails at resonant
scales. It works for every
fixed active dimension $h\ge2$; the decay exponent deteriorates with $h$ but
remains positive, which suffices for dyadic summability.

\paragraph{\textbf{Exact geometric correction.}}
The second ingredient converts the extracted arithmetic packets into
geometry. Each packet admits a continuous ``stripe extension'' to $\R^d$
(constructed in Section~\ref{sec:cell-averages}) whose integral over
each centered unit cell equals the corresponding packet value exactly. The square-root summability permits a single
global map of the form
\[
 \Phi(x)=x+V(x)e,
\]
where $e$ is one fixed direction and the derivative of $\Phi$ is a
rank-one perturbation of the identity. Its Jacobian absorbs a summable
tail of resonant packets while remaining bounded above and away from
zero. This construction uses the special form of the stripe functions;
it does not assert a general bi-Lipschitz solution of the prescribed
Jacobian problem.

The geometric outcome is stated in
Proposition~\ref{prop:geometric-correction}. In normalized physical
coordinates, let $X_v$ denote the finite fiber associated with an
integer index $v$ in $\Z^d$, let
$\mathcal Q_v=v+[-1/2,1/2)^d$ be its centered unit cell, and let
$\bar\rho>0$ be the mean number of points per cell. The proposition
constructs a global bi-Lipschitz map $\Phi$ and a bounded residual
$r_d:\Z^d\to\R$ such that for every $v$ in $\Z^d$ we have
\[
 \#X_v-\bar\rho\,|\Phi(\mathcal Q_v)|=r_d(v).
\]
The function $r_d$ has summable discrepancy on all translated dyadic
blocks; no such property is asserted for the original counting error.
In fact, for almost every active rotation vector the geometric correction
can be chosen to be the identity (Remark~\ref{rem:almost-every-correction}),
whereas Appendix~\ref{app:exceptional-discrepancy} gives a totally irrational
interval-window example for which the original dyadic discrepancy is not
summable in normal-form coordinates.
The remaining step is geometric: the ``dyadic pullback'' estimate
proved in Section~\ref{sec:geometric-rectification} transfers this block
control to the preimages of dyadic cubes under $\Phi$. The criterion of
Burago--Kleiner and Aliste-Prieto--Coronel--Gambaudo then proves
rectifiability \cite{APCG,BuragoKleinerRectifying}.

\paragraph{\textbf{Comparison with the planar method.}}
Haynes observes that, although much of his planar method extends to
$d\ge3$, two ingredients do not extend within his construction
\cite[\S8]{HaynesIntervals2026}. The first is the residue-class
counting estimate: in an interval of integers, the count in each class
modulo $q$ differs from its expected value by less than one, whereas
the analogous error for the sublattice cosets indexed by $\Z^{d-1}$
need not be bounded. The second is his zone lemma, which produces a
planar map with prescribed boundary trace and Jacobian equal to one;
Haynes does not obtain its higher-dimensional analogue.

Neither ingredient is used in our argument. Instead,
Lemma~\ref{lem:aggregate} controls the nontrivial rational characters
by cancellation and a packing argument on a $q^{-1}$-grid in $\T^h$.
Geometrically, Haynes's zone lemma and our construction both use
Jacobian corrections, but they play different roles: rather than an
iterative hierarchy of geometric corrections, a single global map
$\Phi$ absorbs all sufficiently small resonant packets. The subsequent
dyadic pullback of Lemma~\ref{lem:pullback} works in every dimension.
The residual estimate of Theorem~\ref{thm:residual} is uniform in the
rotation vector, phase, and interval length, for fixed active rank and
fixed resonance parameter $\eps$. This uniform analytic bound avoids
quantitative Diophantine hypotheses; the bi-Lipschitz constants of the
geometric correction may still depend on the particular cut-and-project
set.

\paragraph{\textbf{Scope of the interval assumption.}}
The use of an interval window is essential to the present analytic
estimates. Its Fourier coefficients have the $1/|k|$ structure of two
endpoint contributions; the complete packet of frequencies divisible
by an integer is again a rescaled centered interval function; and the
relevant Fourier tails can be controlled by distances to two endpoints.
These properties allow the residual discrepancy estimate to be uniform
without a quantitative Diophantine hypothesis. Although the indicator
of a finite union of intervals is a sum of interval indicators, extending
the argument would require tracking the additional endpoint contributions
through the complete-packet estimates, Fourier tails, and geometric
correction. We do not pursue this extension here, nor do we treat internal
spaces of dimension greater than one. We also do not claim the same
conclusion for arbitrary regular windows: the counterexample in
\cite{HaynesNonrectifiable2026} shows that such a statement would be
false even in the plane.

\subsection{Organization of the paper}

Section~\ref{sec:normal-form} develops the active normal form, settles
active rank one, and recalls the discrepancy criterion.
Section~\ref{sec:packets} introduces primitive strong resonances and
extracts their Fourier packets. Section~\ref{sec:fourier-tools}
supplies Fourier and rational-cancellation tools, and
Section~\ref{sec:active-discrepancy} defines the unaliased residual
and proves Theorem~\ref{thm:residual}.
Finally, Section~\ref{sec:geometric-rectification} constructs the
geometric correction, establishes the dyadic pullback lemma, and
completes the proof of \hyperlink{main-theorem}{Main Theorem}.
Appendix~\ref{app:exceptional-discrepancy} illustrates why the original
counting discrepancy need not satisfy the summable criterion.

\section{Preliminaries and active normal form}\label{sec:normal-form}

We begin by fixing notation and recalling the definition of
cut-and-project sets. We then establish the active cellular normal
form, treat active rank one, and recall the discrepancy criterion
used in the proof of the Main Theorem.

\subsection{Notation and cut-and-project sets}

Write $\T=\R/\Z$ for the circle. We use $x\cdot y$ for the
standard Euclidean inner product, $\|x\|$ for the Euclidean norm,
$\Ball(x,r)$ for the open Euclidean ball of radius $r$ centered at
$x$ (in the relevant dimension), $\N=\{1,2,3,\ldots\}$,
$\N_0=\N\cup\{0\}$,
and $\one_A$ for the indicator function of a set $A$.
For a Lebesgue-measurable subset $A$ of a Euclidean space, we write
$|A|$ for its Lebesgue measure in the relevant dimension;
for finite sets we use $\#A$ for cardinality. In particular, $|x|$
denotes the absolute value when $x$ is a scalar, whereas $\|x\|$
denotes the Euclidean norm when $x$ is a vector.
For each $d\ge1$, write $\upsilon_d=|\Ball(0,1)|$ for the
Lebesgue measure of the unit ball in $\R^d$, and write $\mathcal H^k$ for
the $k$-dimensional Hausdorff measure.

Throughout the paper the physical dimension $d$ is fixed. Once the
active rank $h$ is introduced, it is fixed as well. Constants may depend
on $d$; subscripts such as $C_{\eps,h}$, $C_h$, and $C_{K,d}$ record
additional relevant parameters.

A closed axis-parallel cube of side $L>0$ has the form
$a+[0,L]^d$; its open and half-open counterparts are
$a+(0,L)^d$ and $a+[0,L)^d$, respectively. Unless explicitly
stated otherwise, cubes used for discrete counting and dyadic
partitions are half-open, with the left faces included and
right faces excluded. Open, closed, and half-open cubes with
the same center and side length have the same boundary.

For $d\ge1$, let $E\subset\R^{d+1}$ be a $d$-dimensional physical
space and let $E_{\rm int}$ be a complementary one-dimensional
internal space, with $\R^{d+1}=E\oplus E_{\rm int}$.
Write $\pi_E$ and $\pi_{\rm int}$ for the associated projections.
Let $\Gamma\subset\R^{d+1}$ be a lattice such that
$\pi_E|_\Gamma$ is injective and $\pi_{\rm int}(\Gamma)$ is
dense in $E_{\rm int}$. For a compact interval
$W\subset E_{\rm int}$ with nonempty interior and a shift
$w$ in $\R^{d+1}$, the associated cut-and-project set is
\begin{equation}
 \Lambda=\pi_E\bigl((\Gamma+w)\cap\pi_{\rm int}^{-1}(W)\bigr).
 \label{eq:model-set}
\end{equation}
Such a set is Delone in $E\simeq\R^d$. To see uniform
separation, suppose that two distinct selected points could have
physical distance tending to zero. Their difference vectors are
nonzero elements of $\Gamma$ with internal projections in the
compact set $W-W$. They therefore lie in a fixed compact set and
some nonzero lattice difference must repeat, with physical
projection zero in the limit. This contradicts the injectivity of
$\pi_E|_\Gamma$.

For relative density, fix a compact fundamental parallelepiped
$P$ of $\Gamma$ and a point $s$ in $E_{\rm int}$.
The translates $\operatorname{int}(W)-\pi_{\rm int}(\gamma)$,
with $\gamma$ in $\Gamma$, cover the compact set
$s-\pi_{\rm int}(P)$ by density of $\pi_{\rm int}(\Gamma)$.
Choose a finite subcover corresponding to
$\gamma_1,\ldots,\gamma_M$ in $\Gamma$. For any $x$ in $E$,
write $(x,s)-w=\gamma+p$ with $\gamma$ in $\Gamma$ and
$p$ in $P$. For some $i$, the point
$\gamma+w+\gamma_i$ has internal projection in
$\operatorname{int}(W)$, so
$\lambda=\pi_E(\gamma+w+\gamma_i)$ belongs to $\Lambda$.
Since $x-\lambda=\pi_E(p-\gamma_i)$ and $P$ is compact,
$\|x-\lambda\|$ is bounded independently of $x$.

\subsection{Active cellular normal form}

For the remainder of the proof, fix $d\ge2$ and the above data.
Identify $E_{\rm int}$ with $\R$ and write $W=[a,b]$ with $a<b$.
Let
$e_1,\ldots,e_{d+1}$ be the standard basis of $\R^{d+1}$.
Choose a basis of $\Gamma$,
and let $T:\R^{d+1}\to E\oplus E_{\rm int}$ be the linear
isomorphism mapping $e_1,\ldots,e_{d+1}$, in this order, to that basis.
Thus $T(\Z^{d+1})=\Gamma$. Put
\[
 \ell=\pi_{\rm int}\circ T:\R^{d+1}\to\R.
\]
The subgroup $\ell(\Z^{d+1})=\pi_{\rm int}(\Gamma)$ has rational rank $h+1$, with $h$ as in \eqref{eq:active-rank}.
Since it is dense in $\R$, it is not cyclic, and hence $h\ge1$; since it
is generated by $d+1$ elements, $h\le d$.

The reduction of codimension-one cut-and-project sets to
rotations of the circle is well known; see, for example,
\cite[Section~2]{Haynes}. The following results give a
formulation adapted to our setting, including the periodic
directions and intervals of arbitrary length.

\begin{lemma}[Unimodular active coordinates]\label{lem:active-unimodular}
Identify $\R^{d+1}$ with $\R^h\times\R\times\R^{d-h}$
and write its elements as $(n,k,z)$. There exists
$U$ in $GL_{d+1}(\Z)$ whose last $d-h$ columns form a basis
of $\ker\ell\cap\Z^{d+1}$. Writing
$\beta_i=\ell(Ue_i)$ for $1\le i\le h$,
$\beta=(\beta_1,\ldots,\beta_h)$, and
$c=\ell(Ue_{h+1})$, we may arrange that $c>0$ and that
$\beta_1,\ldots,\beta_h,c$ are linearly independent
over $\Q$. For every $(n,k,z)$ in $\Z^h\times\Z\times\Z^{d-h}$,
we have
\begin{equation}
 (\ell\circ U)(n,k,z)=\beta\cdot n+ck.
 \label{eq:ell-normal}
\end{equation}
\end{lemma}

\begin{proof}
Let $\mathcal N=\ker\ell\cap\Z^{d+1}$. By the first isomorphism
theorem, $\Z^{d+1}/\mathcal N\simeq\ell(\Z^{d+1})$.
Since $\ell(\Z^{d+1})$ is a finitely generated torsion-free
abelian group of rank $h+1$, it is free. Consequently,
$\mathcal N$ has rank $d-h$ and is a direct summand of $\Z^{d+1}$.
Indeed, lifting a basis of $\ell(\Z^{d+1})$ and adjoining
a basis of $\mathcal N$ gives a basis of $\Z^{d+1}$.

Choose $U$ in $GL_{d+1}(\Z)$ whose last $d-h$ columns form
a basis of $\mathcal N$, changing the sign of the $(h+1)$-st column
if necessary so that $\ell(Ue_{h+1})>0$.
The first $h+1$ columns of $U$ project to a basis of
$\ell(\Z^{d+1})$, so their images under $\ell$ are
linearly independent over $\Q$. The last $d-h$ columns
lie in $\mathcal N$, and hence \eqref{eq:ell-normal} follows.
Both sides of \eqref{eq:ell-normal} are real-linear functions,
so the identity also holds for every $(n,k,z)$ in $\R^{d+1}$.
\end{proof}

Fix $U$, $\beta$ and $c$ as in Lemma~\ref{lem:active-unimodular},
and put $t=\pi_{\rm int}(w)$. Define
\begin{equation}
 \begin{aligned}
 Q&=\left\lfloor\frac{b-a}{c}\right\rfloor,
 &\rho&=\frac{b-a}{c}-Q,\\
 \theta&=\frac{a-t}{c}\pmod1,
 &\omega&=-\frac{\beta}{c}\pmod{\Z^h}.
 \end{aligned}
 \label{eq:normal-form-parameters}
\end{equation}
The mean fiber count is the positive real number
\begin{equation}
 \bar\rho\defeq Q+\rho=\frac{b-a}{c}>0.
 \label{eq:mean-fiber-count}
\end{equation}
The rational independence of $\beta_1,\ldots,\beta_h,c$
implies that $1$ and the coordinates of any lift of
$\omega$ to $\R^h$ are linearly independent over $\Q$.
Let $I\subset\T$ be the image of $(1-\rho,1]$ under the
quotient $\R\to\T$ when $\rho>0$; if $\rho=0$,
put $I=\varnothing$. Define $\iota:\Z^h\to\{0,1\}$ by
\[
 \iota(n)=\one_{\Z}\left(\frac{b-t-\beta\cdot n}{c}\right).
\]

The fiber counts below rest on the following elementary count, which is
used again in Lemma~\ref{lem:interval-packets}.

\begin{lemma}\label{lem:integer-count}
Let $L\ge0$, write $L=L_0+\rho_L$ with $L_0$ in $\N_0$ and $\rho_L$ in
$[0,1)$, and let $I_L\subset\T$ be the image of $(1-\rho_L,1]$, so that
$I_L=\varnothing$ when $\rho_L=0$. Then, for every real number $x$,
\begin{equation}
 \#\bigl(\Z\cap[x,x+L)\bigr)=L_0+\one_{I_L}(x\bmod1).
 \label{eq:integer-count}
\end{equation}
\end{lemma}

\begin{proof}
The integers in $[x,x+L)$ are those $n$ with
$\lceil x\rceil\le n\le\lceil x+L\rceil-1$, so their number is
$\lceil x+L\rceil-\lceil x\rceil$. Write $x=\lfloor x\rfloor+s$, with
$s$ in $[0,1)$. If $s=0$, this number is $\lceil L\rceil$, which equals
$L_0+1$ when $\rho_L>0$ and $L_0$ when $\rho_L=0$; correspondingly, the
point $x\bmod1$, which is the image of $1$, belongs to $I_L$ exactly when
$\rho_L>0$. If $0<s<1$, the number is
$\lceil s+L\rceil-1=L_0+\lceil s+\rho_L\rceil-1$. Since
$0<s+\rho_L<2$, it equals $L_0+1$ when $s>1-\rho_L$ and $L_0$ otherwise.
In both cases we obtain \eqref{eq:integer-count}.
\end{proof}

\begin{proposition}[Active cellular normal form]\label{prop:normal-form}
There exist an invertible affine map $F:E\to\R^d$,
a constant $D>0$, and a family of finite sets
$(X_{n,z})_{(n,z)\in\Z^h\times\Z^{d-h}}$ in $\R^d$
such that
\begin{equation}
 F(\Lambda)=\bigsqcup_{(n,z)\in\Z^h\times\Z^{d-h}}X_{n,z}.
 \label{eq:fiber-decomposition}
\end{equation}
For every $(n,z)$ in $\Z^h\times\Z^{d-h}$, we have
\begin{equation}
 X_{n,z}\subset\Ball((n,z),D),
 \label{eq:fiber-localization}
\end{equation}
and
\begin{equation}
 \#X_{n,z}=Q+\one_I(\theta+n\cdot\omega)+\iota(n).
 \label{eq:fiber-count}
\end{equation}
Furthermore, for every $n$ in $\Z^h$ and all $z$ and $m$ in $\Z^{d-h}$,
\begin{equation}
 X_{n,z+m}=X_{n,z}+(0,m).
 \label{eq:fiber-periodicity}
\end{equation}

The function $\iota$ is supported on at most one
point. In particular, if
$\sup W\notin\pi_{\rm int}(\Gamma+w)$,
then $\iota\equiv0$. Finally, $\Lambda$ has a lattice of physical
periods of rank $d-h$.
\end{proposition}

The normal form reduces the counting problem to a circle action.
Indeed, \eqref{eq:normal-form-parameters},
\eqref{eq:mean-fiber-count}, and \eqref{eq:fiber-count}
give, for every $(n,z)$ in $\Z^h\times\Z^{d-h}$,
\begin{equation}
 \#X_{n,z}-\bar\rho
 =\one_I(\theta+n\cdot\omega)-\rho+\iota(n).
 \label{eq:centered-fiber-discrepancy}
\end{equation}
Here we subtract the mean fiber count $\bar\rho$, rather than
its integer part $Q$, to isolate the centered interval indicator.
Thus fiber-count discrepancies are governed by the centered
interval indicator along the $\Z^h$-action
$\vartheta\mapsto\vartheta+n\cdot\omega$ on $\T$;
the periodic coordinates only repeat the same counts.

\begin{proof}[Proof of Proposition~\ref{prop:normal-form}]
Put $T_U=T\circ U$ and $\ell_U=\ell\circ U$.
Consider first the half-open interval $[a,b)$.
By \eqref{eq:ell-normal}, the shifted lattice point
$T_U(n,k,z)+w$ is selected by this interval if and only if
\begin{equation}
 a\le\beta\cdot n+ck+t<b.
 \label{eq:selection}
\end{equation}
Recall from \eqref{eq:normal-form-parameters} that
$(b-a)/c=Q+\rho$, where $Q$ is in $\N_0$ and $\rho$ is in $[0,1)$.
For every $n$ in $\Z^h$, put
\[
 x_n=\frac{a-t-\beta\cdot n}{c}.
\]
The admissible integers $k$ are those in
$[x_n,x_n+Q+\rho)$. By Lemma~\ref{lem:integer-count}, applied with
$L=Q+\rho$, their number is $Q+\one_I(x_n\bmod1)$.
By \eqref{eq:normal-form-parameters},
$x_n\bmod1=\theta+n\cdot\omega$.

Put $A=\pi_E\circ T_U$. By \eqref{eq:ell-normal},
the map $(n,z)\mapsto(n,-\beta\cdot n/c,z)$ is a
linear isomorphism from $\R^d$ onto $\ker\ell_U$.
Since $T_U$ maps $\ker\ell_U$ isomorphically onto $E$,
the map $B:\R^d\to E$ defined by
\[
 B(n,z)=A\left(n,-\frac{\beta\cdot n}{c},z\right)
\]
is a linear isomorphism. For every
$(n,k,z)$ in $\R^h\times\R\times\R^{d-h}$,
\[
 A(n,k,z)=B(n,z)+
 \left(k+\frac{\beta\cdot n}{c}\right)A(e_{h+1}).
\]

Put $v=B^{-1}A(e_{h+1})$ and define the invertible affine
map $F:E\to\R^d$ for every $y$ in $E$ by
$F(y) :=B^{-1}(y-\pi_E(w))$.
 Then
\begin{equation}
 F\bigl(\pi_E(T_U(n,k,z)+w)\bigr)
 =(n,z)+\left(k+\frac{\beta\cdot n}{c}\right)v.
 \label{eq:fiber-coordinates}
\end{equation}

For every $(n,z)$ in $\Z^h\times\Z^{d-h}$, define
\[
 X_{n,z}:=
 \left\{
 (n,z)+\left(k+\frac{\beta\cdot n}{c}\right)v
 : k\in\Z,\ 
 a\le\beta\cdot n+ck+t\le b
 \right\}.
\]
By \eqref{eq:ell-normal}, the admissible values of $k$
do not depend on $z$. Together with
\eqref{eq:fiber-coordinates}, this proves
\eqref{eq:fiber-periodicity}.

For every such $k$, the selection condition for
$W=[a,b]$ gives
\[
 \frac{a-t}{c}\le k+\frac{\beta\cdot n}{c}
 \le\frac{b-t}{c}.
\]
Consequently, in the Euclidean norm we may take
\[
 D=1+\frac{\|v\|}{c}
 \max\{|a-t|,|b-t|\}.
\]
Then $X_{n,z}\subset\Ball((n,z),D)$ for every
$(n,z)$ in $\Z^h\times\Z^{d-h}$.
Since $\pi_E$ is injective on $\Gamma$ and $F$ is
invertible, the fibers are pairwise disjoint.
This proves \eqref{eq:fiber-decomposition} and
\eqref{eq:fiber-localization}.

It remains to prove \eqref{eq:fiber-count}.
The original window $W=[a,b]$ differs from $[a,b)$
only at the right endpoint $b$.
By \eqref{eq:ell-normal} and the rational independence
of $\beta_1,\ldots,\beta_h,c$, the equation
\[
 \beta\cdot n+ck=b-t
\]
has at most one solution $(n,k)$ in
$\Z^h\times\Z$. If such a solution exists, the
additional point occurs for every $z$ in $\Z^{d-h}$.
Thus $\iota(n)$ equals $1$ for at most one $n$ and
vanishes elsewhere. In particular, if
$\sup W\notin\pi_{\rm int}(\Gamma+w)$, then
$\iota\equiv0$. This proves \eqref{eq:fiber-count}.

Finally, \eqref{eq:fiber-decomposition} and
\eqref{eq:fiber-periodicity} imply that
$F(\Lambda)+(0,m)=F(\Lambda)$ for every
$m$ in $\Z^{d-h}$. Since the linear part of
$F^{-1}$ is $B$, the group
$B(\{0\}\times\Z^{d-h})$ is a lattice of physical
periods of $\Lambda$ of rank $d-h$.
\end{proof}

\subsection{The case of active rank one}

The case $h=1$ admits a direct geometric argument, since the
normal form has $d-1$ independent periodic directions.

\begin{proposition}[The case $h=1$]\label{prop:h-one}
If the active rank is $h=1$, then $\Lambda$ is bi-Lipschitz equivalent to a
lattice.
\end{proposition}

\begin{proof}
Let $Y=F(\Lambda)$, where $F$ is the affine map given by
Proposition~\ref{prop:normal-form}. By \eqref{eq:fiber-periodicity}, for every $m$ in $\Z^{d-1}$ we have $Y+(0,m)=Y$.

Put
\[
 Y_0:=Y\cap\bigl(\R\times[0,1)^{d-1}\bigr).
\]
By the invariance of $Y$ under translations by
$(0,m)$, with $m$ in $\Z^{d-1}$, we have
\begin{equation}
 Y=\bigsqcup_{y\in Y_0}
 \bigl(y+(\{0\}\times\Z^{d-1})\bigr).
 \label{eq:periodic-orbit-decomposition}
\end{equation}
Since $Y$ is relatively dense, choose $R_Y>0$ so that
every point of $\R^d$ is at distance at most $R_Y$ from $Y$.
By \eqref{eq:periodic-orbit-decomposition}, for every $s$ in
$\R$ some point of $Y_0$ has first coordinate within $R_Y$
of $s$. Moreover, $Y_0$ meets each bounded strip
$[a,b]\times[0,1)^{d-1}$ in finitely many points, since
$Y$ is uniformly discrete. Thus its first coordinates are
unbounded in both directions and locally finite, so we may
enumerate $Y_0$ as $\{y_j=(s_j,t_j):j\in\Z\}$, with
$s_j$ in $\R$, $t_j$ in $[0,1)^{d-1}$, and
$s_j\le s_{j+1}$ for every $j$ in $\Z$.
Points with the same first coordinate are
ordered arbitrarily.

Since $Y$ is uniformly discrete, there is $r_Y>0$
such that the balls $\Ball(y,r_Y)$, with $y$ in $Y$,
are pairwise disjoint. For every $s$ in $\R$
and every $L\ge0$, the balls centered at the points of
$Y_0$ in $[s,s+L]\times[0,1)^{d-1}$ are contained in
\[
 [s-r_Y,s+L+r_Y]\times[-r_Y,1+r_Y]^{d-1}.
\]
Since $L+2r_Y\le(1+2r_Y)(L+1)$, comparing volumes gives
\[
 \#\{j:s_j\in[s,s+L]\}\le C_0(L+1),
 \text{ where }C_0\defeq\frac{(1+2r_Y)^d}{\upsilon_d\,r_Y^d}.
\]

The gap between two consecutive first coordinates cannot exceed
$2R_Y$: otherwise, the midpoint of a gap of length greater
than $2R_Y$ would be at distance greater than $R_Y$ from
every first coordinate $s_i$, contradicting the preceding
relative-density property. Therefore, for every $j$ in $\Z$,
\[
 0\le s_{j+1}-s_j\le 2R_Y.
\]

For all integers $j<k$, it follows that
\[
 s_k-s_j\le 2R_Y(k-j).
\]
On the other hand, applying the packing estimate
with $s=s_j$ and $L=s_k-s_j$, we obtain
\[
 k-j+1\le C_0(s_k-s_j+1).
\]
Thus, setting $C_1=\max\{C_0,2R_Y,1\}$, for all
$j,k$ in $\Z$ we have
\begin{equation}
 C_1^{-1}|j-k|-1\le |s_j-s_k|\le C_1|j-k|.
 \label{eq:transverse-quasi-isometry}
\end{equation}

By \eqref{eq:periodic-orbit-decomposition}, every point
of $Y$ has a unique representation $y_j+(0,m)$,
where $y_j$ belongs to $Y_0$, $j$ is in $\Z$,
and $m$ is in $\Z^{d-1}$.
Thus, the map
$\Theta:Y\to\Z^d$ defined by
\[
 \Theta(y_j+(0,m))=(j,m)
\]
is a bijection.

Let $x=y_j+(0,m)$ and $x'=y_k+(0,m')$ be points of $Y$.
Since $t_j,t_k$ belong to $[0,1)^{d-1}$, we have
$\|t_j-t_k\|\le\sqrt{d-1}$. By
\eqref{eq:transverse-quasi-isometry},
\[
\begin{aligned}
 \|x-x'\|
 &\le |s_j-s_k|+\|t_j-t_k+m-m'\|\\
 &\le C_1|j-k|+\|m-m'\|+\sqrt{d-1}\\
 &\le (C_1+1)\|\Theta(x)-\Theta(x')\|+\sqrt{d-1}.
\end{aligned}
\]
Similarly,
\[
\begin{aligned}
 \|\Theta(x)-\Theta(x')\|
 &\le |j-k|+\|m-m'\|\\
 &\le C_1|s_j-s_k|+C_1
       +\|t_j-t_k+m-m'\|+\sqrt{d-1}\\
 &\le (C_1+1)\|x-x'\|+C_1+\sqrt{d-1}.
\end{aligned}
\]

Since the balls of radius $r_Y$ centered at the points of $Y$ are
pairwise disjoint, $\|x-x'\|\ge2r_Y$ whenever $x\ne x'$.
Moreover, since $\Theta$ is injective and takes values
in $\Z^d$, we have
$\|\Theta(x)-\Theta(x')\|\ge1$ whenever $x\ne x'$.
Consequently, the preceding inequalities give
\[
 \|x-x'\|\le
 (C_1+1+\sqrt{d-1})\|\Theta(x)-\Theta(x')\|
\]
and
\[
 \|\Theta(x)-\Theta(x')\|\le
 \left(C_1+1+\frac{C_1+\sqrt{d-1}}{2r_Y}\right)
 \|x-x'\|.
\]
Thus $\Theta$ is bi-Lipschitz. Since $F$ is an
invertible affine map, $\Theta\circ F$ is a bi-Lipschitz
bijection from $\Lambda$ onto $\Z^d$.
\end{proof}

\subsection{Summable discrepancy criterion}

For higher active rank, we shall apply the rectifiability
criterion only after correcting the resonant part of the
density by a bi-Lipschitz map. The following theorem gives
an additive discrepancy condition sufficient for rectifiability;
it is a consequence of the
multiplicative criterion in \cite[Theorem~3.1]{APCG}.
The proof transfers the half-open cube counts to the closed
cube convention of the cited theorem and then passes to
sufficiently large scales.

\begin{theorem}[Summable discrepancy criterion]\label{thm:apcg}
Let $X\subset\R^d$, $d\ge2$, be a Delone set and let $\rho_0>0$.  Suppose that
there is a nonnegative sequence $(\sigma_k)_{k\ge0}$ such that for every
$k$ in $\N_0$ and every half-open axis-parallel cube
$S=v_0+[0,2^k)^d$, with $v_0$ in $\Z^d$, we have
\begin{equation}
 \bigl|\#(X\cap S)-\rho_0|S|\bigr|
 \le\sigma_k|S|\text{ and }
 \sum_{k=0}^{+\infty}\sigma_k<\infty.
 \label{eq:additive-apcg}
\end{equation}
Then $X$ is bi-Lipschitz equivalent to a lattice.
\end{theorem}

\begin{proof}
We apply \cite[Theorem~3.1]{APCG}, which states that
a Delone set $Z$ in $\R^d$ is bi-Lipschitz equivalent
to a lattice if there is $\rho_*>0$ such that
\[
 \prod_{k=1}^{+\infty}E_{\rho_*}^Z(2^k)<\infty,
\]
where
\[
 E_{\rho_*}^Z(L)=
 \sup_S\max\left\{
 \frac{\rho_*|S|}{\#(Z\cap S)},
 \frac{\#(Z\cap S)}{\rho_*|S|}
 \right\},
\]
and the supremum is taken over all \emph{closed}
axis-parallel cubes $S$ of side $L$ with vertices in $\Z^d$.
We first transfer the half-open hypothesis to these closed cubes.

Since $X$ is uniformly discrete, choose $s_X>0$ such that
any two distinct points of $X$ are at distance at least $s_X$,
and put $r_X=s_X/3$.
Let $L\ge1$, let $v_0$ be in $\Z^d$, and write
$S=v_0+[0,L]^d$ and $S^-=v_0+[0,L)^d$.
The points of $X\cap(S\setminus S^-)$ lie on the right-hand
faces of $S$. The balls of radius $r_X$ centered at those
points are pairwise disjoint. They lie in the union of $d$
rectangular slabs: for each right-hand face, the corresponding
slab has width $2r_X$ in the normal coordinate and side
length $L+2r_X$ in the other $d-1$ coordinates.
Thus the sum of the slab volumes is
$2dr_X(L+2r_X)^{d-1}$. Comparing this volume
with the disjoint balls gives
\[
 \#(X\cap(S\setminus S^-))
 \le \frac{2d}{\upsilon_d r_X^{d-1}}(L+2r_X)^{d-1}
 \le C_{X,d}L^{d-1},
\]
where the explicit admissible constant is
\[
 C_{X,d}\defeq
 \frac{2d(1+2r_X)^{d-1}}{\upsilon_d r_X^{d-1}}.
\]
Consequently, for every $k$ in $\N_0$ and every closed
cube $S=v_0+[0,2^k]^d$ with $v_0$ in $\Z^d$,
the half-open hypothesis implies
\[
 |\#(X\cap S)-\rho_0|S||
 \le (\sigma_k+C_{X,d}2^{-k})|S|.
\]
Put $\sigma_k^{\rm cl}\defeq\sigma_k+C_{X,d}2^{-k}$.
Since $\sum_{k\ge0}\sigma_k^{\rm cl}<\infty$,
there is $k_0$ in $\N$ such that
$\sigma_k^{\rm cl}\le\rho_0/2$ for every $k\ge k_0$.
For every closed cube $S$ of side $2^k$ with vertices
in $\Z^d$, the preceding estimate gives
\[
 \rho_0-\sigma_k^{\rm cl}
 \le\frac{\#(X\cap S)}{|S|}
 \le\rho_0+\sigma_k^{\rm cl}.
\]
Thus, for every $k\ge k_0$, we have
$\#(X\cap S)>0$ and
\[
 \frac{\#(X\cap S)}{\rho_0|S|}
 \le 1+\frac{\sigma_k^{\rm cl}}{\rho_0},
\]
while
\[
 \frac{\rho_0|S|}{\#(X\cap S)}
 \le\frac{1}{1-\sigma_k^{\rm cl}/\rho_0}
 \le 1+\frac{2\sigma_k^{\rm cl}}{\rho_0}.
\]
Consequently, for every $k\ge k_0$, we have
\[
 E_{\rho_0}^X(2^k)
 \le 1+\frac{2\sigma_k^{\rm cl}}{\rho_0}.
\]

To apply the criterion at all the required scales,
put
\[
 X'=2^{-k_0}X
 \text{ and }\rho_0'=2^{k_0d}\rho_0.
\]
Let $m$ be in $\N$, and let $S'$ be a closed
axis-parallel cube of side $2^m$ with vertices
in $\Z^d$. Then $S=2^{k_0}S'$ is a closed cube
of side $2^{m+k_0}$ with vertices in $\Z^d$,
and
\[
 \#(X'\cap S')=\#(X\cap S)\text{ and }
 \rho_0'|S'|=\rho_0|S|.
\]
Therefore, for every $m$ in $\N$, we have
\[
 E_{\rho_0'}^{X'}(2^m)
 \le 1+\frac{2\sigma_{m+k_0}^{\rm cl}}{\rho_0}.
\]
Since
\[
 \sum_{m=1}^{+\infty}\sigma_{m+k_0}^{\rm cl}<+\infty,
\]
the inequality $\log(1+x)\le x$ for $x\ge0$
implies that
\[
 \prod_{m=1}^{+\infty}E_{\rho_0'}^{X'}(2^m)
 <+\infty.
\]
By \cite[Theorem~3.1]{APCG}, the Delone set
$X'$ is bi-Lipschitz equivalent to a lattice.
The same conclusion holds for $X$, since
$X=2^{k_0}X'$.
\end{proof}

\section{Primitive resonances and packet extraction}\label{sec:packets}

This section identifies the primitive strong resonances associated
with the $\Z^h$-action on $\T$ induced by $\omega$, and constructs
their Fourier packets.

\subsection{Primitive strong resonances}

By Proposition~\ref{prop:h-one}, we may henceforth
assume that $h\ge2$. For every $x$ in $\R^h$, put
\[
 \|x\|_\infty=\max_{1\le i\le h}|x_i|.
\]
For every $x$ in $\R$, define its distance modulo one by
\[
 \normT{x}\defeq\min_{p\in\Z}|x-p|.
\]
We use the same notation for points of $\T$.
For every $\vartheta$ in $\T^h$, choose a lift
$\widetilde\vartheta$ in $\R^h$ and define
\[
 \normTh{\vartheta}
 =\min_{p\in\Z^h}\|\widetilde\vartheta-p\|_\infty.
\]

Fix
\begin{equation}
 0<\eps<\frac1{64}\text{ and }c_0=\frac18.
 \label{eq:constants}
\end{equation}
Put $\widetilde\omega=-\beta/c$, so that
$\omega=\widetilde\omega\bmod\Z^h$.
For every positive frequency $k$, let $p_k$ be a nearest
integer vector in $\Z^h$ to
$k\widetilde\omega$, and put
\[
 \xi_k=k\widetilde\omega-p_k.
\]
Thus,
\[
 \|\xi_k\|_\infty=\normTh{k\omega}.
\]
The vector $p_k$ is unique: the rational independence of
$1,\omega_1,\ldots,\omega_h$ excludes half-integer
coordinates of $k\widetilde\omega$.

The primitive resonances will identify the basic arithmetic
directions of exceptionally good simultaneous rational
approximation; strong multiples of a given primitive resonance
will be collected into a single Fourier packet.

\begin{definition}[Strong frequencies and primitive strong resonances]\label{def:strong-resonances}
A nonzero Fourier frequency $k$ in $\Z$ is called
\emph{strong} if
\begin{equation}
 |k|\normTh{k\omega}\le\eps.
 \label{eq:strong}
\end{equation}
A positive strong frequency $q$ is called
a \emph{primitive strong resonance} if
\[
 \gcd(p_{q,1},\ldots,p_{q,h},q)=1.
\]
\end{definition}

Primitivity is independent of the chosen lift: replacing
$\widetilde\omega$ by $\widetilde\omega+a$, with $a$ in $\Z^h$,
replaces $p_q$ by $p_q+qa$ and does not change the greatest
common divisor of the coordinates of $(p_q,q)$.

\begin{lemma}[Primitive reduction and separation]
\label{lem:separation}

Every positive strong frequency $k$ admits a unique decomposition
\[
 (p_k,k)=m(p_q,q),
\]
where $m$ is a positive integer and $q$ is a primitive
strong resonance.

If $q<q'$ are distinct primitive strong
resonances, then
\begin{equation}
 q'>\frac{q}{2\eps}>32q
 \label{eq:lacunarity}
\end{equation}
and
\begin{equation}
 q'\|\xi_q\|_\infty\ge1-2\eps^2.
 \label{eq:cross-separation}
\end{equation}

Consequently, for any increasing family $(q_j)_{j\in J}$
of primitive strong resonances, where $J$ is a finite or
infinite initial segment of $\N$ (possibly empty), we have
\begin{equation}
 \sum_{j\in J}q_j^{-1/2}<+\infty
 \text{ and } \sum_{j\in J}q_j^{-1}<+\infty.
 \label{eq:lacunary-series}
\end{equation}
\end{lemma}

For every positive strong frequency $k$, we call the unique
primitive strong resonance $q$ in Lemma~\ref{lem:separation}
the \emph{primitive strong resonance associated with $k$}.

\begin{proof}[Proof of Lemma~\ref{lem:separation}]
Let $k$ be a positive strong frequency. Put
\[
 m=\gcd(p_{k,1},\ldots,p_{k,h},k),
 q=\frac{k}{m}\text{ and }p=\frac{p_k}{m}.
\]
Then $(p,q)$ is primitive. By \eqref{eq:constants}
and \eqref{eq:strong}, we have
\[
 \|q\widetilde\omega-p\|_\infty
 =\frac{\|\xi_k\|_\infty}{m}
 \le\frac{\eps}{mk}<\frac12.
\]
Thus $p$ is the nearest integer vector to
$q\widetilde\omega$. Consequently,
$p_q=p$ and $\xi_q=\xi_k/m$.
By \eqref{eq:strong}, it follows that
\[
 q\|\xi_q\|_\infty
 =\frac{k\|\xi_k\|_\infty}{m^2}
 \le\frac{\eps}{m^2}\le\eps.
\]
Hence $q$ is a primitive strong resonance and
$(p_k,k)=m(p_q,q)$. Since $(p_q,q)$ is primitive,
$m$ is the greatest common divisor of the coordinates of
$(p_k,k)$; therefore both $m$ and $q$ are uniquely determined.

Now let $q<q'$ be distinct primitive
strong resonances. Put
\begin{equation}
 M=q'\xi_q-q\xi_{q'}
   =qp_{q'}-q'p_q\in\Z^h.
 \label{eq:integer-separation}
\end{equation}
If $M=0$, the vectors $(p_q,q)$ and
$(p_{q'},q')$ are proportional over $\Q$.
By B\'ezout's identity, two proportional primitive integer
vectors differ only by a sign. Since their last coordinates are
positive, they are equal, contradicting $q<q'$.
Therefore $M\ne0$, and
$\|M\|_\infty\ge1$.

Using \eqref{eq:strong} for both $q$ and $q'$, we obtain
\[
 1\le\|M\|_\infty
 \le q'\|\xi_q\|_\infty+q\|\xi_{q'}\|_\infty
 \le\eps\left(\frac{q'}q+\frac q{q'}\right).
\]
Suppose that $q'/q\le1/(2\eps)$.
Since $q<q'$, the preceding inequalities give
\[
 1\le\|M\|_\infty
 \le\frac12+\eps<1,
\]
a contradiction. Thus
\eqref{eq:lacunarity} holds.

Using \eqref{eq:integer-separation} again,
we obtain
\[
 q'\|\xi_q\|_\infty
 \ge\|M\|_\infty-q\|\xi_{q'}\|_\infty
 \ge1-\eps\frac q{q'}>1-2\eps^2,
\]
where the last inequality follows from
\eqref{eq:lacunarity}. This proves
\eqref{eq:cross-separation}.

Finally, if $J$ is empty, the sums in
\eqref{eq:lacunary-series} vanish. Otherwise, by
\eqref{eq:lacunarity}, $q_j>32^{j-1}q_1$ for
all $j$ in $J$ with $j\ge2$. Both sums are therefore
bounded by convergent geometric series, whether $J$ is
finite or infinite.
\end{proof}

\subsection{Fourier packet extraction}

Recall from the construction preceding Proposition~\ref{prop:normal-form} that $I\subset\T$
is the circle interval associated with the window and that its length
$\rho$ is given by \eqref{eq:normal-form-parameters}.
Define the \emph{centered interval function} $f:\T\to\R$ by
\begin{equation}
 f\defeq\one_I-\rho.
 \label{eq:centered-interval-function}
\end{equation}
Since $I$ has length $\rho$, the function $f$ has zero mean
on $\T$. For every $g$ in $L^1(\T)$ and
$k$ in $\Z$, define the Fourier coefficient
\[
 \widehat g(k)\defeq\int_\T g(t)\e^{-2\pi\ii kt}\,dt.
\]
Let $\psi:\T\to\R$ be the
\emph{midpoint-normalized sawtooth},
defined by
\begin{equation}
 \psi(x)\defeq
 \begin{cases}
 x-\frac12,&0<x<1,\\
 0,&x=0,
 \end{cases}
 \label{eq:midpoint-sawtooth}
\end{equation}
and extended periodically with period one.

Since $I$ is the image of $(1-\rho,1]$
in $\T$, we have
\[
 f(x)=\psi(x)-\psi(x+\rho)
\]
for almost every $x$ in $\T$. For every nonzero integer $k$,
the constant part of $f$ has zero $k$-th Fourier coefficient.
Direct integration over $I=(-\rho,0]$ therefore gives
\begin{equation}
 \widehat f(k)
 =\int_{-\rho}^{0}\e^{-2\pi\ii kt}\,dt
 =\frac{\e^{2\pi\ii k\rho}-1}{2\pi\ii k}
 \text{ and }
 |\widehat f(k)|\le\frac1{\pi|k|}.
 \label{eq:interval-fourier}
\end{equation}

\begin{lemma}
\label{lem:sine-harmonic}
For every positive integer $M$, put
\[
 H_M(x)\defeq\sum_{m=1}^M
 \frac{\sin(2\pi mx)}m.
\]
Then
\[
 \|H_M\|_\infty\le\pi+1.
\]
\end{lemma}

\begin{proof}
Put $y=\normT{x}$. If $y=0$, then
$H_M(x)=0$. Otherwise, let
$N=\lfloor(2y)^{-1}\rfloor$.
Since $|\sin(2\pi mx)|\le2\pi my$,
\[
 \sum_{m=1}^{\min(M,N)}
 \frac{|\sin(2\pi mx)|}{m}
 \le2\pi yN\le\pi.
\]
On the other hand, the geometric-series
identity gives, for integers $a\le b$,
\[
 \left|\sum_{m=a}^b\sin(2\pi mx)\right|
 \le\frac1{|\sin(\pi x)|}
 \le\frac1{2y}.
\]
If $M>N$, summation by parts yields
\[
 \left|\sum_{m=N+1}^M
 \frac{\sin(2\pi mx)}m\right|
 \le\frac1{2y(N+1)}<1.
\]
Thus $|H_M(x)|\le\pi+1$.
\end{proof}

Strong Fourier frequencies can make large contributions
to box averages. We extract finite packets of their
multiples, indexed by primitive strong resonances, and
separate them from the residual that will be estimated
in Section~\ref{sec:active-discrepancy}.

Let $(q_j)_{j\in J}$ be the increasing
enumeration of all primitive strong
resonances, where $J$ is a possibly empty,
finite or infinite initial segment of $\N$.
All sums indexed by packet labels are taken over $j$ in $J$,
including truncated sums; in particular, an empty sum is zero.

For every $j$ in $J$, rational independence of
$1,\omega_1,\ldots,\omega_h$ implies
$\xi_{q_j}\ne0$. Its norm is therefore positive,
and we may define
\begin{equation}
 \delta_j=\|\xi_{q_j}\|_\infty
 \text{ and }
 M_j=\left\lfloor\frac{c_0}{\delta_j}\right\rfloor.
 \label{eq:packet-cutoff}
\end{equation}
By \eqref{eq:strong} for $q_j$ and \eqref{eq:constants},
\[
 M_j\ge\left\lfloor\frac{c_0q_j}{\eps}\right\rfloor
 \ge8q_j\ge8.
\]
For every $j$ in $J$ and every integer $m$ with
$0<|m|\le M_j$, we have
\[
 \|m\xi_{q_j}\|_\infty\le c_0<\frac12.
\]
Thus $mp_{q_j}$ is the unique nearest integer
vector to $mq_j\widetilde\omega$.

The cutoff in \eqref{eq:packet-cutoff} ensures that the
nearest-integer approximation scales without wrapping around
$\Z^h$: for $0<|m|\le M_j$, the nearest integer vector to
$mq_j\widetilde\omega$ is $mp_{q_j}$. This motivates the term
\emph{unaliased}. Define the \emph{unaliased frequency packet}
\begin{equation}
 \mathcal P_j=
 \{mq_j:m\in\Z,\ 0<|m|\le M_j\}.
 \label{eq:packet-frequencies}
\end{equation}
Let \(\mathcal P\) denote the set of all extracted
frequencies:
\begin{equation}
 \mathcal P=\bigcup_{j\in J}\mathcal P_j.
 \label{eq:extracted-frequencies}
\end{equation}
Define the corresponding trigonometric polynomial
$U_j:\T\to\C$ by
\begin{equation}
 U_j(\vartheta)=
 \sum_{k\in\mathcal P_j}
 \widehat f(k)\e^{2\pi\ii k\vartheta}.
 \label{eq:packet}
\end{equation}
Since $\mathcal P_j$ is symmetric, excludes zero, and $f$ is
real-valued, each $U_j$ is real-valued and has zero mean.

\begin{lemma}[Unaliased packets]\label{lem:unalias}
The sets $\mathcal P_j$, with $j$ in $J$,
are pairwise disjoint. For every $j$ in $J$,
\begin{equation}
 \|U_j\|_\infty\le\frac{3}{q_j}
 \text{ and }
 \sum_{j\in J}\sqrt{\|U_j\|_\infty}<+\infty.
 \label{eq:packet-amplitude}
\end{equation}
Every nonzero strong frequency belongs
to exactly one of the sets $\mathcal P_j$.
\end{lemma}

\begin{proof}
We first prove that the sets $\mathcal P_j$
are pairwise disjoint. Suppose that
\[
 mq_i=nq_j
\]
for some $i,j$ in $J$ and positive integers
$m\le M_i$ and $n\le M_j$. Then
\[
 mp_{q_i}-np_{q_j}
 =n\xi_{q_j}-m\xi_{q_i}\in\Z^h.
\]
By \eqref{eq:packet-cutoff},
\[
 \|mp_{q_i}-np_{q_j}\|_\infty
 \le m\delta_i+n\delta_j
 \le2c_0<1.
\]
Thus $mp_{q_i}=np_{q_j}$, and hence
\[
 m(p_{q_i},q_i)=n(p_{q_j},q_j).
\]
Since both integer vectors are primitive,
taking the greatest common divisor of their
coordinates gives $m=n$. Therefore
$q_i=q_j$, and so $i=j$.
The argument for negative frequencies is
identical. This proves that the sets
$\mathcal P_j$ are pairwise disjoint.

We next prove the amplitude estimate.
By \eqref{eq:interval-fourier} and
\eqref{eq:packet},
\[
 U_j(\vartheta)=
 \frac1{\pi q_j}
 \left(
 H_{M_j}(q_j(\vartheta+\rho))
 -H_{M_j}(q_j\vartheta)
 \right).
\]
Lemma~\ref{lem:sine-harmonic} gives
\[
 \|U_j\|_\infty
 \le\frac{2(\pi+1)}{\pi q_j}
 <\frac3{q_j}.
\]
By \eqref{eq:lacunarity}, the series
$\sum_{j\in J}q_j^{-1/2}$ converges.
Thus
\[
 \sum_{j\in J}\sqrt{\|U_j\|_\infty}
 \le\sqrt{3}\sum_{j\in J}q_j^{-1/2}
 <+\infty.
\]
This proves \eqref{eq:packet-amplitude}.

Finally, let $k$ be a nonzero strong
frequency. By Lemma~\ref{lem:separation},
there are $j$ in $J$ and a positive integer
$m$ such that
\[
 |k|=mq_j
 \text{ and }\xi_{|k|}=m\xi_{q_j}.
\]
Since $|k|$ is strong,
\[
 m^2q_j\delta_j
 =|k|\|\xi_{|k|}\|_\infty
 \le\eps.
\]
Therefore,
\[
 m\delta_j
 \le\frac{\eps}{mq_j}
 \le\eps<c_0.
\]
It follows that $m\le M_j$, and hence
$k$ belongs to $\mathcal P_j$.
Uniqueness follows from the pairwise
disjointness proved above.
\end{proof}

Membership in a packet does not, by itself, imply that the
corresponding frequency is strong.

By Lemma~\ref{lem:unalias}, all nonzero strong Fourier modes
of $f$ have been extracted into the packets. We next develop the
tools needed to control the discrepancy of the remaining part.

\section{Fourier tools and rational cancellation}
\label{sec:fourier-tools}

We develop the Fourier estimates needed to control the active box
averages of the remaining part of the interval function. Positive trigonometric
approximation controls nonresonant scales, while complete interval
packets and aggregate rational-character cancellation supply the
estimates used at resonant scales. These tools are
combined in Section~\ref{sec:active-discrepancy} to prove the
summable residual discrepancy theorem.

For every positive integer $R$, every
bounded function $g:\T\to\C$, and every
$\vartheta$ in $\T$, define
the \emph{active box average}
\begin{equation}
 A_R^{(h)}g(\vartheta)
 =\frac1{R^h}
 \sum_{n\in\{0,\ldots,R-1\}^h}
 g(\vartheta+n\cdot\omega).
 \label{eq:active-box-average}
\end{equation}

\subsection{Complete interval packets}

We first decompose the centered interval function into
Fourier classes modulo a positive integer $q$. The
frequencies divisible by $q$ form the complete interval
packet; the remaining classes will be controlled by
rational-character cancellation. Both estimates will
be used at resonant scales in the proof of
Theorem~\ref{thm:residual}.

For every positive integer $q$, define
\[
 P_qf(\vartheta)=\frac1q\sum_{s=0}^{q-1}
 f\left(\vartheta+\frac sq\right),
\]
and, for every $\nu$ in $\Z/q\Z$, define
\[
 \Pi_{q,\nu}f(\vartheta)
 =\frac1q\sum_{s=0}^{q-1}
 \e^{-2\pi\ii\nu s/q}
 f\left(\vartheta+\frac sq\right).
\]

\begin{lemma}[Interval packet structure]
\label{lem:interval-packets}
For every positive integer $q$, put
\[
 \rho_q=q\rho-\lfloor q\rho\rfloor,
\]
and let $I_q$ be the image of
$(1-\rho_q,1]$ in $\T$.
Then
\begin{equation}
 P_qf(\vartheta)
 =\frac1q\bigl(\one_{I_q}(q\vartheta)-\rho_q\bigr).
 \label{eq:complete-packet}
\end{equation}

For every nonzero $\nu$ in $\Z/q\Z$,
let $\widetilde\nu$ be its representative
in $(-q/2,q/2]$, and put
$\nu^*=|\widetilde\nu|$.
There is $H_\nu$ in $BV(\T)$ such that
\begin{equation}
 \Pi_{q,\nu}f(\vartheta)
 =\e^{2\pi\ii\widetilde\nu\vartheta}
 H_\nu(q\vartheta),
 \label{eq:affine-packet}
\end{equation}
and
\begin{equation}
 \|H_\nu\|_\infty\le\frac{1}{2\nu^*}
 \text{ and }
 \Var(H_\nu)\le\frac{\pi+2}{q}.
 \label{eq:affine-bv}
\end{equation}
\end{lemma}

\begin{proof}
Put $L_q=\lfloor q\rho\rfloor$, so that
$q\rho=L_q+\rho_q$.
Since $I$ is the image of $(-\rho,0]$
in $\T$, for every $\vartheta$ in $\T$,
choosing a real representative, the condition
$\vartheta+s/q$ in $I$ means that
$-q\vartheta-q\rho<s-q\ell\le -q\vartheta$
for some integer $\ell$. For each $s$, this integer is
unique because $0\le\rho<1$ makes the interval of
admissible values of $s-q\ell$ shorter than $q$.
Conversely, each such integer is congruent to a unique
$s$ in $\{0,\ldots,q-1\}$ modulo $q$. Hence
\begin{equation}
 \#\left\{s\in\{0,\ldots,q-1\}:
 \vartheta+\frac sq\in I\right\}
 =
 \#\bigl(\Z\cap(-q\vartheta-q\rho,-q\vartheta]\bigr).
 \label{eq:interval-grid-count}
\end{equation}
The reflection $x\mapsto-x$ maps the set on the right of
\eqref{eq:interval-grid-count} bijectively onto
$\Z\cap[q\vartheta,q\vartheta+q\rho)$. Since
$q\rho=L_q+\rho_q$, Lemma~\ref{lem:integer-count} shows that
the count equals $L_q+\one_{I_q}(q\vartheta)$.
Consequently,
\[
 P_qf(\vartheta)
 =\frac1q\bigl(
 L_q+\one_{I_q}(q\vartheta)-q\rho
 \bigr)
 =\frac1q\bigl(
 \one_{I_q}(q\vartheta)-\rho_q
 \bigr).
\]
This proves \eqref{eq:complete-packet}.

Let $\nu$ be a nonzero element of $\Z/q\Z$,
and put $G_\nu=\Pi_{q,\nu}f$.
Changing the summation index in the
definition of $\Pi_{q,\nu}$ gives
\[
 G_\nu(\vartheta+1/q)
 =\e^{2\pi\ii\widetilde\nu/q}G_\nu(\vartheta).
\]
For every $x$ in $\R$, define
$
 H_\nu(x)=
 \e^{-2\pi\ii\widetilde\nu x/q}G_\nu(x/q).
$
The preceding identity gives
\[
 H_\nu(x+1)
 =\e^{-2\pi\ii\widetilde\nu(x+1)/q}
 G_\nu\left(\frac xq+\frac1q\right)
 =\e^{-2\pi\ii\widetilde\nu x/q}
 G_\nu(x/q)
 =H_\nu(x).
\]
Thus $H_\nu$ defines a function on $\T$, and
$
 G_\nu(\vartheta)
 =\e^{2\pi\ii\widetilde\nu\vartheta}
 H_\nu(q\vartheta).
$
This proves \eqref{eq:affine-packet}.

Since $\nu$ is nonzero modulo $q$, the
constant term $-\rho$ in
\eqref{eq:centered-interval-function} has zero
weighted average in the definition of $G_\nu$.
For every $\vartheta$ in $\T$, choose a
real representative and put
\[
 \mathcal B_\vartheta=
 \Z\cap(-q(\vartheta+\rho),-q\vartheta].
\]
By \eqref{eq:interval-grid-count}, the
selected indices correspond to the elements
of $\mathcal B_\vartheta$ through reduction modulo $q$.
Indeed,
\[
 \vartheta+\frac sq\in I
 \iff s\equiv r\pmod q
 \text{ for some }r\in \mathcal B_\vartheta.
\]
Since the interval defining $\mathcal B_\vartheta$
has length $q\rho<q$, its elements are
distinct modulo $q$.
If $\mathcal B_\vartheta$ is nonempty, there are
integers $r_0$ and $L\ge1$ such that
$
 \mathcal B_\vartheta=\{r_0,\ldots,r_0+L-1\}.
$
Consequently,
\[
 G_\nu(\vartheta)
 =\frac1q\sum_{r\in \mathcal B_\vartheta}
 \e^{-2\pi\ii\widetilde\nu r/q}
 =\frac{\e^{-2\pi\ii\widetilde\nu r_0/q}}q
 \sum_{j=0}^{L-1}
 \e^{-2\pi\ii\widetilde\nu j/q}.
\]

Since $\nu$ is nonzero in $\Z/q\Z$, we have
$\e^{-2\pi\ii\widetilde\nu/q}\ne1$.
Hence, when $\mathcal B_\vartheta$ is nonempty,
\begin{equation}
 G_\nu(\vartheta)
 =\frac{\e^{-2\pi\ii\widetilde\nu r_0/q}}q
 \frac{1-\e^{-2\pi\ii L\widetilde\nu/q}}
      {1-\e^{-2\pi\ii\widetilde\nu/q}}.
 \label{eq:affine-geometric-sum}
\end{equation}
Taking absolute values in
\eqref{eq:affine-geometric-sum} and using
$|1-\e^{2\pi\ii x}|=2|\sin(\pi x)|$,
we obtain
\begin{equation}
 |G_\nu(\vartheta)|
 =\frac1q\frac{|\sin(\pi L\widetilde\nu/q)|}
 {|\sin(\pi\widetilde\nu/q)|}
 \le\frac1{q|\sin(\pi\widetilde\nu/q)|}.
 \label{eq:affine-geometric-bound}
\end{equation}
Since $0<\nu^*\le q/2$ and
$\sin u\ge2u/\pi$ for $0\le u\le\pi/2$,
\begin{equation}
 |\sin(\pi\widetilde\nu/q)|
 =\sin(\pi\nu^*/q)
 \ge\frac{2\nu^*}{q}.
 \label{eq:affine-sine-bound}
\end{equation}
By \eqref{eq:affine-geometric-bound} and
\eqref{eq:affine-sine-bound}, and since
$G_\nu(\vartheta)=0$ when $\mathcal B_\vartheta$
is empty,
\begin{equation}
 \|G_\nu\|_\infty
 \le\frac1{q|\sin(\pi\widetilde\nu/q)|}
 \le\frac1{2\nu^*}.
 \label{eq:affine-G-bound}
\end{equation}
Finally, the definition of $H_\nu$ gives
$
 \|H_\nu\|_\infty=\|G_\nu\|_\infty
 \le\frac1{2\nu^*}.
$
This proves the first inequality in
\eqref{eq:affine-bv}.

Put $S_\nu(x)=G_\nu(x/q)$ for $x$ in $[0,1]$.
Its discontinuities can only occur when, for an endpoint
$\alpha$ of $I$ and an integer $s$ with $0\le s<q$,
\[
 x+s\equiv q\alpha\pmod q.
\]
For each endpoint, this congruence has
exactly one solution with $x$ in $[0,1)$
and $s$ in $\{0,\ldots,q-1\}$.
Each crossing changes a summand of modulus
$1/q$. Hence
\begin{equation}
 \Var_{[0,1]}(S_\nu)\le\frac2q.
 \label{eq:affine-step-variation}
\end{equation}
Here and below, variation is understood
in the classical pointwise sense.
Since $I$ is represented by $(-\rho,0]$,
its indicator is left-continuous at both endpoints.
Thus, if a crossing occurs at $x=0$, its right-hand
jump is included in the variation on $[0,1]$;
if a crossing occurs at $x=1$, the value at $1$
agrees with the left-hand limit. Hence each endpoint
contributes at most one jump of size $1/q$,
with no additional endpoint variation.
Moreover,
\begin{equation}
 \Var_{[0,1]}
 \left(\e^{-2\pi\ii\widetilde\nu x/q}\right)
 =\int_0^1
 \left|\frac{-2\pi\ii\widetilde\nu}{q}
 \e^{-2\pi\ii\widetilde\nu x/q}\right|\,dx
 =\frac{2\pi\nu^*}{q}.
 \label{eq:affine-phase-variation}
\end{equation}
Since $H_\nu$ is periodic, its
classical variation on $\T$ equals
its variation on $[0,1]$.
Using the defining identity
\[
 H_\nu(x)=
 \e^{-2\pi\ii\widetilde\nu x/q}S_\nu(x),
\]
and the product inequality
$\Var(ab)\le\|a\|_\infty\Var(b)
+\|b\|_\infty\Var(a)$,
we obtain
\[
 \Var(H_\nu)
 \le\Var_{[0,1]}(S_\nu)
 +\|S_\nu\|_\infty
 \Var_{[0,1]}
 \left(\e^{-2\pi\ii\widetilde\nu x/q}\right).
\]
By \eqref{eq:affine-G-bound},
\eqref{eq:affine-step-variation}, and
\eqref{eq:affine-phase-variation}, we obtain
\[
 \Var(H_\nu)
 \le\frac2q+
 \frac{2\pi\nu^*}{q}\|G_\nu\|_\infty
 \le\frac{\pi+2}{q}.
\]
This proves the second inequality in
\eqref{eq:affine-bv}, and completes the proof.
\end{proof}

To estimate active box averages of the Fourier modes
in these decompositions, for every positive integer $R$ and every
$s$ in $\R$ define
\begin{equation}
 K_R(s)=\frac1R\sum_{n=0}^{R-1}
 \e^{2\pi\ii ns}.
 \label{eq:dirichlet-kernel}
\end{equation}
By the triangle inequality, $|K_R(s)|\le1$.
For $s\notin\Z$, the geometric-series formula
for \eqref{eq:dirichlet-kernel} gives
\[
 |K_R(s)|
 =\frac{|\sin(\pi Rs)|}{R|\sin(\pi s)|}
 \le\frac1{2R\normT{s}},
\]
where we used
$|\sin(\pi s)|\ge2\normT{s}$.
For $s$ in $\Z$, we have $K_R(s)=1$.
Consequently, for every $s$ in $\R$, with the convention
$1/0=+\infty$, we have
\begin{equation}
 |K_R(s)|\le
 \min\left\{1,\frac1{2R\normT{s}}\right\}.
 \label{eq:dirichlet-kernel-bound}
\end{equation}
For every frequency $k$ in $\Z$, define
$\chi_k:\T\to\C$ by
$
 \chi_k(\vartheta)=\e^{2\pi\ii k\vartheta}.
$
Substituting the character $\chi_k$ into
\eqref{eq:active-box-average} and factoring
the $h$ coordinate sums by
\eqref{eq:dirichlet-kernel} gives
\begin{equation}
 A_R^{(h)}\chi_k(\vartheta)
 =\e^{2\pi\ii k\vartheta}
 \prod_{i=1}^h K_R(k\omega_i).
 \label{eq:fourier-average}
\end{equation}

\begin{lemma}
\label{lem:trigonometric-average}
Let $P:\T\to\C$ be a trigonometric
polynomial. Then, for every positive
integer $R$ we have
\begin{equation}
 \sup_{\vartheta\in\T}
 \left|A_R^{(h)}P(\vartheta)
 -\int_\T P\right|
 \le\frac1{2R}
 \sum_{k\in\Z\setminus\{0\}}
 \frac{|\widehat P(k)|}
 {\normTh{k\omega}}.
 \label{eq:trigonometric-average}
\end{equation}
\end{lemma}

\begin{proof}
For each nonzero integer $k$, choose
$i(k)$ in $\{1,\ldots,h\}$ such that
\[
 \normT{k\omega_{i(k)}}=\normTh{k\omega}.
\]
This quantity is positive by rational
independence. Since every factor in
\eqref{eq:fourier-average} has modulus
at most one, \eqref{eq:dirichlet-kernel-bound}
gives
\[
 |A_R^{(h)}\chi_k(\vartheta)|
 \le |K_R(k\omega_{i(k)})|
 \le\frac1{2R\normTh{k\omega}}.
\]
Expanding $P$ into Fourier modes
and applying the triangle inequality
proves \eqref{eq:trigonometric-average}.
\end{proof}

\begin{lemma}
\label{lem:packet-average}
For every $j$ in $J$, every positive integer $R$,
and every $\vartheta$ in $\T$ we have
\begin{equation}
 |A_R^{(h)}U_j(\vartheta)|
 \le\frac{\pi}{6Rq_j\delta_j}.
 \label{eq:packet-average}
\end{equation}
\end{lemma}

\begin{proof}
By the nearest-integer identity following
\eqref{eq:packet-cutoff}, the error of
$mq_j\widetilde\omega$ is exactly
$m\xi_{q_j}$ for $0<|m|\le M_j$. Hence
\[
 \normTh{mq_j\omega}=|m|\delta_j.
\]
Applying \eqref{eq:interval-fourier} and
\eqref{eq:packet} together with
Lemma~\ref{lem:trigonometric-average}, we obtain
\[
 \begin{aligned}
 |A_R^{(h)}U_j(\vartheta)|
 &\le\frac1{2R}
 \sum_{0<|m|\le M_j}
 \frac{|\widehat f(mq_j)|}{|m|\delta_j}\\
 &\le\frac1{\pi Rq_j\delta_j}
 \sum_{m=1}^{M_j}m^{-2}\\
 &\le\frac{\pi}{6Rq_j\delta_j}.
 \end{aligned}
\]
Here the second inequality uses
$|\widehat f(mq_j)|\le(\pi|m|q_j)^{-1}$
from \eqref{eq:interval-fourier}, and the last
uses $\sum_{m\ge1}m^{-2}=\pi^2/6$.
This proves \eqref{eq:packet-average}.
\end{proof}

\subsection{Positive trigonometric approximation}

To control the box averages of $f$, we use
a trigonometric approximation whose pointwise
error is bounded by a nonnegative trigonometric
polynomial. For every positive integer $N$,
both polynomials can be chosen with degree at
most $N$, so their averages can be estimated
using \eqref{eq:fourier-average}.

For every $H$ in $BV(\T)$, define its
\emph{midpoint-normalized representative}
$H_{\mathrm{mid}}$ by setting, for every
$x$ in $\T$,
\[
 H_{\mathrm{mid}}(x)
 =\frac{H(x-)+H(x+)}2.
\]

The following lemma is derived from Vaaler's extremal approximation of
periodic functions of bounded variation \cite[Theorem~19]{Vaaler}. The
pointwise majorant is taken from that theorem; the coefficient bounds and
the preservation of the mean are deduced in the proof.

\begin{lemma}[Vaaler approximation]\label{lem:vaaler}
For every $H$ in $BV(\T)$ and every positive
integer $N$, there are trigonometric polynomials
$T_N$ and $\Delta_N$, of degree at most $N$, such
that, for every $x$ in $\T$, we have
\begin{equation}
 |H_{\mathrm{mid}}(x)-T_N(x)|\le \Delta_N(x),\ \Delta_N(x)\ge0\text{ and }
 \int_\T \Delta_N
 =\frac{\Var(H_{\mathrm{mid}})}{2(N+1)}.
 \label{eq:vaaler-majorant}
\end{equation}
Moreover, for every frequency $k$ in $\Z$,
\begin{equation}
 |\widehat \Delta_N(k)|
 \le\frac{\Var(H_{\mathrm{mid}})}{2(N+1)},
 \label{eq:vaaler-error}
\end{equation}
and
\begin{equation}
 |\widehat T_N(k)-\widehat{H_{\mathrm{mid}}}(k)|
 \le\frac{\Var(H_{\mathrm{mid}})}{2(N+1)}.
 \label{eq:vaaler-coefficients}
\end{equation}
The polynomial $T_N$ also satisfies
\begin{equation}
 \widehat T_N(0)=\widehat{H_{\mathrm{mid}}}(0).
 \label{eq:vaaler-mean}
\end{equation}
\end{lemma}

\begin{proof}

Let $\mu_H$ be the Lebesgue--Stieltjes
measure associated with the cumulative
variation of the right-continuous
representative of $H_{\mathrm{mid}}$.
Then
\[
 \mu_H(\T)=\Var(H_{\mathrm{mid}}).
\]
By \cite[Theorem~19, (7.24)]{Vaaler},
there are trigonometric polynomials $j_N$
and $k_N$, of degree at most $N$, such that for every $x$ in $\T$ we have
\begin{equation}
 |H_{\mathrm{mid}}(x)
 -(H_{\mathrm{mid}}*j_N)(x)|
 \le\frac{1}{2(N+1)}(\mu_H*k_N)(x).
 \label{eq:vaaler-pointwise}
\end{equation}
By \cite[(7.3)]{Vaaler}, $k_N$ is the periodic
Fejér kernel and satisfies
\[
 k_N\ge0
 \text{ and }\int_\T k_N=1.
\]

Define
\[
 T_N=H_{\mathrm{mid}}*j_N
 \text{ and }
 \Delta_N=\frac{1}{2(N+1)}\mu_H*k_N.
\]
Both are trigonometric polynomials of degree
at most $N$. By \eqref{eq:vaaler-pointwise},
we have
\[
 |H_{\mathrm{mid}}(x)-T_N(x)|\le \Delta_N(x).
\]
Since $\mu_H$ is positive and $k_N\ge0$,
we also have $\Delta_N(x)\ge0$.
Furthermore,
\[
 \int_\T \Delta_N
 =\frac{\mu_H(\T)}{2(N+1)}
  \int_\T k_N
 =\frac{\Var(H_{\mathrm{mid}})}{2(N+1)}.
\]
This proves \eqref{eq:vaaler-majorant}.

For every frequency $k$ in $\Z$, positivity of $\Delta_N$
and \eqref{eq:vaaler-majorant} give
\[
 |\widehat \Delta_N(k)|
 \le\int_\T \Delta_N
 =\frac{\Var(H_{\mathrm{mid}})}{2(N+1)}.
\]
This proves \eqref{eq:vaaler-error}.

By \eqref{eq:vaaler-majorant}, we also have
\[
 |\widehat T_N(k)-\widehat{H_{\mathrm{mid}}}(k)|
 \le\int_\T|T_N-H_{\mathrm{mid}}|
 \le\int_\T \Delta_N
 =\frac{\Var(H_{\mathrm{mid}})}{2(N+1)}.
\]
This proves \eqref{eq:vaaler-coefficients}.

Finally, by \cite[(7.2)]{Vaaler}, the
polynomial $j_N$ is the periodization of
$J_{N+1}$. Since \cite[(2.28)]{Vaaler}
gives $\widehat J(0)=1$, we obtain
$\widehat j_N(0)=1$. Consequently,
\[
 \widehat T_N(0)
 =\widehat{H_{\mathrm{mid}}}(0)
  \widehat j_N(0)
 =\widehat{H_{\mathrm{mid}}}(0).
\]
This proves \eqref{eq:vaaler-mean} and
completes the proof.
\end{proof}

Lemma~\ref{lem:vaaler} provides a pointwise
approximation of $f_{\rm mid}$, whereas
the box averages we need to estimate involve
the original function $f$. We first show that
the difference between their box averages
is negligible.

If $\rho=0$, both $f$ and $f_{\rm mid}$
vanish identically. Suppose that $0<\rho<1$.
Since $I$ is the image of $(1-\rho,1]$
in $\T$, we have
\[
 f-f_{\rm mid}
 =\frac12\one_{\{0\}}
 -\frac12\one_{\{1-\rho\}}.
\]
For every $\vartheta$ in $\T$, suppose that
two integer vectors $n$ and $m$ in $\Z^h$
satisfy
\[
 \vartheta+n\cdot\omega
 =\vartheta+m\cdot\omega\pmod1.
\]
Then $(n-m)\cdot\omega$ is an integer.
Rational independence of
$1,\omega_1,\ldots,\omega_h$ implies $n=m$.
Thus each endpoint of $I$ is visited at most
once by the full $\Z^h$-orbit.

By \eqref{eq:active-box-average} and the
identity for $f-f_{\rm mid}$ above, for every
positive integer $R$ and every $\vartheta$
in $\T$, we have
\[
 A_R^{(h)}(f-f_{\rm mid})(\vartheta)
 =\frac1{2R^h}
 \sum_{n\in\{0,\ldots,R-1\}^h}
 \left(
 \one_{\{0\}}(\vartheta+n\cdot\omega)
 -\one_{\{1-\rho\}}(\vartheta+n\cdot\omega)
 \right).
\]
Since the injectivity of the $\Z^h$-orbit
shown above implies that each endpoint is visited
at most once, both indicator sums take values
in $\{0,1\}$. Their difference has absolute
value at most one. Consequently,
\begin{equation}
 |A_R^{(h)}(f-f_{\rm mid})(\vartheta)|
 \le\frac1{2R^h}.
 \label{eq:endpoint-normalization}
\end{equation}

Now apply Lemma~\ref{lem:vaaler} with $H=f$.
For every positive integer $N$, let $T_N$
and $\Delta_N$ be the polynomials provided by
that lemma. By \eqref{eq:vaaler-majorant},
for every $x$ in $\T$,
\[
 |f_{\rm mid}(x)-T_N(x)|\le \Delta_N(x).
\]
Since \eqref{eq:active-box-average} defines
$A_R^{(h)}$ as an average with nonnegative
weights, applying it to this pointwise inequality
gives
\[
 |A_R^{(h)}(f_{\rm mid}-T_N)(\vartheta)|
 \le A_R^{(h)}\Delta_N(\vartheta).
\]
Combining this inequality with
\eqref{eq:endpoint-normalization}, we obtain
\begin{equation}
 |A_R^{(h)}(f-T_N)(\vartheta)|
 \le A_R^{(h)}\Delta_N(\vartheta)
 +\frac1{2R^h}.
 \label{eq:vaaler-box-error}
\end{equation}

\subsection{Aggregate rational cancellation in \texorpdfstring{$\T^h$}{the active torus}}

The preceding subsection provides a
trigonometric approximation that will be
used when no strong frequency occurs near
the chosen Fourier cutoff. When a strong
frequency is present, we use a different
approach, based on the residue-class
decomposition of Lemma~\ref{lem:interval-packets}.

For a positive integer $q$, the complete
packet $P_qf$ contains the Fourier frequencies
divisible by $q$. We now show that the remaining
residue classes have small box averages,
owing to cancellation among nontrivial
rational characters.

\begin{lemma}[Aggregate rational cancellation]
\label{lem:aggregate}
Let $h\ge2$ and let $q$ be a positive integer. Write
$q\widetilde\omega=p+\xi$, where $p=p_q$ is the unique nearest
integer vector to $q\widetilde\omega$ and
$\xi=\xi_q\in(-1/2,1/2)^h$; thus
$\|\xi\|_\infty=\normTh{q\omega}$.
Assume that $(p,q)$ is primitive in $\Z^{h+1}$. There is a
constant $C_h>0$, depending only on $h$, such that, for every
positive integer $R$ and every $\vartheta$ in $\T$,
\begin{equation}
 \left|A_R^{(h)}(\operatorname{Id}-P_q)
 f(\vartheta)\right|
 \le C_h\left(
 \frac qR+
 q^{1-1/h}\|\xi\|_\infty
 \right).
 \label{eq:aggregate-bound}
\end{equation}
\end{lemma}

\begin{proof}
If $q=1$, then $P_qf=f$ and the assertion
is immediate. Henceforth suppose that $q\ge2$.
Since $\sum_{\nu\in\Z/q\Z}\e^{-2\pi\ii\nu s/q}$ equals $q$ for
$s=0$ and vanishes for $1\le s<q$, summing the definitions of
$\Pi_{q,\nu}f$ over $\nu$ recovers $f$. As $\Pi_{q,0}f=P_qf$, we obtain
the residue-class decomposition
\begin{equation}
 \label{eq:aggregate-residue-decomposition}
 (\operatorname{Id}-P_q)f
 =\sum_{\nu\in(\Z/q\Z)\setminus\{0\}}
 \Pi_{q,\nu}f.
\end{equation}
We first estimate the box average of
each nonzero residue class.

For every nonzero class $\nu$ modulo $q$,
let $\widetilde\nu$ be in $(-q/2,q/2]$
be its signed representative and put
$\nu^*=|\widetilde\nu|$.
Define
\begin{equation}
 d_\nu=
 \left\|\frac{\widetilde\nu p}{q}
 \right\|_{\T^h,\infty}.
 \label{eq:rational-distance}
\end{equation}
We claim that $d_\nu>0$, using the
primitivity hypothesis on $(p,q)$. Indeed, if
$d_\nu=0$ in \eqref{eq:rational-distance},
then $q$ divides
$\widetilde\nu p_i$ for every
$1\le i\le h$. Since $(p,q)$ is
primitive, there are integers
$\lambda_1,\ldots,\lambda_h,\mu$ such that
\[
 \lambda_1p_1+\cdots+\lambda_hp_h+\mu q=1.
\]
Multiplying by $\widetilde\nu$ shows
that $q$ divides $\widetilde\nu$,
contrary to the choice of a nonzero
residue class. Thus $d_\nu>0$.

By \eqref{eq:affine-packet}, there is
$H_\nu$ in $BV(\T)$ such that, for every
$x$ in $\T$,
\[
 \Pi_{q,\nu}f(x)
 =\e^{2\pi\ii\widetilde\nu x}
 H_\nu(qx).
\]
Using $q\widetilde\omega=p+\xi$ and the
periodicity of $H_\nu$, we obtain,
for every $n$ in $\Z^h$,
\begin{equation}
 \label{eq:affine-orbit-decomposition}
 \Pi_{q,\nu}f(\vartheta+n\cdot\omega)
 =
 \e^{2\pi\ii\widetilde\nu\vartheta}
 \e^{2\pi\ii\widetilde\nu n\cdot p/q}
 \e^{2\pi\ii\widetilde\nu n\cdot\xi/q}
 H_\nu(q\vartheta+n\cdot\xi).
\end{equation}
The factor
$\e^{2\pi\ii\widetilde\nu n\cdot p/q}$
is a rational character of $\Z^h$,
periodic modulo $q$ in each coordinate.
We exploit its oscillation to obtain
cancellation, while controlling the
variation of the remaining factors.

For this fixed residue class $\nu$, choose a coordinate where the
supremum in \eqref{eq:rational-distance}
is attained. Since the box average
is symmetric in its $h$ coordinates,
we may relabel them and assume
that this coordinate is the first.
The relabeling is made separately for each $\nu$.
Thus
\[
 \left\|\frac{\widetilde\nu p_1}{q}
 \right\|_\T=d_\nu.
\]
Fix $n_2,\ldots,n_h$ in
$\{0,\ldots,R-1\}$ and define
\[
 u\defeq{}q\vartheta+\sum_{i=2}^h
 n_i\xi_i
 \text{ and }
 \zeta\defeq\e^{2\pi\ii\widetilde\nu p_1/q}.
\]
For every integer $m$ with $0\le m<R$,
put
\[
 \mathfrak b(m)\defeq
 \e^{2\pi\ii\widetilde\nu
 (m\xi_1+\sum_{i=2}^h n_i\xi_i)/q}
 H_\nu(u+m\xi_1).
\]
For the fixed values of $n_2,\ldots,n_h$,
consider the sum along the first coordinate,
\[
 S_{n_2,\ldots,n_h}(\vartheta)
 \defeq
 \sum_{m=0}^{R-1}
 \Pi_{q,\nu}f\left(
 \vartheta+m\omega_1+
 \sum_{i=2}^h n_i\omega_i
 \right).
\]
By \eqref{eq:affine-orbit-decomposition}
and the definitions of $\zeta$ and $\mathfrak b(m)$,
\[
 S_{n_2,\ldots,n_h}(\vartheta)
 =
 \e^{2\pi\ii\widetilde\nu\vartheta}
 \e^{2\pi\ii\widetilde\nu
 \sum_{i=2}^h n_i p_i/q}
 \sum_{m=0}^{R-1}\zeta^m\mathfrak b(m).
\]
Since the first two factors have modulus one,
\[
 |S_{n_2,\ldots,n_h}(\vartheta)|
 =
 \left|\sum_{m=0}^{R-1}\zeta^m\mathfrak b(m)\right|.
\]

Since $\zeta=\e^{2\pi\ii\widetilde\nu p_1/q}$
and the chosen coordinate realizes $d_\nu$
in \eqref{eq:rational-distance}, the geometric-series
identity and $|\sin(\pi x)|\ge2\normT{x}$
give, for every positive integer $L$,
\[
 \left|\sum_{m=0}^{L-1}\zeta^m\right|
 \le\frac1{|\sin(\pi\widetilde\nu p_1/q)|}
 \le\frac1{2d_\nu}.
\]
Summation by parts therefore yields
\begin{equation}
 \left|\sum_{m=0}^{R-1}\zeta^m\mathfrak b(m)\right|
 \le\frac1{2d_\nu}
 \left(
 \|\mathfrak b\|_\infty+
 \sum_{m=0}^{R-2}|\mathfrak b(m+1)-\mathfrak b(m)|
 \right).
 \label{eq:affine-abel-bound}
\end{equation}

By \eqref{eq:affine-bv} and the
definition of $\mathfrak b$,
\[
 \|\mathfrak b\|_\infty
 \le\|H_\nu\|_\infty
 \le\frac1{2\nu^*}.
\]

We also use the following elementary
estimate for pointwise-defined functions
of bounded variation on $\T$, with
$\Var(H)$ denoting their classical
total variation on the circle.
For every such function $H$, every
$v$ in $\T$, every real $s$, and every positive
integer $R$,
\begin{equation}
 \sum_{m=0}^{R-2}
 |H(v+(m+1)s)-H(v+ms)|
 \le(1+R|s|)\Var(H).
 \label{eq:bv-orbit}
\end{equation}
Indeed, lift $H$ periodically to the
real line. The points
$v,v+s,\ldots,v+(R-1)s$, interpreted
through a real lift of $v$, form a
monotone sequence contained in an
interval of length $L=(R-1)|s|$.
By the definition of total variation,
the sum on the left is bounded by the
variation of the periodic lift on
this interval. Dividing the interval
into $\lfloor L\rfloor$ full periods
and a remaining interval of length
less than one, periodicity gives
\[
 \sum_{m=0}^{R-2}
 |H(v+(m+1)s)-H(v+ms)|
 \le(\lfloor L\rfloor+1)\Var(H)
 \le(1+R|s|)\Var(H).
\]
This proves \eqref{eq:bv-orbit}.

For every integer $m$ with $0\le m<R-1$,
splitting the increment of the product in the
definition of $\mathfrak b$ and using
$|\e^{2\pi\ii t}-1|\le2\pi|t|$
give
\[
 |\mathfrak b(m+1)-\mathfrak b(m)|
 \le
 |H_\nu(u+(m+1)\xi_1)
       -H_\nu(u+m\xi_1)|
 +\frac{2\pi\nu^*|\xi_1|}{q}
   \|H_\nu\|_\infty.
\]
Using \eqref{eq:affine-bv} and
\eqref{eq:bv-orbit} gives
\begin{align}
 \sum_{m=0}^{R-2}|\mathfrak b(m+1)-\mathfrak b(m)|
 &\le(1+R|\xi_1|)\Var(H_\nu)
 +\frac{2\pi\nu^*R|\xi_1|}{q}
  \|H_\nu\|_\infty \notag\\
 &\le\frac{\pi+2}{q}(1+R|\xi_1|)
 +\frac{\pi R|\xi_1|}{q} \notag\\
 &\le\frac{\pi+2}{q}
 +\frac{(2\pi+2)R\|\xi\|_\infty}{q}.
 \label{eq:affine-row-variation}
\end{align}
Combining \eqref{eq:affine-bv},
\eqref{eq:affine-abel-bound}, and
\eqref{eq:affine-row-variation},
we obtain
\[
 \left|\sum_{m=0}^{R-1}\zeta^m\mathfrak b(m)\right|
 \le\frac1{d_\nu}\left(
 \frac1{4\nu^*}
 +\frac{\pi+2}{2q}
 +\frac{(\pi+1)R\|\xi\|_\infty}{q}
 \right).
\]
This bound is uniform in
$\vartheta$ and in the fixed
coordinates $n_2,\ldots,n_h$.
Summing over the $R^{h-1}$
choices of these coordinates and
using the normalization $R^{-h}$
in \eqref{eq:active-box-average}, we obtain
\begin{equation}
 |A_R^{(h)}\Pi_{q,\nu}f(\vartheta)|
 \le\frac1{Rd_\nu}\left(
 \frac1{4\nu^*}
 +\frac{\pi+2}{2q}
 +\frac{(\pi+1)R\|\xi\|_\infty}{q}
 \right).
 \label{eq:single-affine-bound}
\end{equation}

It remains to sum this estimate over
the nonzero residue classes.
Primitivity of $(p,q)$ implies
that the $q$ points indexed by integers $0\le\nu<q$,
\[
 \frac{\nu p}{q}\pmod{\Z^h},
\]
are distinct. Indeed, equality
between two such points would imply
that $q$ divides $(\nu-\nu')p_i$
for every $i$, and the same
Bezout argument used above would
give $\nu=\nu'\pmod q$.

These points belong to the
$q^{-1}\Z^h$ grid modulo $\Z^h$.
Consequently, distinct points
are separated by at least $1/q$
in torus sup norm.

Since $\widetilde\nu\equiv\nu\pmod q$,
the distance $d_\nu$ is also the
distance from the point
$\nu p/q\pmod{\Z^h}$ to the origin.
For every real $r$ with
$0<r\le1/2$, define
\[
 N_q(r)=
 \#\{1\le\nu<q:d_\nu\le r\}.
\]
In each coordinate, a circle arc of length
$2r$ contains at most $1+2qr$ points of
the $q^{-1}\Z/\Z$ grid. Thus a torus
sup-norm ball of radius $r$ contains at most
$(1+2qr)^h$ grid points, and therefore
\begin{equation}
 N_q(r)\le(1+2qr)^h.
 \label{eq:dimensional-packing}
\end{equation}

Let
\[
 d_{(1)}\le\cdots\le d_{(q-1)}
\]
be the distances $d_\nu$ arranged
in nondecreasing order.
Since each nonzero grid point
has distance at least $1/q$
from the origin, we have
$d_{(s)}\ge1/q$.
By the ordering of the distances,
at least $s$ nonzero points lie
in the closed ball of radius $d_{(s)}$;
the nonzero grid-point condition gives
$qd_{(s)}\ge1$.
Taking $r=d_{(s)}$ in
\eqref{eq:dimensional-packing} gives
\[
\begin{aligned}
 s
 &\le N_q(d_{(s)})\\
 &\le(1+2qd_{(s)})^h\\
 &\le(3qd_{(s)})^h.
\end{aligned}
\]
Here the last inequality follows
from $qd_{(s)}\ge1$.
Hence, for every integer $s$ with $1\le s<q$,
\begin{equation}
 d_{(s)}\ge\frac{s^{1/h}}{3q}.
 \label{eq:ordered-distances}
\end{equation}

It follows that
\begin{equation}
\begin{aligned}
 \sum_{\nu=1}^{q-1}\frac1{d_\nu}
 &\le3q\sum_{s=1}^{q-1}s^{-1/h}\\
 &\le\frac{3h}{h-1}q^{2-1/h}.
\end{aligned}
 \label{eq:first-packing-sum}
\end{equation}
Here we used $h\ge2$ and the bound
\[
 \sum_{s=1}^{q-1}s^{-1/h}
 \le1+\int_1^{q-1}t^{-1/h}\,dt
 \le\frac{h}{h-1}q^{1-1/h}.
\]

To estimate the mixed sum, put
\[
 x_\nu=\frac1{\nu^*}
 \text{ and }y_\nu=\frac1{d_\nu}.
\]
Let $x_s^\downarrow$ and
$y_s^\downarrow$ denote the
decreasing rearrangements of
these two sequences.
Since $\nu^*=|\widetilde\nu|$ is the
least absolute representative of a nonzero
residue class, each positive value of $\nu^*$
occurs at most twice. Consequently,
\[
 x_s^\downarrow\le\frac2s.
\]
By \eqref{eq:ordered-distances},
\[
 y_s^\downarrow
 \le\frac{3q}{s^{1/h}}.
\]
The rearrangement inequality
therefore gives
\begin{align}
 \sum_{\nu=1}^{q-1}\frac1{\nu^*d_\nu}
 &\le\sum_{s=1}^{q-1}
 x_s^\downarrow y_s^\downarrow
 \notag\\
 &\le6q\sum_{s=1}^{q-1}
 s^{-1-1/h}\notag\\
 &\le6(h+1)q.
 \label{eq:mixed-packing-sum}
\end{align}
In the last step we used
\[
 \sum_{s=1}^{q-1}s^{-1-1/h}
 \le1+\int_1^\infty t^{-1-1/h}\,dt
 =h+1.
\]

Finally, combining the residue-class identity
\eqref{eq:aggregate-residue-decomposition}
with \eqref{eq:single-affine-bound}, and using
the two packing estimates
\eqref{eq:first-packing-sum} and
\eqref{eq:mixed-packing-sum}, we obtain
\[
\begin{aligned}
 &|A_R^{(h)}(\operatorname{Id}-P_q)
 f(\vartheta)|\\
 &\quad\le\frac1R
 \left[
 \frac14
 \sum_{\nu=1}^{q-1}\frac1{\nu^*d_\nu}
 +\left(\frac{\pi+2}{2q}
 +\frac{(\pi+1)R\|\xi\|_\infty}{q}\right)
 \sum_{\nu=1}^{q-1}\frac1{d_\nu}
 \right]\\
 &\quad\le
 \frac{3(h+1)}2\frac qR
 +\frac{3h(\pi+2)}{2(h-1)}
 \frac{q^{1-1/h}}R\\
 &\qquad+
 \frac{3h(\pi+1)}{h-1}
 q^{1-1/h}\|\xi\|_\infty.
\end{aligned}
\]
Define the constant
\[
 C_h=
 \max\left\{
 \frac{3(h+1)}2+
 \frac{3h(\pi+2)}{2(h-1)},
 \frac{3h(\pi+1)}{h-1}
 \right\}.
\]
Since $q^{1-1/h}\le q$, we obtain
\[
 |A_R^{(h)}(\operatorname{Id}-P_q)
 f(\vartheta)|
 \le C_h\left(
 \frac qR+
 q^{1-1/h}\|\xi\|_\infty
 \right).
\]
This proves \eqref{eq:aggregate-bound}.
\end{proof}

\section{Summable residual discrepancy}
\label{sec:active-discrepancy}

We now define the residual obtained by removing the unaliased
Fourier packets of Section~\ref{sec:packets} from the centered interval
function \eqref{eq:centered-interval-function}.

\begin{definition}[Unaliased residual]
\label{def:unaliased-residual}
The \emph{unaliased residual} is the function
$r_{\rm ua}:\T\to\R$ defined, for every $\vartheta$ in $\T$, by
\begin{equation}
 r_{\rm ua}(\vartheta)\defeq{}f(\vartheta)-\sum_{j\in J}U_j(\vartheta).
 \label{eq:unaliased-residual}
\end{equation}
The series converges uniformly by \eqref{eq:lacunary-series}
and \eqref{eq:packet-amplitude}.
\end{definition}

The main result of this section is the following uniform estimate
for this residual. We prove it after estimating the complete-packet
tail and establishing the scale dichotomy, using the Fourier and
rational-cancellation tools of Section~\ref{sec:fourier-tools}.

\begin{theorem}[Summable residual discrepancy]\label{thm:residual}
For every integer $h\ge2$, there is a constant
$C_{\eps,h}>0$ such that, whenever $1$ and the coordinates of
$\widetilde\omega$ are linearly independent over $\Q$ (as in
Section~\ref{sec:normal-form}), for every integer $R\ge2$ we have
\begin{equation}
 \sup_{\vartheta\in\T}
 |A_R^{(h)}r_{\rm ua}(\vartheta)|
 \le C_{\eps,h}\left(
 R^{-1/(2h)}+\frac{\log(2R)}{\sqrt R}
 \right).
 \label{eq:residual-bound}
\end{equation}
The constant $C_{\eps,h}$ is independent of
$\omega$, $\theta$, and $\rho$.
Consequently,
\begin{equation}
 \sum_{k=0}^{+\infty}\sup_{\vartheta\in\T}
 |A_{2^k}^{(h)}r_{\rm ua}(\vartheta)|<+\infty.
 \label{eq:residual-summability}
\end{equation}
\end{theorem}

\subsection{The complete-packet tail}

Lemma~\ref{lem:aggregate} from Section~\ref{sec:fourier-tools}
controls the nontrivial residue classes of a primitive rational
approximation with parameter $q$.
To use this estimate at a primitive strong resonance, we must
also compare the complete packet $P_qf$ with the extracted
Fourier packet $U_j$ associated with $q=q_j$.
This comparison reduces to a Fourier tail along a slow rotation.

For every positive integer $M$ and every $g$ in $L^1(\T)$,
define its symmetric Fourier partial sum by
\[
 S_Mg(u)\defeq
 \sum_{|k|\le M}\widehat g(k)\e^{2\pi\ii ku}.
\]
For every nonempty subset $A$ of $\T$, write
\[
 \dist(u,A)\defeq
 \inf_{y\in A}\normT{u-y}.
\]
For an interval $I'\subset\T$, we call
$\one_{I'}-|I'|$ its \emph{centered indicator}, and we write
$\partial I'$ for the set of its endpoints.

\begin{lemma}[Interval tail along a slow orbit]
\label{lem:interval-tail}
Let $g$ be the centered indicator of a
nondegenerate proper interval $I'\subset\T$.
For every positive integer $M$ and
every $u$ in $\T$,
\begin{equation}
 |g(u)-S_Mg(u)|
 \le 5
 \min\left\{1,\frac1{M\dist(u,\partial I')}\right\}.
 \label{eq:pointwise-tail}
\end{equation}
At points of $\partial I'$, the minimum on the right
is understood to be $1$.
Moreover, for every $\tau>0$, there is a
constant $C_{\tau}>0$ such that, for every
positive integer $R$, every nonzero real
number $\delta$,
every positive integer $M$ satisfying
$M|\delta|\ge\tau$, and every $u$ in $\T$,
\begin{equation}
 \sum_{m=0}^{R-1}
 \min\left\{
 1,\frac1{M\dist(u+m\delta,\partial I')}
 \right\}
 \le C_{\tau}
 (1+R|\delta|)\log(2R).
 \label{eq:slow-orbit-tail}
\end{equation}
Here,
the minimum is understood to be $1$
when the distance to $\partial I'$ vanishes.
\end{lemma}

\begin{proof}

Choose lifts $a'<b'<a'+1$ of the
endpoints of $I'$, so that $I'$ agrees
with $(a',b')$ modulo one away from
its endpoints. By \eqref{eq:midpoint-sawtooth},
\[
 g_{\rm mid}(u)=
 \psi(u-b')-\psi(u-a'),
\]
where $g_{\rm mid}$ is the
midpoint-normalized representative of $g$.

For every nonzero integer $k$, integration
by parts gives
\[
 \widehat\psi(k)
 =\int_0^1\psi(x)\e^{-2\pi\ii kx}\,dx
 =-\frac1{2\pi\ii k},
\]
while $\widehat\psi(0)=0$.
 Hence
\[
 S_M\psi(x)
 =-\frac1\pi\sum_{k=1}^M
 \frac{\sin(2\pi kx)}{k}.
\]
The Fourier series converges to $\psi(x)$
for every $x$ in $\T$, with the prescribed
midpoint value at the integers.

For $x\notin\Z$ and $N>M$, the geometric
series identity gives
\[
 \left|\sum_{k=M+1}^N\e^{2\pi\ii kx}\right|
 \le\frac1{|\sin(\pi x)|}.
\]
Summation by parts therefore yields
\[
 \left|\sum_{k=M+1}^N
 \frac{\e^{2\pi\ii kx}}{k}\right|
 \le\frac1{(M+1)|\sin(\pi x)|}.
\]
Letting $N\to\infty$, taking imaginary
parts, and using
$|\sin(\pi x)|\ge2\normT{x}$, we obtain,
for every $x$ in $\R\setminus\Z$,
\begin{equation}
 |\psi(x)-S_M\psi(x)|
 \le\frac1{2\pi M\normT{x}}.
 \label{eq:sawtooth-tail}
\end{equation}

Since $g$ agrees with $g_{\rm mid}$
away from $\partial I'$, and Fourier coefficients
are unaffected by changes at finitely
many points, \eqref{eq:sawtooth-tail}
gives, for every $u\notin \partial I'$,
\begin{equation}
\begin{aligned}
 |g(u)-S_Mg(u)|
 &\le\frac1{2\pi M\normT{u-a'}}
 +\frac1{2\pi M\normT{u-b'}}\\
 &\le\frac1{\pi M\dist(u,\partial I')}.
\end{aligned}
 \label{eq:interval-tail-away}
\end{equation}

We next establish a uniform bound,
including at the endpoints. We claim that
$\|S_M\psi\|_\infty\le2$ for every $M$.
Indeed, put $\eta=\normT{x}$. If $M\eta<1$,
then $|\sin(2\pi kx)|\le2\pi k\eta$ gives
\[
 |S_M\psi(x)|
 \le\frac1\pi\sum_{k=1}^M
 \frac{2\pi k\eta}{k}
 =2M\eta<2.
\]
If $M\eta\ge1$, \eqref{eq:sawtooth-tail}
gives
\[
 |S_M\psi(x)|
 \le|\psi(x)|+|\psi(x)-S_M\psi(x)|
 \le\frac12+\frac1{2\pi M\eta}<2.
\]
This proves the claim. Since
\[
 S_Mg(u)=S_M\psi(u-b')-S_M\psi(u-a'),
\]
we have $\|S_Mg\|_\infty\le4$.
Together with $|g|\le1$, this yields
\begin{equation}
 \|g-S_Mg\|_\infty\le5.
 \label{eq:interval-tail-uniform}
\end{equation}
Taking the minimum of the decay estimate
\eqref{eq:interval-tail-away} (away from $\partial I'$)
and the uniform bound
\eqref{eq:interval-tail-uniform} (also on $\partial I'$)
proves \eqref{eq:pointwise-tail}.

We now prove \eqref{eq:slow-orbit-tail}.
By reversing the order of the $R$ orbit
points if necessary, we may assume
$\delta>0$.

Choose a lift of $u$ to $\R$ and partition
the lifted points
\[
 u,u+\delta,\ldots,u+(R-1)\delta
\]
according to the half-open unit intervals
with integer endpoints containing them.
Since the lifted orbit is increasing and
its total length is $(R-1)\delta<R\delta$,
it meets at most $2+R\delta$ such intervals.

Fix one of the unit intervals met by the orbit,
denote it by $\mathcal A$, and let $L\ge1$ be
the number of orbit points it contains.
These points are $\delta$-separated.

Let $\alpha$ be one of the endpoints of $I'$.
For every $0\le t\le1/2$, the points
in the chosen unit interval whose circle
distance from $\alpha$ is at most $t$ belong
to at most two subintervals of total
length at most $2t$.
Since the orbit points are
$\delta$-separated, at most
\[
 2+\frac{2t}{\delta}
\]
of them can belong to these subintervals.

Arrange the distances of the $L$ orbit
points from $\alpha$ in nondecreasing order:
\[
 r_1\le r_2\le\cdots\le r_L.
\]
For $s\ge3$, at least $s$ orbit points
have distance at most $r_s$. Thus
\[
 s\le2+\frac{2r_s}{\delta},
\]
and consequently, for every integer $s$ with $3\le s\le L$,
\[
 r_s\ge\frac{(s-2)\delta}{2}.
\]

By the lower bound
$r_s\ge(s-2)\delta/2$ for $s\ge3$
and the hypothesis $M\delta\ge\tau$,
we obtain
\[
\begin{aligned}
 &\sum_{\substack{0\le m<R\\
 u+m\delta\in\mathcal A}}
 \min\left\{
 1,\frac1{M\normT{u+m\delta-\alpha}}
 \right\}\\
 &\qquad\le
 2+\frac2{M\delta}
 \sum_{s=3}^{L}\frac1{s-2}\\
 &\qquad\le
 2+\frac2{\tau}
 \sum_{s=1}^{L}\frac1s\\
 &\qquad\le
 \frac{2(1+\tau^{-1})}{\log 2}\log(2L).
\end{aligned}
\]
Here the sums over empty index sets are
understood to be zero, and we used
\[
 \sum_{s=1}^{L}\frac1s
 \le1+\log L
 \le\frac{\log(2L)}{\log 2}.
\]

For every point $v$ in $\T$, the expression
involving $\dist(v,\partial I')$ is bounded by
the sum of the corresponding expressions
for the two endpoints.
Therefore the contribution of the chosen
unit interval is at most
\[
 \frac{4(1+\tau^{-1})}{\log 2}
 \log(2R).
\]
Summing over at most $2+R\delta$ unit
intervals, and using
$2+R\delta\le2(1+R\delta)$, gives
\[
 \sum_{m=0}^{R-1}
 \min\left\{
 1,\frac1{M\dist(u+m\delta,\partial I')}
 \right\}
 \le
 \frac{8(1+\tau^{-1})}{\log 2}
 (1+R\delta)\log(2R).
\]
Thus \eqref{eq:slow-orbit-tail} holds
with the fixed choice
\[
 C_{\tau}\defeq
 \frac{8(1+\tau^{-1})}{\log 2}.
\]
\end{proof}

We apply Lemma~\ref{lem:interval-tail} to a
primitive strong resonance $q=q_j$.
Recall that
\[
 q\widetilde\omega=p_q+\xi_q,
 \delta_j=\|\xi_q\|_\infty
 \text{ and }
 M_j=\left\lfloor\frac{c_0}{\delta_j}\right\rfloor.
\]
Put $f_q\defeq\one_{I_q}-\rho_q$, where
$I_q$ and $\rho_q$ are as in
Lemma~\ref{lem:interval-packets}.
By \eqref{eq:complete-packet},
\[
 P_qf(t)=\frac1q f_q(qt).
\]
Comparing Fourier coefficients in
\eqref{eq:complete-packet} gives
$\widehat f_q(m)=q\widehat f(mq)$
for every $m$ in $\Z$. Since $\widehat f_q(0)=0$, the frequency description
\eqref{eq:packet-frequencies} and packet definition
\eqref{eq:packet} yield
\[
 U_j(t)=\frac1q(S_{M_j}f_q)(qt).
\]
If $f_q=0$, then $P_qf=U_j=0$ and
the desired estimate is immediate.
Otherwise, $f_q$ is the centered
indicator of a nondegenerate proper
interval.

Rational independence of
$1,\omega_1,\ldots,\omega_h$ implies
$\delta_j>0$. Since $q$ is strong, \eqref{eq:strong}
gives $q\delta_j\le\eps$. Also, the
floor in \eqref{eq:packet-cutoff} gives
$c_0-\delta_j<M_j\delta_j\le c_0$.
Consequently,
\[
 0<\delta_j\le\frac{\eps}{q}
 \text{ and }
 c_0-\eps\le M_j\delta_j\le c_0.
\]
By \eqref{eq:constants},
$M_j\ge\lfloor c_0q/\eps\rfloor\ge8$ and
$M_j\delta_j>7/64$. Thus $M_j$ is a
positive integer and Lemma~\ref{lem:interval-tail} applies
with $\tau=7/64$.

Choose a coordinate $i_0$ such that
$|\xi_{q,i_0}|=\delta_j$. Since
$q\widetilde\omega=p_q+\xi_q$,
periodicity gives, for every
$n$ in $\Z^h$,
\[
 (P_qf-U_j)(\vartheta+n\cdot\omega)
 =\frac1q(f_q-S_{M_j}f_q)
 (q\vartheta+n\cdot\xi_q).
\]
Fix $n_i$ in $\{0,\ldots,R-1\}$
for $i\ne i_0$, and put
\[
 u\defeq{}q\vartheta+
 \sum_{i\ne i_0}n_i\xi_{q,i}.
\]
We apply \eqref{eq:pointwise-tail}
followed by \eqref{eq:slow-orbit-tail}, with $\delta=\xi_{q,i_0}$; the
hypothesis $M_j|\xi_{q,i_0}|=M_j\delta_j\ge7/64$
was verified above.
This gives
\[
\begin{aligned}
 &\sum_{m=0}^{R-1}
 \left|(P_qf-U_j)\left(
 \vartheta+m\omega_{i_0}+
 \sum_{i\ne i_0}n_i\omega_i
 \right)\right|\\
 &\quad\le\frac5q\sum_{m=0}^{R-1}
 \min\left\{
 1,\frac1{M_j\dist(u+m\xi_{q,i_0},\partial I_q)}
 \right\}\\
 &\quad\le
 \frac{5C_{7/64}}q
 (1+R\delta_j)\log(2R).
\end{aligned}
\]
Since
\[
 5C_{7/64}
 =\frac{2840}{7\log2}<600,
\]
summing over the $R^{h-1}$ choices
of the remaining coordinates and
normalizing by $R^h$ gives
\begin{equation}
 |A_R^{(h)}(P_qf-U_j)(\vartheta)|
 \le C_{\rm tail}
 \frac{(1+R\delta_j)\log(2R)}{qR},
 \label{eq:complete-tail-bound}
\end{equation}
for every positive integer $R$ and
every $\vartheta$ in $\T$. Here the admissible fixed
constant $C_{\rm tail}=600$ follows from the
preceding numerical bound.

\subsection{Scale dichotomy and proof of the residual theorem}

We now combine the estimates used at resonant scales:
Lemma~\ref{lem:aggregate} controls the residue classes
outside $P_qf$, while \eqref{eq:complete-tail-bound}
controls the part of $P_qf$ not extracted into $U_j$.
Lemma~\ref{lem:packet-average} controls packets extracted
at earlier resonances. At scales without a nearby strong
frequency, we instead use the positive approximation from
Lemma~\ref{lem:vaaler}. The next lemma makes this division
into cases precise.

\begin{lemma}[Scale dichotomy]\label{lem:dichotomy}
Let $j$ be in $J$, and suppose that $q_{j+1}$ exists. Every positive
strong frequency $k=mq_j$ whose associated primitive strong
resonance is $q_j$ satisfies
\begin{equation}
 k<\frac12q_{j+1}.
 \label{eq:frequency-gap}
\end{equation}
Moreover, for every integer $N\ge2$, the following hold.
\begin{enumerate}[label=(\alph*)]

\item If no positive strong frequency belongs to
$[N/2,N]$, then every $j$ in $J$ with
$q_j\le N$ satisfies
\begin{equation}
 \delta_j>\eps\frac{q_j}{N^2}.
 \label{eq:nonresonant-delta}
\end{equation}

\item If there is a positive strong frequency
$k_*$ in $[N/2,N]$, then its associated
primitive strong resonance $q_j$ is
the last primitive strong resonance
not exceeding $N$, and
\begin{equation}
 \delta_j\le4\eps\frac{q_j}{N^2}.
 \label{eq:resonant-delta}
\end{equation}
\end{enumerate}
\end{lemma}

\begin{proof}
Let $k=mq_j$ be a positive strong frequency
whose associated primitive strong resonance
is $q_j$. The primitive reduction of
Lemma~\ref{lem:separation} gives
$\xi_k=m\xi_{q_j}$, and hence
$\normTh{k\omega}=m\delta_j$. The strength
condition \eqref{eq:strong} for $k$ then gives
\[
 m^2q_j\delta_j=k\normTh{k\omega}\le\eps.
\]
On the other hand, \eqref{eq:cross-separation}
gives $q_{j+1}\delta_j\ge1-2\eps^2$.
Consequently,
\[
 \left(\frac{k}{q_{j+1}}\right)^2
 \le\frac{\eps}{1-2\eps^2}
 \frac{q_j}{q_{j+1}}
 <\frac{2\eps^2}{1-2\eps^2}
 <\frac14,
\]
where the last two inequalities follow
from \eqref{eq:lacunarity} and
$\eps<1/64$, respectively.
This proves \eqref{eq:frequency-gap}.

Suppose now that no positive strong frequency
belongs to $[N/2,N]$. Let $q_j\le N$
be a primitive strong resonance.
Since $q_j$ is strong, necessarily
$q_j<N/2$. Put
\[
 m_0=\left\lceil\frac{N}{2q_j}\right\rceil.
\]
Because $m_0$ is the ceiling of $N/(2q_j)$
and $N/q_j>2$, we have
$m_0<N/(2q_j)+1<N/q_j$. Thus
\[
 \frac N2\le m_0q_j
 <\frac N2+q_j<N
 \text{ and }m_0\le\frac N{q_j}.
\]
Thus $m_0q_j$ is not strong.

Suppose, by contradiction, that
$m_0^2q_j\delta_j\le\eps$.
Then
\[
 m_0\delta_j
 \le\frac{\eps}{m_0q_j}
 \le\eps<\frac12.
\]
Since the preceding bound gives
$\|m_0\xi_{q_j}\|_\infty<1/2$ and
$m_0q_j\widetilde\omega=m_0p_{q_j}
+m_0\xi_{q_j}$, the vector
$m_0p_{q_j}$ is the unique nearest integer
vector to $m_0q_j\widetilde\omega$. Hence
\[
 (m_0q_j)
 \normTh{m_0q_j\omega}
 =m_0^2q_j\delta_j\le\eps,
\]
contradicting the fact that
$m_0q_j$ is not strong.
Therefore,
\[
 \delta_j>\frac{\eps}{m_0^2q_j}
 \ge\eps\frac{q_j}{N^2},
\]
where the last inequality uses
$m_0\le N/q_j$.
This proves \eqref{eq:nonresonant-delta}.

Finally, suppose that a positive strong
frequency $k_*$ in $[N/2,N]$ has associated
primitive strong resonance $q_j$.
Write $k_*=mq_j$, with $m\ge1$.
In particular, $q_j\le N$.

Suppose that a primitive strong resonance
larger than $q_j$ and not exceeding $N$
exists. Then $q_{j+1}$ exists and
$q_{j+1}\le N$.
By the already established
\eqref{eq:frequency-gap}, applied to $k_*$,
\[
 k_*<\frac12q_{j+1}\le\frac N2,
\]
contradicting $k_*\ge N/2$.
Thus $q_j$ is the last primitive strong
resonance not exceeding $N$.

Since $k_*$ is strong,
$m^2q_j\delta_j\le\eps$.
Using $k_*=mq_j$ and $k_*\ge N/2$,
we obtain
\[
 \delta_j
 \le\frac{\eps q_j}{k_*^2}
 \le4\eps\frac{q_j}{N^2}.
\]
This proves \eqref{eq:resonant-delta}.

\end{proof}

For every positive integer $R$ and every frequency $k$ in $\Z$,
put
\[
 \mathcal K_R(k)=\prod_{i=1}^h|K_R(k\omega_i)|.
\]

\begin{lemma}[Unaliased packet kernel bound]
\label{lem:packet-kernel}
For every $j$ in $J$, every nonzero integer $m$
with $mq_j$ in $\mathcal P_j$, and every positive
integer $R$, we have
\begin{equation}
 \mathcal K_R(mq_j)
 \le\min\left\{1,\frac1{2R|m|\delta_j}\right\}
 \le\frac1{2R|m|\delta_j}.
 \label{eq:one-kernel-bound}
\end{equation}
\end{lemma}

\begin{proof}
By \eqref{eq:packet-cutoff},
$|m|\delta_j\le c_0<1/2$.
Choose a coordinate $i$ such that
$|\xi_{q_j,i}|=\delta_j$. Since
$mq_j\widetilde\omega=mp_{q_j}+m\xi_{q_j}$,
we have $\normT{mq_j\omega_i}=|m|\delta_j$.
Applying \eqref{eq:dirichlet-kernel-bound} to the
$i$-th factor of $\mathcal K_R(mq_j)$ and bounding
the other factors by one gives \eqref{eq:one-kernel-bound}.
\end{proof}

\begin{lemma}
\label{lem:dirichlet-mass}
There is a constant $C_\eps>0$ such that,
for every integer $N\ge2$ and every
positive integer $R$ with
$N^2\le R<(N+1)^2$, if no positive
strong frequency belongs to $[N/2,N]$,
then
\begin{equation}
 \sum_{\substack{0<|k|\le N\\
 k\ {\rm strong}}}
 \mathcal K_R(k)
 \le C_\eps\log(2N),
 \label{eq:strong-dirichlet-mass}
\end{equation}
and
\begin{equation}
 \sum_{\substack{0<|k|\le N\\
 k\in\mathcal P}}
 \mathcal K_R(k)
 \le C_\eps\log(2N).
 \label{eq:packet-dirichlet-mass}
\end{equation}
\end{lemma}

\begin{proof}
For every $j$ with $q_j\le N$, sum
the bound from Lemma~\ref{lem:packet-kernel}
over both signs
of $m$ and use
$\sum_{m=1}^M m^{-1}\le1+\log M$. This gives
\[
 \sum_{\substack{0<|k|\le N\\
 k\in\mathcal P_j}}\mathcal K_R(k)
 \le\frac1{R\delta_j}
 \sum_{m=1}^{\lfloor N/q_j\rfloor}\frac1m
 \le\frac{1+\log N}{R\delta_j}.
\]
Since the sets $\mathcal P_j$ are
pairwise disjoint by
Lemma~\ref{lem:unalias}, we obtain
\begin{equation}
 \sum_{\substack{0<|k|\le N\\
 k\in\mathcal P}}\mathcal K_R(k)
 \le\frac{1+\log N}{R}
 \sum_{j:q_j\le N}\frac1{\delta_j}.
 \label{eq:packet-mass-reduction}
\end{equation}
If no primitive strong resonance is at
most $N$, then every $k$ in $\mathcal P$
satisfies $|k|\ge q_j>N$ for some $j$.
Consequently, the sum on the left of
\eqref{eq:packet-mass-reduction} is empty,
and \eqref{eq:packet-dirichlet-mass}
holds trivially.

Otherwise, let $q_{j_N}$ be the largest
primitive strong resonance not
exceeding $N$. For every $j<j_N$, the cross-separation
estimate \eqref{eq:cross-separation}, applied
to $q_j<q_{j+1}$, gives
\[
 \frac1{\delta_j}
 \le\frac{q_{j+1}}{1-2\eps^2}.
\]
By \eqref{eq:lacunarity},
$q_j<2\eps q_{j+1}$ for consecutive
primitive strong resonances.
Consequently,
\begin{equation}
 \sum_{j<j_N}q_{j+1}
 \le q_{j_N}\sum_{r=0}^{+\infty}(2\eps)^r
 =\frac{q_{j_N}}{1-2\eps}.
 \label{eq:earlier-denominator-geometric-sum}
\end{equation}
Combining these inequalities yields
\begin{equation}
 \sum_{j<j_N}\frac1{\delta_j}
 \le\frac{q_{j_N}}
 {(1-2\eps^2)(1-2\eps)}.
 \label{eq:earlier-resonance-mass}
\end{equation}

For the last primitive strong resonance $q_{j_N}$,
part (a) of Lemma~\ref{lem:dichotomy},
namely \eqref{eq:nonresonant-delta}, gives
\[
 \delta_{j_N}>\frac{\eps q_{j_N}}{N^2}
 \text{ and }
 \frac1{\delta_{j_N}}
 <\frac{N^2}{\eps q_{j_N}}.
\]
Therefore, using $q_{j_N}\le N$ and
$R\ge N^2$, we obtain
\begin{align}
 \frac1R\sum_{j:q_j\le N}\frac1{\delta_j}
 &\le
 \frac{q_{j_N}}
 {(1-2\eps^2)(1-2\eps)R}
 +\frac{N^2}{\eps q_{j_N}R}
 \notag\\
 &\le
 \frac1{(1-2\eps^2)(1-2\eps)N}
 +\frac1{\eps q_{j_N}}
 \notag\\
 &\le
 \frac1{(1-2\eps^2)(1-2\eps)}
 +\frac1\eps.
 \label{eq:total-resonance-mass}
\end{align}

Substituting \eqref{eq:total-resonance-mass}
into \eqref{eq:packet-mass-reduction},
we conclude that
\[
 \sum_{\substack{0<|k|\le N\\
 k\in\mathcal P}}\mathcal K_R(k)
 \le(1+\log N)
 \left(
 \frac1\eps+
 \frac1{(1-2\eps^2)(1-2\eps)}
 \right).
\]
Since $N\ge2$ implies
$1+\log N\le2\log(2N)$,
this proves \eqref{eq:packet-dirichlet-mass}
with the explicit choice
\[
 C_\eps=
 2\left(
 \frac1\eps+
 \frac1{(1-2\eps^2)(1-2\eps)}
 \right).
\]

Finally, Lemma~\ref{lem:unalias} shows that
every nonzero strong frequency is contained in
$\mathcal P$; thus the strong-frequency sum
is a sub-sum of the packet sum, whose terms
$\mathcal K_R(k)$ are nonnegative. Therefore, \eqref{eq:strong-dirichlet-mass}
follows from \eqref{eq:packet-dirichlet-mass}.
\end{proof}

\begin{proof}[Proof of Theorem~\ref{thm:residual}]

Since $\|f\|_\infty\le1$ by
\eqref{eq:centered-interval-function},
lacunarity \eqref{eq:lacunarity}, packet amplitude
\eqref{eq:packet-amplitude}, and the residual definition
\eqref{eq:unaliased-residual} give
\begin{equation}
 \|r_{\rm ua}\|_\infty
 \le 1+\frac{3}{1-2\eps}.
 \label{eq:residual-uniform-bound}
\end{equation}
We retain this explicit bound to cover $R=2,3$
when $C_{\eps,h}$ is defined below.
Henceforth suppose $R\ge4$ and set
$N=\lfloor\sqrt R\rfloor$.
By the definition of the floor function,
$N\ge2$ and $N^2\le R<(N+1)^2$.
All estimates below are uniform in $\vartheta$.
We use the two cases of Lemma~\ref{lem:dichotomy}.

\medskip\noindent
\textbf{Case 1: no positive strong frequency lies in $[N/2,N]$.}
Apply Lemma~\ref{lem:vaaler} with $H=f$, and let
$T_N,\Delta_N$ be its polynomials. Since
$\widehat f(0)=0$ and \eqref{eq:vaaler-mean} gives
$\widehat T_N(0)=0$, there is no constant term in
$T_N$.

Recall the set $\mathcal P$ from
\eqref{eq:extracted-frequencies}. Define
the trigonometric polynomials
\[
 P_N(\vartheta)=
 \sum_{\substack{0<|k|\le N\\k\notin\mathcal P}}
 \widehat T_N(k)\chi_k(\vartheta)
 \text{ and }
 D_N(\vartheta)=
 \sum_{\substack{0<|k|\le N\\k\in\mathcal P}}
 (\widehat T_N(k)-\widehat f(k))\chi_k(\vartheta).
\]
For every $j$ in $J$, let
\[
 U_j^{>N}(\vartheta)=
 \sum_{\substack{k\in\mathcal P_j\\|k|>N}}
 \widehat f(k)\chi_k(\vartheta).
\]
The disjointness of the sets $\mathcal P_j$ now gives the
exact identity
\begin{equation}
 r_{\rm ua}=(f-T_N)+P_N+D_N-\sum_{j\in J}U_j^{>N}.
 \label{eq:nonresonant-decomposition}
\end{equation}
We first estimate $f-T_N$, using the
Fourier coefficient bounds from
Lemma~\ref{lem:vaaler} together with the
positive-majorant estimate
\eqref{eq:vaaler-box-error}.

The centered interval function
\eqref{eq:centered-interval-function} has
$\Var(f_{\rm mid})\le2$: it has two unit jumps
when $0<\rho<1$ and vanishes when $\rho=0$.
Thus
\eqref{eq:vaaler-majorant} and
\eqref{eq:vaaler-error} imply that for every integer $k$ we have
\begin{equation}
 0\le\widehat \Delta_N(0)\le\frac1{N+1}
 \text{ and }
 |\widehat \Delta_N(k)|\le\frac1{N+1}.
 \label{eq:vaaler-error-coefficients}
\end{equation}
For every frequency $k$ with $0<|k|\le N$
that is not strong, negating the defining
condition \eqref{eq:strong} implies
that at least one coordinate $i$ satisfies
$\normT{k\omega_i}>\eps/|k|$.
Thus, by \eqref{eq:dirichlet-kernel-bound},
\begin{equation}
 \mathcal K_R(k)\le\frac{|k|}{2\eps R}.
 \label{eq:nonstrong-kernel}
\end{equation}
Since $\Delta_N$ is a nonnegative trigonometric
polynomial of degree at most $N$,
\eqref{eq:fourier-average} and
\eqref{eq:vaaler-error-coefficients},
together with the triangle inequality, give
\[
\begin{aligned}
 A_R^{(h)}\Delta_N(\vartheta)
 &\le\widehat \Delta_N(0)+
 \sum_{0<|k|\le N}
 |\widehat \Delta_N(k)|\mathcal K_R(k)\\
 &\le\frac1{N+1}\left(
 1+\sum_{0<|k|\le N}\mathcal K_R(k)
 \right).
\end{aligned}
\]

We now split the sum into strong and
nonstrong frequencies. Since we are in Case~1 and
$N^2\le R<(N+1)^2$, the mass estimate
\eqref{eq:strong-dirichlet-mass} applies to
the strong frequencies; the pointwise estimate
\eqref{eq:nonstrong-kernel} applies to all
remaining frequencies.
Consequently,
\[
\begin{aligned}
 A_R^{(h)}\Delta_N(\vartheta)
 &\le\frac1{N+1}\left(
 1+
 \sum_{\substack{0<|k|\le N\\
 k\ {\rm strong}}}\mathcal K_R(k)
 +
 \sum_{\substack{0<|k|\le N\\
 k\ {\rm not\ strong}}}\mathcal K_R(k)
 \right)\\
 &\le\frac1{N+1}\left[
 1+
  C_\eps \log(2N)
 +\frac1{\eps R}\sum_{k=1}^Nk
 \right]\\
 &=\frac1{N+1}\left[
 1+
  C_\eps\log(2N)
 +\frac{N(N+1)}{2\eps R}
 \right].
\end{aligned}
\]
Using $R\ge N^2$ and $N\ge2$
from the choice of $N$, we have
\[
 \frac{N(N+1)}{2\eps R}
 \le\frac{N+1}{2\eps N}
 \le\frac3{4\eps}.
\]
Consequently,
\[
 A_R^{(h)}\Delta_N(\vartheta)
 \le\frac1{N+1}\left[
 1+
  C_\eps\log(2N)
 +\frac3{4\eps}
 \right].
\]
Finally, since $N\ge2$ and $R\ge N^2$,
we have $\log(2N)\ge\log4$ and
$1/(2R^h)\le1/(2N)$.
Define the explicit constant
\[
 C'_\eps\defeq{}C_\eps+
 \frac{\frac32+\frac{3}{4\eps}}{\log4}.
\]
The preceding estimates then give
\begin{equation}
\begin{aligned}
 |A_R^{(h)}(f-T_N)(\vartheta)|
 &\le\frac1{N+1}\left[
 1+C_\eps\log(2N)+\frac3{4\eps}
 \right]+\frac1{2R^h}\\
 &\le C'_\eps\frac{\log(2N)}N.
\end{aligned}
 \label{eq:vaaler-average-bound}
\end{equation}

Every frequency appearing in $P_N$ is
not strong: Lemma~\ref{lem:unalias}
places every strong frequency in
$\mathcal P$, whereas $P_N$ is supported
in its complement.
Moreover, \eqref{eq:interval-fourier}
and \eqref{eq:vaaler-coefficients},
together with $\Var(f_{\rm mid})\le2$,
give for every $0<|k|\le N$ that
\[
 |\widehat T_N(k)|
 \le\frac1{\pi|k|}+\frac1{N+1}.
\]
Applying \eqref{eq:fourier-average}
and \eqref{eq:nonstrong-kernel},
we obtain
\begin{equation}
\begin{aligned}
 |A_R^{(h)}P_N(\vartheta)|
 &\le
 \sum_{\substack{0<|k|\le N\\
 k\notin\mathcal P}}
 |\widehat T_N(k)|\mathcal K_R(k)\\
 &\le\frac1{2\eps R}
 \sum_{0<|k|\le N}
 \left(\frac1\pi+\frac{|k|}{N+1}\right)\\
 &=\frac1{\eps R}
 \sum_{k=1}^N
 \left(\frac1\pi+\frac{k}{N+1}\right)\\
 &=\frac N{\eps R}
 \left(\frac1\pi+\frac12\right)\\
 &\le\frac1{\eps N}
 \left(\frac1\pi+\frac12\right),
\end{aligned}
\label{eq:p-n-bound}
\end{equation}
where the last inequality uses $R\ge N^2$.

By \eqref{eq:vaaler-coefficients} and
$\Var(f_{\rm mid})\le2$, every coefficient
of $D_N$ has modulus at most $1/(N+1)$.
Thus \eqref{eq:fourier-average} gives
\[
\begin{aligned}
 |A_R^{(h)}D_N(\vartheta)|
 &\le
 \sum_{\substack{0<|k|\le N\\
 k\in\mathcal P}}
 |\widehat T_N(k)-\widehat f(k)|
 \mathcal K_R(k)\\
 &\le\frac1{N+1}
 \sum_{\substack{0<|k|\le N\\
 k\in\mathcal P}}\mathcal K_R(k).
\end{aligned}
\]
Applying \eqref{eq:packet-dirichlet-mass},
we obtain
\begin{equation}
 |A_R^{(h)}D_N(\vartheta)|
 \le C_\eps\frac{\log(2N)}{N+1}.
 \label{eq:d-n-bound}
\end{equation}

It remains to control the packet tails
$U_j^{>N}$ in the exact decomposition
\eqref{eq:nonresonant-decomposition}.
Suppose first that a primitive strong
resonance not exceeding $N$ exists,
and let $q_{j_N}$ be the largest one. For every $j\le j_N$, by
\eqref{eq:interval-fourier},
\eqref{eq:fourier-average}, and
\eqref{eq:one-kernel-bound}, we obtain
\[
\begin{aligned}
 |A_R^{(h)}U_j^{>N}(\vartheta)|
 &\le
 2\sum_{\substack{N/q_j<m\le M_j\\m\in\N}}
 \frac1{\pi mq_j}
 \frac1{2Rm\delta_j}\\
 &\le\frac1{\pi Rq_j\delta_j}
 \sum_{m>N/q_j}m^{-2}.
\end{aligned}
\]
Since $q_j\le N$ implies
$\lfloor N/q_j\rfloor\ge1$, the integral
test $\sum_{m=M+1}^\infty m^{-2}\le M^{-1}$
for $M\ge1$ gives
\[
\begin{aligned}
 \sum_{m>N/q_j}m^{-2}
 &\le\sum_{m=\lfloor N/q_j\rfloor+1}^\infty m^{-2}\\
 &\le\frac1{\lfloor N/q_j\rfloor}
 \le\frac{2q_j}{N}.
\end{aligned}
\]
Consequently,
\begin{equation}
 |A_R^{(h)}U_j^{>N}(\vartheta)|
 \le\frac2{\pi RN\delta_j}.
 \label{eq:packet-tail-at-cutoff}
\end{equation}

For $j<j_N$, \eqref{eq:cross-separation}
gives
\begin{equation}
 |A_R^{(h)}U_j^{>N}(\vartheta)|
 \le\frac{2q_{j+1}}
 {\pi(1-2\eps^2)RN}.
 \label{eq:old-packet-tail}
\end{equation}
Summing \eqref{eq:old-packet-tail} over
$j<j_N$, and then using
\eqref{eq:earlier-denominator-geometric-sum}
and $q_{j_N}\le N$,
\[
\begin{aligned}
 \sum_{j<j_N}|A_R^{(h)}U_j^{>N}(\vartheta)|
 &\le\frac{2q_{j_N}}
 {\pi(1-2\eps^2)(1-2\eps)RN}\\
 &\le\frac2
 {\pi(1-2\eps^2)(1-2\eps)R}.
\end{aligned}
\]

For the last primitive strong resonance
$q_{j_N}$, \eqref{eq:nonresonant-delta}
and \eqref{eq:packet-tail-at-cutoff}
give
\[
\begin{aligned}
 |A_R^{(h)}U_{j_N}^{>N}(\vartheta)|
 &\le\frac2{\pi RN\delta_{j_N}}\\
 &\le\frac{2N}{\pi\eps Rq_{j_N}}\\
 &\le\frac2{\pi\eps Nq_{j_N}}
 \le\frac2{\pi\eps N},
\end{aligned}
\]
where we used $R\ge N^2$ and $q_{j_N}\ge1$.

Every primitive strong resonance
$q_j$ with $j>j_N$ exceeds $N$,
so $U_j^{>N}=U_j$.
If $q_{j_N+1}$ exists, the lacunarity
\eqref{eq:lacunarity} and packet amplitude
\eqref{eq:packet-amplitude} give
\begin{equation}
\begin{aligned}
 \left\|\sum_{j>j_N}U_j\right\|_\infty
 &\le 3\sum_{j>j_N}\frac1{q_j}\\
 &\le\frac{3}{(1-2\eps)q_{j_N+1}}\\
 &\le\frac{3}{(1-2\eps)N}.
\end{aligned}
 \label{eq:future-packets-nonresonant}
\end{equation}

If the sequence of primitive strong
resonances terminates at $q_{j_N}$,
the future sum is empty.

If no primitive strong resonance
is at most $N$, then all packets
have frequencies of absolute value
greater than $N$.
The preceding amplitude argument
applies to the entire packet sum,
starting with $q_1>N$, if it exists.

Combining these bounds with
\eqref{eq:nonresonant-decomposition},
\eqref{eq:vaaler-average-bound},
\eqref{eq:p-n-bound}, \eqref{eq:d-n-bound},
and the packet-tail estimates above, we may take
\[
\begin{aligned}
 C_{\eps,\mathrm{I}}\defeq\frac32\Bigg[
 &C'_\eps+C_\eps+\frac1{\log4}\Bigg(
 \frac{\pi^{-1}+\frac12}{\eps}
 +\frac2{\pi(1-2\eps^2)(1-2\eps)}\\
 &\hspace{21mm}+\frac2{\pi\eps}
 +\frac3{1-2\eps}\Bigg)\Bigg].
\end{aligned}
\]
Indeed, the floor choice $N=\lfloor\sqrt R\rfloor$
and $N\ge2$ give $N\le\sqrt R<N+1$
and $\sqrt R/N\le3/2$, while
$\log(2N)\ge\log4$ and $\log(2N)\le\log(2R)$.
It follows that
\begin{equation}
 |A_R^{(h)}r_{\rm ua}(\vartheta)|
 \le C_{\eps,\mathrm{I}}
 \frac{\log(2R)}{\sqrt R}.
 \label{eq:case-one-bound}
\end{equation}

\medskip\noindent
\textbf{Case 2: a positive strong frequency lies in $[N/2,N]$.}
Let $k_*$ be a strong frequency in $[N/2,N]$,
and let
\[
 j_N=\max\{j\in J:q_j\le N\},
 q=q_{j_N}\text{ and }\delta=\delta_{j_N}.
\]
By Lemma~\ref{lem:dichotomy}, $q$ is the
primitive strong resonance associated with
$k_*$ and is the last primitive strong
resonance not exceeding $N$.
By \eqref{eq:resonant-delta},
\[
 \delta\le4\eps\frac q{N^2}.
\]
Since $N\ge2$ and $R<(N+1)^2$,
we have $R<(3N/2)^2=9N^2/4$.
Combining this with
\eqref{eq:resonant-delta}, we obtain
\begin{equation}
 \delta\le9\eps\frac qR.
 \label{eq:delta-at-scale}
\end{equation}

The residual admits the exact decomposition
\begin{equation}
 r_{\rm ua}=(\operatorname{Id}-P_q)f
 +(P_qf-U_{j_N})-\sum_{j\in J\setminus\{j_N\}}U_j.
 \label{eq:resonant-decomposition}
\end{equation}

By Lemma~\ref{lem:aggregate} and
\eqref{eq:delta-at-scale},
\begin{equation}
\begin{aligned}
 |A_R^{(h)}(\operatorname{Id}-P_q)f(\vartheta)|
 &\le C_h\left(
 \frac qR+
 9\eps\frac{q^{2-1/h}}R\right)\\
 &\le C_h(1+9\eps)R^{-1/(2h)}.
\end{aligned}
 \label{eq:aggregate-at-scale}
\end{equation}
Here $q\le N\le\sqrt R$ implies
$q/R\le R^{-1/2}\le R^{-1/(2h)}$ and
$q^{2-1/h}/R\le R^{-1/(2h)}$, using
$h\ge2$ and $R\ge1$.

Recall the explicit choice $C_{\rm tail}=600$
from \eqref{eq:complete-tail-bound}.
By that estimate and
\eqref{eq:delta-at-scale},
\begin{equation}
\begin{aligned}
 |A_R^{(h)}(P_qf-U_{j_N})(\vartheta)|
 &\le C_{\rm tail}
 \frac{(1+R\delta)\log(2R)}{qR}\\
 &\le C_{\rm tail}
 \left(\frac1q+9\eps\right)
 \frac{\log(2R)}R\\
 &\le C_{\rm tail}(1+9\eps)
 \frac{\log(2R)}R.
\end{aligned}
 \label{eq:complete-tail-at-scale}
\end{equation}

For every $j<j_N$, the cross-separation
estimate $q_{j+1}\delta_j\ge1-2\eps^2$ from
\eqref{eq:cross-separation} and the
packet-average bound \eqref{eq:packet-average} give
\begin{equation}
 |A_R^{(h)}U_j(\vartheta)|
 \le\frac{\pi}{6(1-2\eps^2)}
 \frac{q_{j+1}}{q_jR}.
 \label{eq:past-packets}
\end{equation}
Since $q_j\ge1$, \eqref{eq:lacunarity}
gives
\begin{equation}
\begin{aligned}
 \sum_{j<j_N}|A_R^{(h)}U_j(\vartheta)|
 &\le\frac{\pi}{6(1-2\eps^2)R}
 \sum_{j<j_N}q_{j+1}\\
 &\le\frac{\pi}
 {6(1-2\eps^2)(1-2\eps)}
 \frac qR\\
 &\le\frac{\pi}
 {6(1-2\eps^2)(1-2\eps)}
 R^{-1/2}.
\end{aligned}
 \label{eq:past-packets-sum}
\end{equation}

If $q_{j_N+1}$ exists,
\eqref{eq:frequency-gap}, applied to
$k_*$, gives
$q_{j_N+1}>2k_*\ge N$.
Therefore, by \eqref{eq:lacunarity}
and \eqref{eq:packet-amplitude},
\begin{equation}
\begin{aligned}
 \left\|\sum_{j>j_N}U_j\right\|_\infty
 &\le3\sum_{j>j_N}\frac1{q_j}\\
 &\le\frac3{(1-2\eps)q_{j_N+1}}\\
 &\le\frac3{(1-2\eps)N}\\
 &\le\frac9{2(1-2\eps)\sqrt R}.
\end{aligned}
 \label{eq:future-packets-resonant}
\end{equation}
Here $\sqrt R<N+1\le3N/2$
for $N\ge2$, which yields
$N\ge2\sqrt R/3$ and justifies
the last inequality.
If the sequence of primitive strong
resonances terminates at $q_{j_N}$,
the future sum is empty.

Combining \eqref{eq:resonant-decomposition},
\eqref{eq:aggregate-at-scale},
\eqref{eq:complete-tail-at-scale},
\eqref{eq:past-packets-sum}, and
\eqref{eq:future-packets-resonant}, we may take
\[
\begin{aligned}
 C_{\eps,h,\mathrm{II}}\defeq
 &(C_h+C_{\rm tail})(1+9\eps)\\
 &+\frac1{\log4}\left(
 \frac{\pi}{6(1-2\eps^2)(1-2\eps)}
 +\frac9{2(1-2\eps)}\right).
\end{aligned}
\]
Here $R\ge4$ ensures that $R^{-1/2}$ is at most
$\log(2R)/(\sqrt R\log4)$. Consequently,
\begin{equation}
 |A_R^{(h)}r_{\rm ua}(\vartheta)|
 \le C_{\eps,h,\mathrm{II}}
 \left(
 R^{-1/(2h)}
 +\frac{\log(2R)}{\sqrt R}
 \right).
 \label{eq:case-two-bound}
\end{equation}

Set
\[
 C_{\eps,h}\defeq\max\left\{
 3^{1/4}\left(1+\frac3{1-2\eps}\right),
 C_{\eps,\mathrm{I}},
 C_{\eps,h,\mathrm{II}}\right\}.
\]
For $R=2,3$, the uniform residual estimate
\eqref{eq:residual-uniform-bound} and $h\ge2$
imply \eqref{eq:residual-bound}, since
$R^{-1/(2h)}\ge3^{-1/4}$.
For $R\ge4$, the result follows from
\eqref{eq:case-one-bound} and \eqref{eq:case-two-bound}. For fixed $h\ge2$,
both series
\[
 \sum_{k\ge1}2^{-k/(2h)}
 \text{ and }
 \sum_{k\ge1}(1+k)2^{-k/2}
\]
converge. The term with $k=0$ is finite by
\eqref{eq:residual-uniform-bound}. Hence
\eqref{eq:residual-summability} follows.
\end{proof}

\begin{remark}[The decay exponent]\label{rem:cutoff}
The exponent in Theorem~\ref{thm:residual} is not
intended to be optimal. The cutoff
$N=\lfloor\sqrt R\rfloor$ makes the scale
dichotomy and the corresponding estimates
particularly transparent. A different choice
of cutoff may improve the decay exponent,
but no optimization is needed here: a positive
power of decay suffices for the dyadic
summability used in the geometric part
of the proof.
\end{remark}

\section{Geometric rectification and proof of the main theorem}
\label{sec:geometric-rectification}

We now turn from the residual estimate of
Theorem~\ref{thm:residual} to the geometric correction of the
original point counts. The central result is
Proposition~\ref{prop:geometric-correction}: it constructs one
global bi-Lipschitz map that absorbs the resonant packets into exact
unit-cell volumes, while the remaining counting error has uniformly
summable dyadic discrepancy. Its proof is completed in
Subsection~\ref{sec:geometric-correction}.

Recall the mean fiber count $\bar\rho>0$ from
\eqref{eq:mean-fiber-count}.
For every $v$ in $\Z^d$, define the centered unit cube
and its integer translates by
\[
 \mathcal Q=[-1/2,1/2)^d
 \text{ and }
 \mathcal Q_v=v+\mathcal Q.
\]

\begin{proposition}[Geometric correction with summable residual discrepancy]
\label{prop:geometric-correction}
Assume $h\ge2$, and let $(X_v)_{v\in\Z^d}$ be the fibers
of Proposition~\ref{prop:normal-form}, where $X_v=X_{n,z}$
for $v=(n,z)$ in $\Z^h\times\Z^{d-h}$.
There exist a global bi-Lipschitz homeomorphism
$\Phi:\R^d\to\R^d$, a bounded function
$r_d:\Z^d\to\R$, and a nonnegative summable sequence
$(\sigma_k)_{k\in\N_0}$ such that for every $v$ in $\Z^d$ we have
\begin{equation}
 \#X_v-\bar\rho\,|\Phi(\mathcal Q_v)|=r_d(v)
 \label{eq:geometric-correction-statement}
\end{equation}
and for every $k$ in $\N_0$ and every $v_0$ in $\Z^d$ we have
\begin{equation}
 \left|
 \sum_{v\in(v_0+[0,2^k)^d)\cap\Z^d}r_d(v)
 \right|\le\sigma_k2^{kd}.
 \label{eq:geometric-block-statement}
\end{equation}
\end{proposition}

The exact cell-average extension and the rank-one Jacobian lemma
provide the map. We then identify the residual and prove the block
estimate in Proposition~\ref{prop:geometric-correction}. Finally, a
bi-Lipschitz pullback lemma transfers this estimate to transformed
cubes and completes the proof of \hyperlink{main-theorem}{Main Theorem}.

\subsection{Exact cell averages}\label{sec:cell-averages}

We now extend each resonant packet $U_j$
to a function $\widetilde U_j$ on the physical
space $\R^d$, so that its integral over each
unit cell agrees exactly with the corresponding
packet value. The construction uses a Fourier
multiplier that compensates for averaging over
the cell. We also show that the extensions
retain the amplitude estimates needed for
the bi-Lipschitz rectification.

For every $s=(s_1,\ldots,s_d)$ in $\R^d$, define
\begin{equation}
 \mathfrak s_d(s)
 =\int_{\mathcal Q}\e^{2\pi\ii s\cdot y}\,dy
 =\prod_{i=1}^d
 \frac{\sin(\pi s_i)}{\pi s_i},
 \label{eq:cell-transform}
\end{equation}
where each factor is understood to be $1$
when $s_i=0$.

For every $j$ in $J$, embed the vector $\xi_{q_j}$
from $\R^h$ into $\R^d$ by
\[
 \eta_j\defeq(\xi_{q_j},0)
 \in\R^h\times\R^{d-h}.
\]
By the cutoff \eqref{eq:packet-cutoff},
$|m|\|\eta_j\|_\infty\le c_0=1/8$
for $0<|m|\le M_j$. The elementary bound
$\sin(\pi t)/(\pi t)\ge2/\pi$ for
$|t|\le1/2$ (with value $1$ at $t=0$)
then gives, by \eqref{eq:cell-transform},
$\mathfrak s_d(m\eta_j)\ge(2/\pi)^d>0$.
For every $j$ in $J$ and $x$ in $\R^d$, define
\begin{equation}
 \widetilde U_j(x)\defeq
 \sum_{0<|m|\le M_j}
 \frac{\widehat f(mq_j)}
 {\mathfrak s_d(m\eta_j)}
 \e^{2\pi\ii mq_j\theta}
 \e^{2\pi\ii m\eta_j\cdot x}.
 \label{eq:stripe-extension}
\end{equation}

\begin{lemma}[Exact cell-average extension]
\label{lem:cell-average}
For every $j$ in $J$, the function $\widetilde U_j$ is real-valued
and, for every $(y,z)$ in $\R^h\times\R^{d-h}$, has the form
\[
 \widetilde U_j(y,z)
 =\mathfrak u_j(q_j\theta+\xi_{q_j}\cdot y),
\]
where $\mathfrak u_j$ is a trigonometric polynomial
on $\T$ with $\int_\T \mathfrak u_j(t)\,dt=0$.
For every $(n,z)$ in $\Z^h\times\Z^{d-h}$,
\begin{equation}
 \int_{\mathcal Q_{(n,z)}}\widetilde U_j(x)\,dx
 =U_j(\theta+n\cdot\omega).
 \label{eq:exact-cell-average}
\end{equation}
Moreover, there is a constant $C_d>0$,
depending only on $d$, such that for every $j$ in $J$
\begin{equation}
 \|\widetilde U_j\|_\infty
 \le\frac{C_d}{q_j}
 \text{ and }
 \sum_{j\in J}\sqrt{\|\widetilde U_j\|_\infty}<\infty.
 \label{eq:stripe-amplitude}
\end{equation}
\end{lemma}

\begin{proof}
Define
\[
 \mathfrak u_j(t)\defeq
 \sum_{0<|m|\le M_j}
 \frac{\widehat f(mq_j)}
 {\mathfrak s_d(m\eta_j)}
 \e^{2\pi\ii mt}.
\]
By \eqref{eq:stripe-extension}, for
$x=(y,z)$ in $\R^h\times\R^{d-h}$,
\[
 \widetilde U_j(y,z)
 =\mathfrak u_j(q_j\theta+\xi_{q_j}\cdot y).
\]
Since $f$ is real-valued and
$\mathfrak s_d$ is real and even,
the coefficients of $\mathfrak u_j$ have
conjugate symmetry. Thus $\mathfrak u_j$ is
real-valued, and $\int_\T \mathfrak u_j=0$
because its constant Fourier
coefficient vanishes.

For every $(n,z)$ in $\Z^h\times\Z^{d-h}$,
a change of variables gives
\[
\begin{aligned}
 \int_{\mathcal Q_{(n,z)}}
 \e^{2\pi\ii m\eta_j\cdot x}\,dx
 &=\e^{2\pi\ii m\eta_j\cdot(n,z)}
   \mathfrak s_d(m\eta_j)\\
 &=\e^{2\pi\ii m\xi_{q_j}\cdot n}
   \mathfrak s_d(m\eta_j).
\end{aligned}
\]
Since $q_j\widetilde\omega
=p_{q_j}+\xi_{q_j}$, we have
$\e^{2\pi\ii m\xi_{q_j}\cdot n}
=\e^{2\pi\ii mq_jn\cdot\omega}$.
Substituting this integral identity into
\eqref{eq:stripe-extension} cancels
$\mathfrak s_d(m\eta_j)$ term by term;
the remaining sum is precisely
\eqref{eq:packet} evaluated at
$\theta+n\cdot\omega$. This proves
\eqref{eq:exact-cell-average}.

We turn to the amplitude estimate.
For $1\le m\le M_j$, put
$b_m\defeq\mathfrak s_d(m\eta_j)^{-1}$.
Since $\mathfrak s_d$ is positive
on $[-c_0,c_0]^d$, define
\[
 \mathfrak S_d\defeq
 \sup_{\|s\|_\infty\le c_0}
 \frac1{\mathfrak s_d(s)}\text{ and }
 \mathfrak L_d\defeq
 \sup_{\|s\|_\infty\le c_0}
 \sum_{i=1}^d
 \left|
 \partial_{s_i}
 \frac1{\mathfrak s_d(s)}
 \right|.
\]
These constants are finite and depend
only on $d$. Explicitly, since $t\mapsto\sin(\pi t)/(\pi t)$ is even and
decreasing on $[0,1/2]$, we have $\mathfrak S_d=\mathfrak S_1^d$, where
$\mathfrak S_1=(\pi/8)/\sin(\pi/8)$. Moreover, writing
$\sin(\pi t)/(\pi t)=\int_0^1\cos(\pi ts)\,ds$ shows that its derivative
has modulus at most $\pi^2|t|/3\le\pi^2/24$ for $|t|\le c_0$.
Differentiating the product in \eqref{eq:cell-transform} therefore gives
$\mathfrak L_d\le d\pi^2\mathfrak S_1^{d+1}/24$. Since $m\eta_j$ and $(m+1)\eta_j$
lie in $[-c_0,c_0]^d$ by
\eqref{eq:packet-cutoff}, the mean value
inequality applied to $1/\mathfrak s_d$
along each segment gives
\[
 |b_m|\le \mathfrak S_d
 \text{ and }
 \sum_{m=1}^{M_j-1}|b_{m+1}-b_m|
 \le \mathfrak L_dM_j\|\eta_j\|_\infty
 \le \mathfrak L_dc_0.
\]
By \eqref{eq:interval-fourier} and
\eqref{eq:stripe-extension},
\[
 \widetilde U_j(x)
 =\frac1{\pi q_j}
 \sum_{m=1}^{M_j}\frac{b_m}{m}
 \bigl[
 \sin\bigl(2\pi m
 (q_j(\theta+\rho)+\eta_j\cdot x)\bigr)
 -\sin\bigl(2\pi m
 (q_j\theta+\eta_j\cdot x)\bigr)
 \bigr].
\]
Summation by parts gives
\[
 \sum_{m=1}^{M_j}
 \frac{b_m\sin(2\pi mt)}m
 =b_{M_j}H_{M_j}(t)
 +\sum_{m=1}^{M_j-1}
 (b_m-b_{m+1})H_m(t).
\]
By Lemma~\ref{lem:sine-harmonic} and
the preceding bounds
$|b_{M_j}|\le \mathfrak S_d$ and
$\sum|b_m-b_{m+1}|\le c_0\mathfrak L_d$,
\[
 \left|
 \sum_{m=1}^{M_j}
 \frac{b_m\sin(2\pi mt)}m
 \right|
 \le(\pi+1)(\mathfrak S_d+c_0\mathfrak L_d).
\]
Applying this estimate to both sine
sums yields
\[
 \|\widetilde U_j\|_\infty
 \le\frac{2(\pi+1)}{\pi q_j}
 (\mathfrak S_d+c_0\mathfrak L_d).
\]
Thus the first inequality in
\eqref{eq:stripe-amplitude} holds with
\[
 C_d\defeq\frac{2(\pi+1)}{\pi}
 (\mathfrak S_d+c_0\mathfrak L_d).
\]
Finally, the established amplitude bound
and the lacunary summability
\eqref{eq:lacunary-series} give
\[
 \sum_{j\in J}
 \sqrt{\|\widetilde U_j\|_\infty}
 \le\sqrt{C_d}
 \sum_{j\in J}q_j^{-1/2}<\infty,
\]
which completes the proof.
\end{proof}

\subsection{A rank-one bi-Lipschitz Jacobian}
\label{sec:triangular-map}

We next realize the stripe extensions of
Subsection~\ref{sec:cell-averages} as a prescribed Jacobian.
The following lemma treats summable families of functions depending
on one linear coordinate. It constructs a global bi-Lipschitz map
by displacing points along a single direction, chosen so that the
corresponding primitives have summable gradients. The application
to the resonant packets is given in
Subsection~\ref{sec:geometric-correction}.

\begin{lemma}[Rank-one Jacobian construction]
\label{lem:triangular}
Let $d\ge2$ and let $\mathcal J$ be a finite or
countable index set, possibly empty. For each $j$ in $\mathcal J$,
let $a_j$ be in $\R$, let $\tau_j$ be in $\T$,
and let $\eta_j$ be in $\R^d\setminus\{0\}$.
Let $\mathfrak p_j:\T\to\R$ be a bounded
measurable function satisfying
\[
 \int_\T\mathfrak p_j(t)\,dt=0
 \text{ and }
 \|\mathfrak p_j\|_\infty\le1.
\]
For every $x$ in $\R^d$, define
\[
 g_j(x)\defeq{}a_j\mathfrak p_j(\tau_j+\eta_j\cdot x).
\]
Suppose that
\begin{equation}
 \sum_j\sqrt{|a_j|}<\infty
 \label{eq:square-root-condition}
\end{equation}
and that, for some constants
$0<\lambda_-\le\lambda_+<\infty$,
\begin{equation}
 \lambda_-\le1+\sum_jg_j(x)\le\lambda_+
 \label{eq:positive-density}
\end{equation}
almost everywhere. Then there exists
a global bi-Lipschitz homeomorphism
$\Phi:\R^d\to\R^d$ satisfying
\begin{equation}
 \det D\Phi=1+\sum_jg_j
 \label{eq:prescribed-jacobian}
\end{equation}
almost everywhere.
\end{lemma}

\begin{proof}
We may discard the indices with $a_j=0$.
If no indices remain, the identity map
satisfies the conclusion. Otherwise, put
$\nu_j=\eta_j/\|\eta_j\|$.
For $0<t\le1/2$, a spherical belt
\[
 \{e\in S^{d-1}:|e\cdot\nu_j|<t\}
\]
has measure $\mathcal H^{d-1}$ at most $A_dt$, where
$A_d\defeq(4/\sqrt3)\,\mathcal H^{d-2}(S^{d-2})$. Indeed, in spherical
coordinates the belt has measure
$\mathcal H^{d-2}(S^{d-2})\int_{-t}^{t}(1-s^2)^{(d-3)/2}\,ds$, and the
integrand is at most $2/\sqrt3$ for $|s|\le1/2$.
Put $\Sigma_a=\sum_j\sqrt{|a_j|}$, which is finite and positive
by \eqref{eq:square-root-condition}, and define
\[
 \kappa\defeq\min\left\{\frac1{2\Sigma_a},
 \frac{\mathcal H^{d-1}(S^{d-1})}{2A_d\Sigma_a}\right\}.
\]
Then $\kappa\sqrt{|a_j|}\le1/2$ for every $j$, and the union bound
shows that the belts with $t=\kappa\sqrt{|a_j|}$ have total measure at
most $A_d\kappa\Sigma_a\le\mathcal H^{d-1}(S^{d-1})/2$, so they cannot
cover the sphere.
Hence there
is a unit vector $e$ such that, for every $j$ in $\mathcal J$,
\begin{equation}
 |e\cdot\nu_j|
 \ge\kappa\sqrt{|a_j|}.
 \label{eq:good-direction}
\end{equation}

Since $\mathfrak p_j$ has zero mean, it admits
a periodic Lipschitz primitive $\mathfrak P_j$.
Define
\[
 V_j(x)\defeq
 \frac{a_j}{e\cdot\eta_j}
 \bigl[
 \mathfrak P_j(\tau_j+\eta_j\cdot x)
 -\mathfrak P_j(\tau_j)
 \bigr].
\]
The periodic primitive satisfies
$\mathfrak P_j^\prime=\mathfrak p_j$ almost everywhere.
Since $\eta_j\ne0$, the preimage of a null set of $\T$
under $x\mapsto\tau_j+\eta_j\cdot x$ is null in
$\R^d$, by Fubini's theorem. Thus $V_j(0)=0$
and the chain rule gives
$e\cdot\nabla V_j=g_j$ almost everywhere.
Using $|e\cdot\eta_j|=\|\eta_j\||e\cdot\nu_j|$
and \eqref{eq:good-direction}, we obtain
\begin{equation}
 \|\nabla V_j\|_\infty
 \le\frac{|a_j|}{|e\cdot\nu_j|}
 \le\frac1\kappa\sqrt{|a_j|}.
 \label{eq:gradient-summability}
\end{equation}
The square-root condition \eqref{eq:square-root-condition}, combined with \eqref{eq:gradient-summability},
shows that $\sum_j\|\nabla V_j\|_\infty<\infty$.
Since $V_j(0)=0$, the series $V=\sum_jV_j$
therefore converges uniformly on each bounded
set, and the gradients of its partial sums converge
in $L^\infty$. These gradients are understood weakly:
for each test function, local uniform convergence of
the partial sums allows us to pass to the limit in
the distributional derivative. Thus the $L^\infty$
limit is the weak gradient of $V$. Since $V$ is
globally Lipschitz, Rademacher's theorem identifies
this weak gradient with its classical gradient almost
everywhere. In particular,
$e\cdot\nabla V=\sum_jg_j$
almost everywhere. Define
\begin{equation}
 \Phi(x)=x+V(x)e.
 \label{eq:triangular-map}
\end{equation}
Then $D\Phi=I+e\otimes\nabla V$
almost everywhere, and the matrix
determinant lemma gives
\[
 \det D\Phi
 =1+e\cdot\nabla V
 =1+\sum_jg_j,
\]
proving \eqref{eq:prescribed-jacobian}.

It remains to prove that $\Phi$ is
globally bi-Lipschitz.
Write $x=y+te$, with $y$ in $e^\perp$,
and put
\[
 \phi_y(t)\defeq{}t+V(y+te).
\]
Then
\[
 \Phi(y+te)=y+\phi_y(t)e.
\]
Since $V$ is globally Lipschitz, each $\phi_y$
is locally absolutely continuous. By Fubini's
theorem, there is a full-measure set of $y$ in
$e^\perp$ such that
$\phi_y'(t)=1+e\cdot\nabla V(y+te)$
and \eqref{eq:positive-density} hold for almost
every $t$ in $\R$. For every such $y$, integration
gives, for all real $s<t$,
\[
 \lambda_-(t-s)
 \le\phi_y(t)-\phi_y(s)
 \le\lambda_+(t-s).
\]
This full-measure set of transverse coordinates is
dense. As $V$ is continuous, the inequalities
extend, for each $s<t$, to every $y$ in $e^\perp$.
Consequently, every $\phi_y$ is a strictly
increasing bi-Lipschitz bijection of $\R$.

Since $\Phi$ preserves the $e^\perp$
coordinate and acts as $\phi_y$ on each line,
it is a continuous bijection of $\R^d$.
It is globally Lipschitz because $V$ is.
To control its inverse,
put $L=\operatorname{Lip}(V)$ and let
$s=\phi_y(t)$ and
$s'=\phi_{y'}(t')$. Then
\[
\begin{aligned}
 \lambda_-|t-t'|
 &\le|\phi_y(t)-\phi_y(t')|\\
 &\le|s-s'|
 +|\phi_{y'}(t')-\phi_y(t')|\\
 &\le|s-s'|+L\|y-y'\|.
\end{aligned}
\]
Put $p=y+se$ and $p'=y'+s'e$. Then $\Phi^{-1}(p)=y+te$ and
$\Phi^{-1}(p')=y'+t'e$, and both $\|y-y'\|$ and $|s-s'|$ are at most
$\|p-p'\|$. The preceding bound therefore gives
\[
 \|\Phi^{-1}(p)-\Phi^{-1}(p')\|
 \le\|y-y'\|+|t-t'|
 \le\left(1+\frac{1+L}{\lambda_-}\right)\|p-p'\|.
\]
Thus $\Phi^{-1}$ is globally Lipschitz, while
$\operatorname{Lip}(\Phi)\le1+L$.
In particular, $\Phi$ is a global bi-Lipschitz
homeomorphism. This completes the proof.
\end{proof}

\subsection{Geometric correction and residual discrepancy}
\label{sec:geometric-correction}

We now prove Proposition~\ref{prop:geometric-correction}.
The map will absorb a summable tail of the resonant packets
into the volumes of transformed unit cells. The remaining
finite packets, together with the unaliased residual and the
endpoint correction, will be controlled by dyadic block estimates.

Since \eqref{eq:stripe-amplitude} implies
$\sum_j\|\widetilde U_j\|_\infty<\infty$,
its tails tend to zero. We may therefore choose
$J_0$ so large that
\begin{equation}
 \sum_{j\ge J_0}\|\widetilde U_j\|_\infty
 <\frac{\bar\rho}{2}.
 \label{eq:small-tail}
\end{equation}
Define
\begin{equation}
 d_*(x)\defeq\bar\rho+
 \sum_{j\ge J_0}\widetilde U_j(x).
 \label{eq:stripe-density}
\end{equation}
By the triangle inequality and the small-tail
condition \eqref{eq:small-tail}, for every
$x$ in $\R^d$ we have
\[
 \frac{\bar\rho}{2}
 \le d_*(x)\le\frac{3\bar\rho}{2}.
\]

We apply Lemma~\ref{lem:triangular}
to $d_*/\bar\rho$. By
Lemma~\ref{lem:cell-average},
\[
 \widetilde U_j(x)=
 \mathfrak u_j(q_j\theta+\eta_j\cdot x)
 \text{ and }\int_\T \mathfrak u_j=0.
\]
For each $j$ in $J$ with $j\ge J_0$ and $\mathfrak u_j\ne0$,
put
\[
 a_j\defeq\frac{\|\mathfrak u_j\|_\infty}{\bar\rho},
 \mathfrak p_j\defeq\frac{\mathfrak u_j}{\|\mathfrak u_j\|_\infty}
 \text{ and }\tau_j\defeq{}q_j\theta.
\]
Terms with $\mathfrak u_j=0$ are omitted;
the remaining indices form a finite or countable
set, as allowed in Lemma~\ref{lem:triangular}.
Here $\eta_j\ne0$ by rational independence,
since $\xi_{q_j}\ne0$. Hence the map
$x\mapsto q_j\theta+\eta_j\cdot x
\pmod1$ is surjective onto $\T$.
Hence
$\|\mathfrak u_j\|_\infty=\|\widetilde U_j\|_\infty$,
and \eqref{eq:stripe-amplitude} gives
\[
 \sum_{j\ge J_0}\sqrt{a_j}
 =\frac1{\sqrt{\bar\rho}}
 \sum_{j\ge J_0}
 \sqrt{\|\widetilde U_j\|_\infty}
 <\infty.
\]
Thus the square-root condition
\eqref{eq:square-root-condition} follows from
\eqref{eq:stripe-amplitude}, while the
positive-density condition
\eqref{eq:positive-density} follows from
\eqref{eq:small-tail} and
\eqref{eq:stripe-density}. All the hypotheses
of Lemma~\ref{lem:triangular} therefore hold,
with $\lambda_-=1/2$ and
$\lambda_+=3/2$. We obtain a
global bi-Lipschitz map $\Phi$
satisfying
\begin{equation}
 \det D\Phi=\frac{d_*}{\bar\rho}
 \label{eq:jacobian-density}
\end{equation}
almost everywhere.

By the area formula, Lemma~\ref{lem:cell-average},
and \eqref{eq:jacobian-density},
\begin{align}
 \bar\rho\,|\Phi(\mathcal Q_{(n,z)})|
 &=\bar\rho\int_{\mathcal Q_{(n,z)}}
 \det D\Phi(x)\,dx \notag\\
 &=\int_{\mathcal Q_{(n,z)}}d_*(x)\,dx
 \notag\\
 &=\bar\rho+
 \sum_{j\ge J_0}
 U_j(\theta+n\cdot\omega).
 \label{eq:corrected-cell-volume}
\end{align}
Here the last equality uses
$|\mathcal Q_{(n,z)}|=1$ and the
uniform convergence of the series
in \eqref{eq:stripe-density}, which
justifies termwise integration.

\paragraph{Active residual and extension to the physical dimension.}

For every $n$ in $\Z^h$, define the active residual by
\begin{equation}
 r_h(n)\defeq{}r_{\rm ua}(\theta+n\cdot\omega)
 +\sum_{j<J_0}U_j(\theta+n\cdot\omega)+\iota(n).
 \label{eq:active-residual}
\end{equation}
Then \eqref{eq:centered-fiber-discrepancy},
\eqref{eq:unaliased-residual}, and
\eqref{eq:active-residual} give
\begin{equation}
 \#X_{n,z}
 =\bar\rho+\sum_{j\ge J_0}
 U_j(\theta+n\cdot\omega)+r_h(n).
 \label{eq:fiber-count-final}
\end{equation}
Together with \eqref{eq:corrected-cell-volume},
this yields
\begin{equation}
 \#X_{n,z}
 -\bar\rho\,|\Phi(\mathcal Q_{(n,z)})|
 =r_h(n).
 \label{eq:fiber-volume-residual}
\end{equation}

\begin{lemma}[Uniform active block discrepancy]
\label{lem:active-blocks}
There is a nonnegative summable sequence
$(\sigma_k)_{k\ge0}$ such that for every
$k\ge0$ and every $n_0$ in $\Z^h$ we have
\begin{equation}
 \left|
 \sum_{n\in(n_0+[0,2^k)^h)\cap\Z^h}
 r_h(n)
 \right|
 \le\sigma_k2^{kh}
 \text{ and } \sum_{k\ge0}\sigma_k<\infty.
 \label{eq:active-block-discrepancy}
\end{equation}
\end{lemma}

\begin{proof}

Put
\[
 \alpha_k\defeq2^{-kh}
 \sup_{\vartheta\in\T}
 \left|
 \sum_{n\in[0,2^k)^h\cap\Z^h}
 r_{\rm ua}(\vartheta+n\cdot\omega)
 \right|.
\]
By the definition of the box average
\eqref{eq:active-box-average} and the dyadic
summability \eqref{eq:residual-summability},
$\sum_{k\ge0}\alpha_k<\infty$.
For every $k\ge0$ and every
$n_0$ in $\Z^h$, writing $n=n_0+n'$
gives
\[
 \begin{aligned}
 &2^{-kh}\left|
 \sum_{n\in(n_0+[0,2^k)^h)\cap\Z^h}
 r_{\rm ua}(\theta+n\cdot\omega)
 \right|\\
 &\quad=2^{-kh}\left|
 \sum_{n'\in[0,2^k)^h\cap\Z^h}
 r_{\rm ua}(\theta+n_0\cdot\omega
 +n'\cdot\omega)
 \right|
 \le\alpha_k.
 \end{aligned}
\]

We next estimate the finitely many
packets $U_j$ with $j<J_0$. Define
\[
 C_{\rm fin}\defeq
 \frac{\pi}{6}
 \sum_{j<J_0}
 \frac1{q_j\delta_j}.
\]
This constant is finite, since the sum
has finitely many terms and each
$\delta_j$ is positive. By
Lemma~\ref{lem:packet-average}, the
combined normalized contribution of these
packets is at most $C_{\rm fin}R^{-1}$
for every positive integer $R$, uniformly
in the phase.

Finally, the endpoint correction $\iota$ in
Proposition~\ref{prop:normal-form} takes values
in $\{0,1\}$ and is supported on at most
one active index. Hence its normalized
contribution over an active block of side
$R$ is at most $R^{-h}$.
Thus \eqref{eq:active-block-discrepancy}
holds with
\[
 \sigma_k\defeq\alpha_k+
 C_{\rm fin}2^{-k}+2^{-kh}.
\]
All three terms are summable in $k$.
\end{proof}

For every $(n,z)$ in $\Z^h\times\Z^{d-h}$,
extend the residual to $\Z^d$ by
\begin{equation}
 r_d(n,z)\defeq{}r_h(n).
 \label{eq:periodic-residual}
\end{equation}

\begin{corollary}[Full-dimensional block discrepancy]
\label{cor:full-blocks}
For every $k$ in $\N_0$ and $v_0$ in $\Z^d$,
the translated dyadic block $(v_0+[0,2^k)^d)\cap\Z^d$
satisfies
\begin{equation}
 \left|\sum_{v\in(v_0+[0,2^k)^d)\cap\Z^d}r_d(v)\right|
 \le\sigma_k2^{kd},
 \label{eq:full-block-discrepancy}
\end{equation}
where $(\sigma_k)$ is the summable
sequence from Lemma~\ref{lem:active-blocks}.
\end{corollary}

\begin{proof}
By the definition \eqref{eq:periodic-residual},
the inactive coordinates contribute exactly
$2^{k(d-h)}$ copies of the active sum. Hence
\eqref{eq:active-block-discrepancy} gives
\[
 \left|\sum_{v\in(v_0+[0,2^k)^d)\cap\Z^d}r_d(v)\right|
 \le 2^{k(d-h)}\sigma_k2^{kh}
 =\sigma_k2^{kd}.
\]
In particular, an endpoint correction
supported on at most one active index
has normalized contribution
$O(2^{-kh})$, independently of the
number of inactive coordinates.
\end{proof}

\begin{proof}[Proof of Proposition~\ref{prop:geometric-correction}]
The application of Lemma~\ref{lem:triangular} above provides a
global bi-Lipschitz map $\Phi$. Define $r_d$ by
\eqref{eq:periodic-residual}. This function is bounded because
$r_{\rm ua}$ is bounded, the sum of packets with $j<J_0$ is
finite, and $\iota$ is bounded. By \eqref{eq:fiber-volume-residual},
the first conclusion \eqref{eq:geometric-correction-statement}
holds. Corollary~\ref{cor:full-blocks} provides a nonnegative
summable sequence $(\sigma_k)_{k\ge0}$ and establishes the
second conclusion \eqref{eq:geometric-block-statement}.
\end{proof}

\begin{remark}[Strong resonances for almost every rotation vector]
\label{rem:almost-every-correction}
Fix $h\ge2$ and $0<\eps<1/64$. For every positive integer $k$, let
\[
 E_k\defeq\left\{\omega\in\T^h:
 \normTh{k\omega}\le\frac{\eps}{k}\right\}.
\]
Let $\mu_h$ denote normalized Haar measure on $\T^h$.
The map $\omega\mapsto k\omega$ preserves $\mu_h$, so
$\mu_h(E_k)=(2\eps/k)^h$.
Since $\sum_{k\ge1}\mu_h(E_k)<\infty$, the first Borel--Cantelli lemma
shows that for almost every $\omega$ there are only finitely many
strong frequencies. In particular, the family of primitive strong
resonances is finite. We may then choose $J_0$ in
\eqref{eq:small-tail} beyond all of them, so the sum in
\eqref{eq:stripe-density} is empty and the construction yields
$\Phi=\operatorname{id}$. This observation concerns almost every
rotation vector; it does not assert that a nontrivial correction is
necessary for every exceptional vector.
\end{remark}

\subsection{Dyadic pullback of summable discrepancy}
\label{sec:pullback}

We first record a geometric estimate for boundary neighborhoods
of cubes. We then prove a pullback lemma that transfers uniformly
summable block discrepancy through a bi-Lipschitz change of
coordinates; it will be applied to the residual and map of
Proposition~\ref{prop:geometric-correction}.
For a set $E\subset\R^d$ and $t>0$, define
\begin{equation}
 N_t(E)\defeq
 \{x\in\R^d:\dist(x,E)\le t\}.
 \label{eq:boundary-neighborhood}
\end{equation}

\begin{lemma}[Boundary layer of a cube]
\label{lem:cube-boundary-layer}
Let $d\ge2$, and let $S\subset\R^d$ be an open, closed,
or half-open axis-parallel cube of side length $L>0$.
Then, for every $t>0$,
\begin{equation}
 |N_t(\partial S)|
 \le 4^d(L^{d-1}t+t^d).
 \label{eq:cube-boundary-layer}
\end{equation}
\end{lemma}

\begin{proof}
The boundary is identical for the three conventions, so
we may assume that $S=\prod_{i=1}^d[y_i,y_i+L]$.
We estimate the Lebesgue measure of $N_t(\partial S)$.
Define
an outer parallel cube $S_t^+$ by
\[
 S_t^+\defeq\prod_{i=1}^d[y_i-t,y_i+L+t].
\]
For $0<t<L/2$, define the inner open cube
\[
 S_t^-\defeq\prod_{i=1}^d(y_i+t,y_i+L-t),
\]
and set $S_t^-=\varnothing$ when $t\ge L/2$.
Every point of $S_t^-$ is at distance greater than $t$
from $\partial S$. Hence, by \eqref{eq:boundary-neighborhood},
\[
 N_t(\partial S)\subset S_t^+\setminus S_t^-.
\]
Writing $s_+\defeq\max\{s,0\}$ for real $s$, we obtain
\[
 |N_t(\partial S)|
 \le |S_t^+|-|S_t^-|
 =(L+2t)^d-(L-2t)_+^d.
\]
If $0<t\le L/2$, the mean value theorem gives
\[
 \begin{aligned}
 (L+2t)^d-(L-2t)^d
 &\le 4dt(L+2t)^{d-1}\\
 &\le d\,2^{d+1}L^{d-1}t\\
 &\le 4^dL^{d-1}t,
 \end{aligned}
\]
where the last inequality follows from $d\le2^{d-1}$ for
$d\ge2$. If $t>L/2$, then $L<2t$ and thus
\[
 (L+2t)^d\le4^dt^d.
\]
These two cases prove \eqref{eq:cube-boundary-layer}.
\end{proof}

\begin{lemma}[Bi-Lipschitz pullback of summable discrepancy]
\label{lem:pullback}
Let $d\ge2$, let $r:\Z^d\to\R$ be bounded,
and let $(\sigma_k)_{k\ge0}$ be a nonnegative
summable sequence. Suppose that for every
$k\ge0$ and every $v_0$ in $\Z^d$ we have
\[
 \left|
 \sum_{v\in(v_0+[0,2^k)^d)\cap\Z^d}r(v)
 \right|
 \le\sigma_k2^{kd}.
\]
Let $\widetilde{F}:\R^d\to\R^d$ be a
$K$-bi-Lipschitz homeomorphism,
where $K\ge1$, and put
$c_K=\lceil\log_2K\rceil$. There is a constant
$C_{K,d}>0$, depending only on $K$ and $d$, such that
for every $m$ in $\N_0$ and every half-open
axis-parallel cube $S=v_0+[0,2^m)^d$, with $v_0$ in $\Z^d$,
we have
\begin{equation}
 \frac1{|S|}
 \left|\sum_{v:\,\widetilde{F}(v)\in S}r(v)\right|
 \le C_{K,d}\left[
 \|r\|_\infty2^{-m}
 +\sum_{k=0}^{m+c_K}2^{k-m}\sigma_k
 \right].
 \label{eq:pullback-bound}
\end{equation}
The right-hand side is summable in $m$.
\end{lemma}

\begin{proof}
Put $L=2^m$ and $\Omega=\widetilde{F}^{-1}(S)$.
We first estimate the volume of the
boundary neighborhoods of $\Omega$.

Since $\widetilde{F}$ is a homeomorphism, it maps
$\partial\Omega$ onto $\partial S$.
Moreover, the $K$-Lipschitz property of
$\widetilde{F}$ gives, for every $x$ in $\R^d$,
\[
 \dist(\widetilde{F}(x),\partial S)
 \le K\dist(x,\partial\Omega).
\]
Consequently, by \eqref{eq:boundary-neighborhood},
for every $t>0$ we have
\begin{equation}
 N_t(\partial\Omega)
 \subset \widetilde{F}^{-1}(N_{Kt}(\partial S)).
 \label{eq:pullback-neighborhood-inclusion}
\end{equation}
Since $\widetilde{F}^{-1}$ is $K$-Lipschitz, the
standard volume distortion inequality for
Lipschitz maps gives
$|\widetilde{F}^{-1}(A)|\le K^d|A|$ for every
measurable set $A$. Applying this bound
to \eqref{eq:pullback-neighborhood-inclusion},
we obtain, for every $t>0$,
\begin{equation}
 |N_t(\partial\Omega)|
 \le K^d|N_{Kt}(\partial S)|.
 \label{eq:pullback-volume-comparison}
\end{equation}

Applying Lemma~\ref{lem:cube-boundary-layer} with $Kt$ in place
of $t$, together with \eqref{eq:pullback-volume-comparison},
for every $t>0$ we obtain
\begin{equation}
 |N_t(\partial\Omega)|
 \le4^dK^{2d}(L^{d-1}t+t^d).
 \label{eq:pullback-general-layer}
\end{equation}

We next construct a dyadic decomposition
of $\Omega$ adapted to the centered
unit cells. For each integer $k\ge0$ and
$\gamma$ in $\Z^d$, define
\[
 C_{k,\gamma}\defeq
 \prod_{i=1}^d
 \left[2^k\gamma_i-\frac12,
       2^k(\gamma_i+1)-\frac12\right).
\]
At scale $k=0$, these are precisely
the centered unit cells $\mathcal Q_v$.
Every cube at scale $k$ is a union
of $2^{kd}$ such cells.

Select all cubes $C_{k,\gamma}$ contained
in $\Omega$ that are maximal under
inclusion among cubes of scales
$k\ge0$. Such a maximal ancestor exists for every
unit cell contained in $\Omega$, because the dyadic
ancestors form a nested chain and $\Omega$ is bounded.
The selected cubes are pairwise disjoint and
cover every unit cell contained in $\Omega$.

We first bound the sizes of the selected
cubes. Since $\widetilde{F}^{-1}$ is $K$-Lipschitz,
we have
\[
 \operatorname{diam}(\Omega)
 \le K\operatorname{diam}(S)
 =K\sqrt d\,L.
\]
Every selected cube of side $2^k$ is
contained in $\Omega$ and has diameter
$\sqrt d\,2^k$. Comparing this diameter
with the preceding bound on
$\operatorname{diam}(\Omega)$ gives
\begin{equation}
 2^k\le KL.
 \label{eq:pullback-cube-size}
\end{equation}
Since $L=2^m$, the scale of every
selected cube satisfies $k\le m+c_K$.

Let $C$ be a selected cube of side $2^k$,
and let $C^+$ be its dyadic parent, of side $2^{k+1}$.
By maximality, $C^+$ is not contained in $\Omega$.
Hence there exists $y$ in $C^+\setminus\Omega$.
For every $x$ in $C$, the segment joining $x$ in $\Omega$
to $y$ outside $\Omega$ lies in the convex cube $C^+$
and intersects $\partial\Omega$. Therefore,
\[
 \dist(x,\partial\Omega)
 \le \|x-y\|
 \le \operatorname{diam}(C^+)
 =2\sqrt d\,2^k.
\]
Since $x$ in $C$ was arbitrary, we obtain
\begin{equation}
 C\subset
 N_{2\sqrt d\,2^k}(\partial\Omega).
 \label{eq:pullback-cube-layer}
\end{equation}

By the cube-size estimate
\eqref{eq:pullback-cube-size},
the neighborhood radius in
\eqref{eq:pullback-cube-layer}
is at most $2\sqrt d\,KL$.
For every $t$ satisfying
$0<t\le2\sqrt d\,KL$, we have
\[
 t^d\le
 (2\sqrt d\,K)^{d-1}L^{d-1}t.
\]
Combining this inequality with
\eqref{eq:pullback-general-layer}
and taking
\[
 C^{\partial}_{K,d}\defeq
 4^dK^{2d}
 \bigl(1+(2\sqrt d\,K)^{d-1}\bigr),
\]
we conclude that for every
$t$ in $(0,2\sqrt d\,KL]$ we have
\begin{equation}
 |N_t(\partial\Omega)|
 \le C^{\partial}_{K,d}L^{d-1}t.
 \label{eq:minkowski-boundary}
\end{equation}

For each $k\ge0$, let $\mathcal W_k$ denote
the set of selected cubes of side $2^k$.
By \eqref{eq:pullback-cube-layer}, every selected cube
of side $2^k$ lies in $N_{2\sqrt d\,2^k}(\partial\Omega)$.
Since these half-open cubes are pairwise disjoint and each
has volume $2^{kd}$, the sum of their volumes is bounded
by the Lebesgue measure of this boundary neighborhood.
Applying \eqref{eq:minkowski-boundary} with
$t=2\sqrt d\,2^k$, which is admissible
by \eqref{eq:pullback-cube-size},
we obtain
\[
 \begin{aligned}
 \#\mathcal W_k\,2^{kd}
 &\le |N_{2\sqrt d\,2^k}(\partial\Omega)|\\
 &\le 2\sqrt d\,C^{\partial}_{K,d}L^{d-1}2^k.
 \end{aligned}
\]
Consequently, taking
$C_{K,d}=2\sqrt d\,C^{\partial}_{K,d}$,
the number of selected cubes satisfies
\begin{equation}
 \#\mathcal W_k\le C_{K,d}2^{(d-1)(m-k)}.
 \label{eq:whitney-count}
\end{equation}

We now account for the lattice points
not covered by the selected cubes.
If $v$ in $\Omega\cap\Z^d$ is such a
point, its unit cell $\mathcal Q_v$
cannot be contained in $\Omega$.
Since $v$ belongs to $\Omega\cap\mathcal Q_v$
and $\mathcal Q_v$ is not contained in $\Omega$,
there is a point of $\mathcal Q_v$ outside $\Omega$.
The segment joining it to $v$ crosses
$\partial\Omega$ and lies in the closure of
$\mathcal Q_v$. Hence
\[
 \mathcal Q_v\subset
 N_{\sqrt d}(\partial\Omega).
\]
The centered half-open unit cells are pairwise disjoint
and have volume one. Moreover,
the radius $\sqrt d$ lies in the
range of \eqref{eq:minkowski-boundary},
since $L\ge1$ and $K\ge1$.
Applying \eqref{eq:minkowski-boundary}
with $t=\sqrt d$, and using disjointness
of the unit-cell interiors, we conclude
that the number of remaining lattice
points is at most
$\sqrt d\,C^{\partial}_{K,d}L^{d-1}$.
Their total contribution to the sum
of $r$ is therefore bounded by
$\sqrt d\,C^{\partial}_{K,d}\|r\|_\infty L^{d-1}$.

Each selected cube of side $2^k$
corresponds to a translated dyadic
block containing $2^{kd}$ lattice
points. By hypothesis, the absolute
value of the sum of $r$ over such
a block is at most $\sigma_k2^{kd}$.
Summing over the selected cubes and
using the scale-wise count
\eqref{eq:whitney-count}, we obtain
\[
 \begin{aligned}
 \left|\sum_{v\in\Omega\cap\Z^d}r(v)\right|
 &\le \sqrt d\,C^{\partial}_{K,d}\|r\|_\infty
 L^{d-1}
 +\sum_{k=0}^{m+c_K}\#\mathcal W_k\,\sigma_k2^{kd}\\
 &\le C_{K,d}L^{d-1}
 \left(\|r\|_\infty+
 \sum_{k=0}^{m+c_K}2^k\sigma_k\right).
 \end{aligned}
\]
Since $\widetilde{F}(v)$ belongs to $S$ exactly when
$v$ belongs to $\Omega$, dividing this estimate
by $|S|=L^d=2^{md}$ proves
\eqref{eq:pullback-bound}, with
$C_{K,d}$ as the constant in
that estimate.

Finally, because $\sigma_k\ge0$ by
hypothesis, Tonelli's theorem allows
us to interchange the two nonnegative sums. We obtain
\[
 \begin{aligned}
 \sum_{m\ge0}\sum_{k=0}^{m+c_K}
 2^{k-m}\sigma_k
 &=\sum_{k\ge0}\sigma_k
   \sum_{m\ge\max(0,k-c_K)}2^{k-m}\\
 &\le2^{c_K+1}\sum_{k\ge0}\sigma_k
 <\infty.
 \end{aligned}
\]
Since $\sum_{m\ge0}2^{-m}<\infty$,
the remaining term in
\eqref{eq:pullback-bound} is also
summable. This completes the proof.
\end{proof}

The key feature of \eqref{eq:pullback-bound} is that the
boundary multiplicity $2^{(d-1)(m-k)}$ and the cube volume
$2^{kd}$ leave the factor $2^{k-m}$ after normalization, in
every physical dimension. This is precisely what preserves
dyadic summability in the final counting argument.

\subsection{Proof of the main theorem}
\label{sec:completion}

Proposition~\ref{prop:geometric-correction} supplies the exact
cell-volume correction and the summable full-dimensional residual.
Lemma~\ref{lem:pullback} allows us to pass from the latter
estimate to counts in the transformed cubes.

\begin{proof}[Proof of the Main Theorem]
The case $h=1$ follows from
Proposition~\ref{prop:h-one}, so assume
$h\ge2$. The degenerate case $\rho=0$ requires no separate treatment: then
$f=0$, all packets $U_j$ and $\widetilde U_j$ vanish, $\Phi$ is the
identity, and $r_d$ reduces to the endpoint correction $\iota$.

Let $F:E\to\R^d$ be the affine
map given by Proposition~\ref{prop:normal-form},
and put $Y=F(\Lambda)$. Let $\Phi$ be the bi-Lipschitz
map furnished by Proposition~\ref{prop:geometric-correction},
and let $r_d$ be the residual defined in
\eqref{eq:periodic-residual}. Then
\eqref{eq:fiber-decomposition} and
\eqref{eq:fiber-localization} give
\[
 Y=\bigsqcup_{v\in\Z^d}X_v
 \text{ and }X_v\subset\Ball(v,D),
\]
where $X_v=X_{n,z}$ for $v=(n,z)$ in
$\Z^h\times\Z^{d-h}$.
Let $K\ge1$ be a bi-Lipschitz constant
for $\Phi$. Throughout this proof,
implicit constants may depend on
$d,K,D,Q$, and $\bar\rho$.

Let $m$ be in $\N_0$ and let
$S=v_0+[0,L)^d$, where $v_0$ is in $\Z^d$ and $L=2^m$.
Define
\[
 A_S\defeq\{v\in\Z^d:\Phi(v)\in S\}
 \text{ and }
 \Omega_S\defeq\bigcup_{v\in A_S}\mathcal Q_v.
\]

We first compare the points of $\Phi(Y)$ with the
transformed fiber centers. We approximate the contribution
of each fiber by counting all its points when its transformed
center lies in $S$, and none otherwise.
By \eqref{eq:fiber-localization} and the $K$-Lipschitz
property of $\Phi$, every point $x$ in $X_v$ satisfies
\[
 \|\Phi(x)-\Phi(v)\|\le KD.
\]
If $\one_S(\Phi(x))$ differs from $\one_S(\Phi(v))$,
the segment joining $\Phi(x)$ and $\Phi(v)$ meets
$\partial S$.
Thus, for every $v$ in $\Z^d$,
\[
 \left|\#(\Phi(X_v)\cap S)
 -\#X_v\one_S(\Phi(v))\right|
 \le\#X_v\one_{N_{KD}(\partial S)}(\Phi(v)).
\]
In particular, the center approximation can differ from
the actual fiber count only when
$\dist(\Phi(v),\partial S)\le KD$.

Since $\Phi$ is $K$-bi-Lipschitz,
the set $\Phi(\Z^d)$ is
$K^{-1}$-separated. Thus the balls
of radius $1/(3K)$ centered at its
points are pairwise disjoint.
The balls whose centers lie within
distance $KD$ of $\partial S$ are
contained in
\[
 N_{KD+1/(3K)}(\partial S).
\]
Applying Lemma~\ref{lem:cube-boundary-layer} with the
fixed width $D_*=KD+1/(3K)$, and using $L\ge1$,
its volume is at most
$4^d(D_*+D_*^d)L^{d-1}$.
Each ball of radius $1/(3K)$ has volume
$\upsilon_d(3K)^{-d}$, by the unit-ball convention
from the preliminaries. Comparing with the disjoint balls,
the number of such centers is at most
$4^d(D_*+D_*^d)(3K)^d\upsilon_d^{-1}L^{d-1}$.
Moreover, \eqref{eq:fiber-count} gives
$\#X_v\le Q+2$ for every $v$ in $\Z^d$.
Thus, with the admissible explicit constant
\[
 C_{\rm center}\defeq
 (Q+2)\frac{4^d(3K)^d}{\upsilon_d}
 (D_*+D_*^d),
\]
we obtain
\begin{equation}
 \left|\#(\Phi(Y)\cap S)
 -\sum_{v\in A_S}\#X_v\right|
 \le C_{\rm center}L^{d-1}.
 \label{eq:fiber-versus-center}
\end{equation}

We next compare the fiber counts
with the volumes of the transformed
unit cells. By \eqref{eq:geometric-correction-statement}, every
$v$ in $\Z^d$ satisfies
\[
 \#X_v-r_d(v)
 =\bar\rho\,|\Phi(\mathcal Q_v)|.
\]
The half-open unit cells are pairwise disjoint, and
$\Phi$ is a homeomorphism. Hence their images
are also pairwise disjoint.
Summing over the finite set $A_S$,
we obtain
\begin{equation}
 \begin{aligned}
 \sum_{v\in A_S}(\#X_v-r_d(v))
 &=\bar\rho\sum_{v\in A_S}
   |\Phi(\mathcal Q_v)|\\
 &=\bar\rho\,|\Phi(\Omega_S)|.
 \end{aligned}
 \label{eq:volume-comparison}
\end{equation}

It remains to compare
$\Phi(\Omega_S)$ with $S$.
Put $R_0=K\sqrt d/2$. Since
every $x$ in $\mathcal Q_v$ satisfies
$\|x-v\|\le\sqrt d/2$, we have
\[
 \|\Phi(x)-\Phi(v)\|\le R_0.
\]
If $p$ belongs to $\Phi(\Omega_S)\setminus S$,
the unit cell containing
$\Phi^{-1}(p)$ has its transformed
center in $S$. Conversely, if
$p$ belongs to $S\setminus\Phi(\Omega_S)$,
that center lies outside $S$.
In either case, the two points are on
opposite sides of $\partial S$ and are at
distance at most $R_0$. A segment joining
them therefore meets $\partial S$, so
\[
 \Phi(\Omega_S)\triangle S
 \subset N_{R_0}(\partial S).
\]
Applying Lemma~\ref{lem:cube-boundary-layer} with
$t=R_0$ and using $L\ge1$, we obtain
\begin{equation}
 |\Phi(\Omega_S)\triangle S|
 \le4^d(R_0+R_0^d)L^{d-1}.
 \label{eq:symmetric-difference}
\end{equation}

Combining the counting comparison
\eqref{eq:fiber-versus-center}, the exact cell
identity \eqref{eq:volume-comparison}, and
the symmetric-difference estimate
\eqref{eq:symmetric-difference}, we obtain
\begin{equation}
 \left|\#(\Phi(Y)\cap S)-\bar\rho|S|
 -\sum_{v\in A_S}r_d(v)\right|
 \le C_{\rm final}L^{d-1},
 \label{eq:final-counting-identity}
\end{equation}
where the admissible explicit constant is
\[
 C_{\rm final}\defeq
 C_{\rm center}+\bar\rho\,4^d(R_0+R_0^d).
\]

We now apply the abstract pullback
estimate. By Proposition~\ref{prop:geometric-correction},
the bounded function $r_d$ satisfies
the hypotheses of Lemma~\ref{lem:pullback}
with the summable sequence
$(\sigma_k)_{k\ge0}$.
Taking the bi-Lipschitz map in that
lemma to be $\Phi$, we obtain
\eqref{eq:pullback-bound} for the
sum over $A_S$.

Applying this estimate to
\eqref{eq:final-counting-identity},
using the explicit constant $C_{\rm final}$
from \eqref{eq:final-counting-identity},
we obtain
\[
 \frac{
 |\#(\Phi(Y)\cap S)-\bar\rho|S||
 }{|S|}
 \le
 C_{K,d}\left[
 \|r_d\|_\infty2^{-m}
 +\sum_{k=0}^{m+c_K}2^{k-m}\sigma_k
 \right]+C_{\rm final}\,2^{-m}.
\]
For each $m$ in $\N_0$, denote the right-hand
side by
\[
 \widetilde\sigma_m\defeq
 C_{K,d}\left[
 \|r_d\|_\infty2^{-m}
 +\sum_{k=0}^{m+c_K}2^{k-m}\sigma_k
 \right]+C_{\rm final}2^{-m}.
\]
This error sequence is independent of the position
of $S$. Its first two terms are summable in $m$
by Lemma~\ref{lem:pullback}, and the last term
is summable because $\sum_{m\ge0}2^{-m}<\infty$.
Thus $\sum_{m\ge0}\widetilde\sigma_m<\infty$,
as required by Theorem~\ref{thm:apcg}.

Since $Y$ is a Delone set and
$\Phi$ is bi-Lipschitz, the set
$\Phi(Y)$ is also Delone.
Consequently, it satisfies the
hypotheses of Theorem~\ref{thm:apcg}
with density $\bar\rho>0$.
That theorem implies that
$\Phi(Y)$ is bi-Lipschitz
equivalent to a lattice.
Finally, since $Y=F(\Lambda)$
and both $F$ and $\Phi$ are
bi-Lipschitz, the same conclusion
holds for $\Lambda$.
\end{proof}

\appendix
\section{An exceptional cut with nonsummable original discrepancy}
\label{app:exceptional-discrepancy}

We exhibit an interval-window cut for which the normalized dyadic
point-count discrepancy is not summable before the geometric correction.
The conclusion concerns the affine normal-form coordinates of
Proposition~\ref{prop:normal-form}. It does not imply that the set
is nonrectifiable, or that every possible approach to rectifiability
must use the map $\Phi$.

\begin{lemma}[A Fourier lower bound for box averages]
\label{lem:exceptional-fourier-lower}
Let $h\ge2$, let $\omega\in\T^h$, and let
$f=\one_I-\rho$, where $I\subset\T$ is an interval of length $\rho$.
For every nonzero integer $k$ and every positive integer $R$ such that
$R\normTh{k\omega}\le(2\pi)^{-1}$, we have
\begin{equation}
 \sup_{\vartheta\in\T}|A_R^{(h)}f(\vartheta)|
 \ge2^{-h}|\widehat f(k)|.
 \label{eq:exceptional-fourier-lower}
\end{equation}
\end{lemma}

\begin{proof}
For $t\in\T$, write
$D_R(t)\defeq R^{-1}\sum_{n=0}^{R-1}\e^{2\pi\ii nt}$.
By the definition of the box average
\eqref{eq:active-box-average}, translation invariance of Haar
measure gives
\[
 \widehat{A_R^{(h)}f}(k)
 =\widehat f(k)\prod_{i=1}^h D_R(k\omega_i).
\]
The absolute value of a Fourier coefficient is bounded by the
supremum norm, even if $f$ is discontinuous.
Put $\delta\defeq\normTh{k\omega}$. Since
$|\e^{2\pi\ii t}-1|\le2\pi\normT{t}$, we have
\[
 |D_R(k\omega_i)-1|
 \le\frac{2\pi\delta}{R}\sum_{n=0}^{R-1}n
 =\pi(R-1)\delta<\frac12.
\]
Thus $|D_R(k\omega_i)|\ge1/2$ for every coordinate,
which proves \eqref{eq:exceptional-fourier-lower}.
\end{proof}

\begin{proposition}[Failure of direct summable discrepancy]
\label{prop:exceptional-direct-discrepancy}
For every integer $d\ge2$ there exists a totally irrational
codimension-one cut-and-project set $\Lambda$ with a nondegenerate
compact interval window such that, for the affine normal form
$Y=F(\Lambda)$ of Proposition~\ref{prop:normal-form},
\begin{equation}
 \sum_{m\in\N_0}\sup_{v_0\in\Z^d}
 \frac{\left|
 \#\bigl(Y\cap(v_0+[0,2^m)^d)\bigr)
 -\rho_0\,2^{md}\right|}{2^{md}}=\infty
 \quad\text{for every }\rho_0>0.
 \label{eq:exceptional-direct-discrepancy}
\end{equation}
The construction has active rank $h=d$, mean cell count
$\bar\rho=1/2$, and infinitely many primitive strong resonances.
Consequently, neither the additive hypothesis of
Theorem~\ref{thm:apcg} nor the original multiplicative APCG
criterion applies directly to $Y$ in these coordinates.
\end{proposition}

\begin{proof}
\emph{An exceptionally well approximable rotation.}
Fix $d\ge2$. Choose integers $B_n$ with
$B_1=1$ and $B_{n+1}\ge3^{2dB_n}$, and put
\[
 q_n\defeq3^{B_n},\qquad
 \frac{p_n}{q_n}\defeq\sum_{j=1}^n3^{-B_j},\qquad
 \alpha\defeq\sum_{j=1}^\infty3^{-B_j}.
\]
The denominators $q_n$ are odd and $p_n\equiv1\pmod3$, so
$\gcd(p_n,q_n)=1$. Their truncation errors satisfy
\begin{equation}
 0<\alpha-\frac{p_n}{q_n}\le\frac2{q_{n+1}}.
 \label{eq:exceptional-liouville-tail}
\end{equation}
Indeed, the leading omitted term is $q_{n+1}^{-1}$,
and the subsequent powers of $3$ contribute less than another
$q_{n+1}^{-1}$. The growth of $B_{n+1}$ makes these reduced
rational approximations better than every fixed power of $q_n$.
Thus $\alpha$ is a Liouville number and hence transcendental.
In particular, $1,\alpha,\ldots,\alpha^d$ are rationally
independent. Set
\[
 \widetilde\omega\defeq(\alpha,\alpha^2,\ldots,\alpha^d),
 \qquad k_n\defeq q_n^d,
 \qquad P_n\defeq
 (p_nq_n^{d-1},p_n^2q_n^{d-2},\ldots,p_n^d).
\]
Since $0<p_n/q_n<\alpha<1$, the factorization of a
difference of powers and \eqref{eq:exceptional-liouville-tail}
give, for each coordinate $i$,
\[
 |k_n\alpha^i-P_{n,i}|
 =k_n\left|\alpha^i-(p_n/q_n)^i\right|
 \le\frac{2i k_n}{q_{n+1}}.
\]
Therefore, with $\omega=\widetilde\omega\bmod\Z^d$,
\begin{equation}
 0<\delta_n\defeq\normTh{k_n\omega}
 \le\frac{2d k_n}{q_{n+1}}.
 \label{eq:exceptional-resonance-error}
\end{equation}
For all sufficiently large $n$, the right-hand side is less
than $1/2$, so $P_n$ is the nearest integer vector to
$k_n\widetilde\omega$. The vector $(P_n,k_n)$ is primitive,
because its coordinates include $p_n^d$ and $q_n^d$ and
$\gcd(p_n,q_n)=1$. Moreover,
\[
 k_n\delta_n\le\frac{2d k_n^2}{q_{n+1}}\longrightarrow0,
 \qquad
 \frac{\log(1/\delta_n)}{k_n}\longrightarrow\infty,
\]
where the second assertion follows from
$B_{n+1}\ge k_n^2$ and
\eqref{eq:exceptional-resonance-error}.
Thus the distinct odd integers $k_n$ are primitive strong
resonances for all sufficiently large $n$, for the fixed $\eps$
of Section~\ref{sec:packets}.

\emph{Nonsummable discrepancy on the circle.}
Take $I=(-1/2,0]$ in $\T$ and $f=\one_I-1/2$.
Since every $k_n$ is odd, the Fourier formula
\eqref{eq:interval-fourier} gives
$|\widehat f(k_n)|=(\pi k_n)^{-1}$.
By Lemma~\ref{lem:unalias}, these distinct primitive strong
frequencies belong to distinct nonzero packets $U_j$.
In particular, the example has infinitely many nonzero
resonant packets.
For sufficiently large $n$, define
$M_n\defeq\lfloor\log_2((2\pi\delta_n)^{-1})\rfloor$.
For every $m$ in $\N_0$ with $m\le M_n$, Lemma~\ref{lem:exceptional-fourier-lower}
implies
\[
 \sup_{\vartheta\in\T}|A_{2^m}^{(d)}f(\vartheta)|
 \ge\frac{1}{2^d\pi k_n}.
\]
Consequently, using \eqref{eq:exceptional-resonance-error},
\[
 \begin{aligned}
 \sum_{m=0}^{M_n}\sup_{\vartheta\in\T}
 |A_{2^m}^{(d)}f(\vartheta)|
 &\ge\frac{M_n+1}{2^d\pi k_n}\\
 &\ge\frac{\log q_{n+1}-\log(4\pi d k_n)}
 {2^d\pi k_n\log2}
 \longrightarrow\infty.
 \end{aligned}
\]
Here $\log q_{n+1}=B_{n+1}\log3\ge k_n^2\log3$.
Since every term of the infinite series is nonnegative, this proves
\begin{equation}
 \sum_{m\in\N_0}\sup_{\vartheta\in\T}
 |A_{2^m}^{(d)}f(\vartheta)|=\infty.
 \label{eq:exceptional-circle-divergence}
\end{equation}
The argument does not add contributions of different resonances:
it compares the same divergent series with longer and longer
partial sums.

\emph{A cut-and-project realization.}
In $\R^{d+1}$ let $\Gamma=\Z^{d+1}$, write points as
$(x_1,\ldots,x_d,t)$, and define
\[
 \ell(x,t)\defeq t-\sum_{i=1}^d\alpha^i x_i,
 \quad E\defeq\ker\ell,
 \quad u\defeq e_{d+1}+\sqrt2\,e_1,
 \quad E_{\rm int}\defeq\R u.
\]
Since $\ell(u)=1-\sqrt2\alpha\ne0$, these are complementary
subspaces. We identify $E_{\rm int}$ with $\R$ through $\ell$
and use the interval window $W=\ell^{-1}([0,1/2])\cap E_{\rm int}$,
with shift $w=0$. If a lattice vector belongs to $E_{\rm int}$,
it has the form $s u$ with both $s$ and $s\sqrt2$ integers,
so $s=0$. Thus $\pi_E|_\Gamma$ is injective.
The internal projection of $\Gamma$, in the coordinate $\ell$,
is $\Z+\alpha\Z+\cdots+\alpha^d\Z$, which is dense.
This is therefore a valid cut-and-project scheme in the sense
of Section~\ref{sec:normal-form}.
Taking $U$ to be the identity in Lemma~\ref{lem:active-unimodular},
we have $h=d$, $c=1$, $\beta_i=-\alpha^i$,
$\omega_i=\alpha^i\bmod1$, $Q=0$, and
$\bar\rho=\rho=1/2$. Let $Y=F(\Lambda)$ be the
corresponding normal form. The fibers satisfy
\begin{equation}
 \#X_v=\frac12+f(v\cdot\omega)+\iota(v),
 \quad\#X_v\le2,
 \label{eq:exceptional-fiber-count}
\end{equation}
by \eqref{eq:fiber-count}. The endpoint correction $\iota$
is supported on at most one index; in fact it is zero for this
choice of window, by rational independence.

\emph{Transfer to physical point counts.}
Let $S=v_0+[0,L)^d$ for $v_0$ in $\Z^d$ and $L\ge1$ an integer.
By \eqref{eq:fiber-localization}, all points of $X_v$ lie within
distance $D$ of their center $v$. A fiber can affect the difference
between its actual count in $S$ and the ideal count
$\#X_v\one_S(v)$ only when $\dist(v,\partial S)\le D$.
The centered unit cells $\mathcal Q_v$ corresponding to these
centers are disjoint and contained in
$N_{w_*}(\partial S)$, where $w_*\defeq D+\sqrt d/2$.
Lemma~\ref{lem:cube-boundary-layer}, together with $L\ge1$,
then shows that there are at most
$4^d(w_*+w_*^d)L^{d-1}$ such centers.
Since \eqref{eq:exceptional-fiber-count} gives $\#X_v\le2$,
we may take the explicit constant
$C_{\rm ex}\defeq2\cdot4^d(w_*+w_*^d)$ and obtain
\begin{equation}
 \left|
 \frac{\#(Y\cap S)-\tfrac12L^d}{L^d}
 -A_L^{(d)}f(v_0\cdot\omega)
 \right|
 \le C_{\rm ex}L^{-1}+L^{-d}.
 \label{eq:exceptional-count-transfer}
\end{equation}
Here the last term bounds the endpoint correction; it happens
to vanish for this specific choice.

For each $L$, the function $A_L^{(d)}f$ is a finite sum of
translates of the indicator of $(-1/2,0]$ and is therefore
left-continuous and piecewise constant, with finitely many
jumps. At every phase it is constant on a sufficiently small
left neighborhood. Since the orbit
$\{v_0\cdot\omega:v_0\in\Z^d\}$ is dense in $\T$,
we have
\begin{equation}
 \sup_{v_0\in\Z^d}|A_L^{(d)}f(v_0\cdot\omega)|
 =\sup_{\vartheta\in\T}|A_L^{(d)}f(\vartheta)|.
 \label{eq:exceptional-phase-supremum}
\end{equation}
Combining \eqref{eq:exceptional-count-transfer},
\eqref{eq:exceptional-phase-supremum}, and
\eqref{eq:exceptional-circle-divergence}, we obtain
\begin{equation}
 \sum_{m\in\N_0}\sup_{v_0\in\Z^d}
 \frac{\left|\#\bigl(Y\cap(v_0+[0,2^m)^d)\bigr)
 -\tfrac12\,2^{md}\right|}{2^{md}}=\infty.
 \label{eq:exceptional-mean-divergence}
\end{equation}
Indeed, the difference between the two scale-wise suprema is
at most $C_{\rm ex}2^{-m}+2^{-md}$, which is summable.

\emph{All densities and the multiplicative criterion.}
If $\rho_0=1/2$, the divergence in
\eqref{eq:exceptional-mean-divergence} is precisely
\eqref{eq:exceptional-direct-discrepancy}.
If $\rho_0\ne1/2$, consider $S_m=[0,2^m)^d$.
Weyl equidistribution for the irrational rotation $\alpha$
(or the Fourier factorization in the proof of
Lemma~\ref{lem:exceptional-fourier-lower}) gives
$A_{2^m}^{(d)}f(0)\to0$.
By \eqref{eq:exceptional-count-transfer},
$2^{-md}\#(Y\cap S_m)\to1/2$.
Hence the normalized discrepancy from $\rho_0$ does not
tend to zero, proving \eqref{eq:exceptional-direct-discrepancy}
for every $\rho_0>0$.

Finally, changing from half-open to closed cubes affects the
normalized point counts by at most $O(2^{-m})$, by the packing
estimate in the proof of Theorem~\ref{thm:apcg}.
For a closed cube $S$ of side $L=2^m$, put
$z_S\defeq\#(Y\cap S)/(\rho_0 L^d)$.
The multiplicative discrepancy in the APCG criterion is
$\max\{z_S,z_S^{-1}\}$ (interpreted as $+\infty$ if $z_S=0$),
and satisfies
\[
 \max\{z_S,z_S^{-1}\}
 \ge1+|z_S-1|.
\]
Since $Y$ is uniformly discrete, the normalized counts over
cubes of side at least one are uniformly bounded.
Consequently, the logarithm of the multiplicative discrepancy
is bounded below by a fixed positive multiple of the normalized
absolute counting error, unless the former is already infinite.
The divergence in \eqref{eq:exceptional-direct-discrepancy}
therefore implies divergence of the logarithmic sum of the
APCG factors for every $\rho_0>0$, and so the multiplicative
product cannot converge.
\end{proof}

\section*{AI assistance}
Generative artificial intelligence tools were used during the research and preparation of this manuscript, including to explore mathematical approaches, develop and review arguments, and assist with writing and editing.

\enlargethispage{4\baselineskip}

\end{document}